%% file: main.tex
\documentclass[10pt,a4paper]{article}

\input{preamble}

\input{macros}

\input{frontmatter/metadata}

\begin{document}
\doparttoc
\faketableofcontents
\maketitle
\begin{abstract}
\input{frontmatter/abstract}

\end{abstract}

\section{Introduction}\label{sec:introduction}
\input{sections/introduction}

\input{sections/contributions}

\input{sections/setting}
\input{sections/main_theorem}
\input{sections/related_work}

\section{Proof of the main results}\label{sec:proof}
\input{sections/proof/overview}
\input{sections/proof/equilibrium_geometry}

\input{sections/proof/entropy_properties}
\input{sections/proof/entropic_selection}
\input{sections/proof/descent}
\input{sections/proof/local_comparison}
\input{sections/proof/recurrence}
\input{sections/proof/occupation_rate}

\section{Conclusion}\label{sec:conclusion}
\input{sections/conclusion}

\section*{Acknowledgment}
\input{sections/acknowledgment}

\clearpage
\bibliographystyle{plainnat}
\bibliography{references}

\clearpage
\appendix
\renewcommand{\partname}{}
\part{Appendices}
\parttoc
\clearpage

\input{appendices/literature_comparison}

\input{appendices/mirror_prox_algorithms}

\input{appendices/occupation_monotonicity}

\input{appendices/selection_auxiliary}

\input{appendices/convergence_auxiliary}

\input{appendices/sharpness}

\input{appendices/full_support_geometric}

\input{appendices/experimental_details}

\end{document}

%% file: preamble.tex
\usepackage[T1]{fontenc}
\usepackage[utf8]{inputenc}
\usepackage[english]{babel}
\usepackage{amsmath,amssymb,amsthm,mathtools}
\usepackage{thm-restate}
\usepackage{needspace}
\usepackage{enumitem}
\usepackage{booktabs,array,longtable}
\usepackage{pifont}
\usepackage{graphicx}
\usepackage[authoryear,round,comma]{natbib}
\usepackage{xurl}
\usepackage{comment}

\usepackage{algorithm}
\usepackage{algpseudocode}
\algrenewcommand{\algorithmicrequire}{\textbf{Input:}}
\algrenewcommand{\algorithmicensure}{\textbf{Output:}}

\PassOptionsToPackage{hypertexnames=false}{hyperref}
\usepackage{mirrorprox}

\usepackage[tight,k-tight]{minitoc}
\mtcsetdepth{parttoc}{3}

\mtcsetfeature{parttoc}{before}{}
\mtcsetfeature{parttoc}{pagestyle}{}
\mtcsetfeature{parttoc}{after}{}

\usepackage[textsize=small]{todonotes}
\usepackage{soul}
\definecolor{noteAntoine}{RGB}{190,40,40}
\definecolor{noteEtienne}{RGB}{0,128,94}
\definecolor{noteAlain}{RGB}{126,61,161}
\definecolor{noteAntonio}{RGB}{0,92,170}

\makeatletter
\newcommand{\authorphrase}[4]{%
  \@ifpackagewith{todonotes}{disable}{#3}{%
    {\sethlcolor{#1!18}\hl{#3}}%
    \todo[nolist,backgroundcolor=#1!10,bordercolor=#1,linecolor=#1,
          size=\scriptsize]{\textbf{#2}: #4}%
  }%
}
\makeatother

\numberwithin{equation}{section}
\theoremstyle{plain}
\newtheorem{theorem}{Theorem}[section]
\newtheorem{lemma}[theorem]{Lemma}
\newtheorem{proposition}[theorem]{Proposition}
\newtheorem{corollary}[theorem]{Corollary}
\theoremstyle{definition}

\newtheorem{assumption}{Assumption}[section]
\theoremstyle{remark}

\setlist{topsep=4pt,itemsep=2pt,parsep=0pt,leftmargin=*}
\allowdisplaybreaks[1]

\usepackage{autonum}

\newcommand{\recallstatement}[1]{%
  \begingroup
  \LetLtxMacro\mpSavedLabel\label
  #1*%
  \GlobalLetLtxMacro\label\mpSavedLabel
  \endgroup
}

%% file: macros.tex
\newcommand{\R}{\mathbb R}
\newcommand{\N}{\mathbb N}
\newcommand{\Sset}{\mathcal S}
\newcommand{\Aset}{\mathcal A}
\newcommand{\K}{\mathcal K}
\newcommand{\Eset}{\mathcal E}
\newcommand{\simplex}[1]{\Delta_{#1}}
\newcommand{\Law}{\mathbb P}
\newcommand{\Expect}{\mathbb E}
\newcommand{\seq}[1]{\boldsymbol{#1}}

\newcommand{\ip}[2]{\langle #1,#2\rangle}
\newcommand{\pos}[1]{\left(#1\right)_+}
\DeclareMathOperator{\KL}{KL}
\newcommand{\KLH}{\mathcal D}
\DeclareMathOperator{\dist}{dist}
\DeclareMathOperator{\supp}{supp}
\DeclareMathOperator{\ri}{ri}
\DeclareMathOperator{\aff}{aff}
\DeclareMathOperator{\spanop}{span}
\DeclareMathOperator*{\argmin}{arg\,min}
\DeclareMathOperator*{\argmax}{arg\,max}

\newcommand{\horizon}{H}
\newcommand{\occ}{\seq{\rho}}
\newcommand{\occentry}{\rho}
\newcommand{\stateflow}{\seq{\mu}}
\newcommand{\stateentry}{\mu}
\newcommand{\marginal}[1]{\stateflow^{#1}}
\newcommand{\marginalentry}[1]{\stateentry^{#1}}
\newcommand{\occmarg}{\marginal{\occ}}
\newcommand{\occmargentry}{\marginalentry{\occ}}
\newcommand{\policy}{\seq{\pi}}
\newcommand{\policyentry}{\pi}

\newcommand{\initlaw}{\stateentry_0}
\newcommand{\initentry}{\stateentry_0}
\newcommand{\policyspace}{\Pi_{\initlaw}}
\newcommand{\measuremap}{\Phi}
\newcommand{\trans}{\mathbf{P}}
\newcommand{\transentry}{P}
\newcommand{\Kinit}{\K_{\initlaw}}
\newcommand{\Kinitcirc}{\mathring{\K}_{\initlaw}}
\newcommand{\admissible}{I}
\newcommand{\statevar}{S}
\newcommand{\actionvar}{A}

\newcommand{\occlaw}[1]{\Law^{\policy^{#1}}}
\newcommand{\occexpect}[1]{\Expect^{\policy^{#1}}}

\newcommand{\cost}{\mathbf{c}}
\newcommand{\stagecost}{c}
\newcommand{\costvector}{\seq{w}}
\newcommand{\costentry}{w}
\newcommand{\popcost}{\stagecost^{\mathrm{pop}}}
\newcommand{\indcost}{\stagecost^{\mathrm{ind}}}
\newcommand{\costlip}{L_{\stagecost}}

\newcommand{\oplip}{L}
\newcommand{\monoconst}{\alpha}
\newcommand{\totalcost}{\mathcal C}
\DeclareMathOperator{\exploitability}{Expl}

\newcommand{\stepsize}{\gamma}
\newcommand{\conddiv}{\Gamma}
\newcommand{\entgen}{\psi}

\newcommand{\proxname}{\mathrm{M\text{--}Prox}}
\newcommand{\proxop}{\proxname^{\stepsize}}
\newcommand{\restrictedproxop}[1]{\proxname^{\stepsize,#1}}

\DeclarePairedDelimiter{\norm}{\lVert}{\rVert}
\newcommand{\occnormindex}{\infty,1}
\newcommand{\costnormindex}{1,\infty}
\newcommand{\normocc}[1]{\norm{#1}_{\occnormindex}}
\newcommand{\normcost}[1]{\norm{#1}_{\costnormindex}}
\newcommand{\normone}[1]{\norm{#1}_1}
\newcommand{\normtwo}[1]{\norm{#1}_2}
\newcommand{\norminf}[1]{\norm{#1}_\infty}

\newcommand{\midindex}[1]{#1+\frac{1}{2}}
\newcommand{\mpiter}[1]{\occ^{#1}}
\newcommand{\mpentry}[1]{\occentry^{#1}}
\newcommand{\mppred}[1]{\mpiter{\midindex{#1}}}
\newcommand{\predentry}[1]{\mpentry{\midindex{#1}}}
\newcommand{\iterflow}[1]{\stateflow^{#1}}
\newcommand{\iterflowentry}[1]{\stateentry^{#1}}
\newcommand{\itercost}[1]{\costvector^{#1}}
\newcommand{\itercostentry}[1]{\costentry^{#1}}
\newcommand{\numupdates}{N}

\newcommand{\eqocc}{\occ^\star}

\newcommand{\eqflow}{\stateflow^\star}
\newcommand{\eqflowentry}{\stateentry^\star}
\newcommand{\eqmarg}{\marginal{\eqocc}}

\newcommand{\eqcost}{\cost(\eqflow)}
\newcommand{\selectionmap}{\mathcal Q}
\newcommand{\selected}{\seq{q}}
\newcommand{\selectedentry}{q}
\newcommand{\eqsupport}{\supp(\selected)}
\newcommand{\costgap}{\ell}
\newcommand{\Rmu}{\mathcal R}
\newcommand{\residual}{R}

\newcommand{\CH}{C_{\mathrm{Hof}}}
\newcommand{\bH}{b_{\mathrm{Hof}}}

\newcommand{\rateconstant}{C}
\newcommand{\georateconstant}{C_{\mathrm{geo}}}
\newcommand{\divrateconstant}{C_{\Gamma}}
\newcommand{\proxcurvature}{A_{\stepsize}}
\newcommand{\descentconst}{\kappa}
\newcommand{\massmin}{m_1}
\newcommand{\gap}{g}

\newcommand{\actionvalue}{Q}
\newcommand{\valuefun}{U}
\newcommand{\partition}{Z}

\newcommand{\bellmanvalue}{V}
\newcommand{\eqactionvalue}{\actionvalue^\star}
\newcommand{\eqvalue}{\bellmanvalue^\star}
\newcommand{\bellmangap}{\seq{a}^\star}
\newcommand{\bellmangapentry}{a^\star}
\newcommand{\badset}{\admissible_+}
\newcommand{\badsetstage}[1]{\admissible_{+,#1}}
\newcommand{\strictgap}{\delta}
\newcommand{\badmass}{p}
\newcommand{\flowmatrix}{\mathsf B}
\newcommand{\flowrank}{r}
\newcommand{\basissingular}{\sigma}
\newcommand{\transcondition}{\Lambda_{\trans}}
\newcommand{\CHstruct}{\CH^{\mathrm{str}}}
\newcommand{\bstruct}{b_{\mathrm{str}}}

%% file: frontmatter/metadata.tex
\newcommand{\affiliationnote}[2]{%
  \hyperlink{aff:#1}{\thanks{\protect\hypertarget{aff:#1}{}#2}}%
}
\title{Mirror-Prox for Episodic Mean-Field Games: \\ Linear and Last-Iterate Convergence}
\author{%
  Antoine Guillou\affiliationnote{cmap}{%
    CMAP, CNRS, École polytechnique, Institut Polytechnique de Paris,
    Palaiseau, France.}\qquad
  Etienne Boursier\affiliationnote{lmo}{Inria,
    LMO, Université Paris-Saclay, Orsay, France.}\qquad
  Alain Durmus\hyperlink{aff:cmap}{\textsuperscript{1}}\\[0.3em]
  Eric Moulines\affiliationnote{mbzuai}{Mohamed bin Zayed University of Artificial Intelligence,
    Abu~Dhabi, United~Arab~Emirates.}\textsuperscript{,}%
  \affiliationnote{epita}{EPITA, Laboratoire de Recherche de l'EPITA, Paris, France.}\qquad
  Antonio Ocello\affiliationnote{crest}{CREST, CNRS, École polytechnique,
    Groupe ENSAE-ENSAI, ENSAE Paris, Institut Polytechnique de Paris,
    91120 Palaiseau, France.}%
}
\date{}
\hypersetup{
  pdftitle={Model-Based Entropic Mirror-Prox for Finite-Horizon Mean-Field Games: Equilibrium Selection and Last-Iterate Convergence},
  pdfauthor={Antoine Guillou, Etienne Boursier, Alain Durmus, Eric Moulines, Antonio Ocello},
  pdfsubject={Conditional entropy, equilibrium selection, and quantitative last-iterate convergence},
  pdfkeywords={mean-field games, Mirror-Prox, state-action measures, conditional entropy, last-iterate convergence, Hoffman error bound}
}

%% file: frontmatter/abstract.tex
Mean-field games provide a tractable framework for modeling strategic
interactions in large populations, with applications to crowd dynamics
and competitive resource allocation.
In this context, mean-field Nash equilibria provide stable strategy profiles. However, their estimation still remains
an important challenge.
In this paper, we tackle this problem by proposing a model-based entropic Mirror-Prox algorithm for discrete-time, finite-horizon games with
finite state and action spaces, assuming known transition kernels and cost functions.
Building upon the one-to-one correspondence between policies and state-action measures, we show that the equilibrium problem can be recast as a variational inequality in the state-action measure space. Using conditional relative entropy regularization, we derive explicit proximal updates that bypass the costly projections required by some alternative methods. Under population-independent transitions and strong monotonicity with respect to the state-action measure, we characterize the equilibrium to which Mirror-Prox converges. We establish an \(O(k^{-1})\) last-iterate convergence rate to this equilibrium in both relative entropy and norm, which also yields an \(O(k^{-1})\) bound on exploitability. When the limiting equilibrium has full support, these rates improve to geometric convergence.

%% file: sections/introduction.tex
Many economic and engineering systems involve large populations of
agents making sequential decisions whose outcomes depend on the
strategic behavior of others. Nash equilibria appear in this context as a fundamental concept:
no agent can improve its outcome by changing its strategy while
the others keep theirs unchanged. However, computing Nash equilibria directly becomes
increasingly demanding as the number of agents grows
\citep[see, e.g.,][Section~1]{carmona2013}. Mean-field games (MFGs) address this problem in symmetric and weakly interacting games by letting the number of agents tend to infinity. The interaction among agents is then studied through a single representative player facing
the population distribution. Mean-field Nash equilibrium (MFNE) naturally
extends the usual notion of Nash equilibrium to MFGs.

Developing efficient algorithms to approximate MFNEs and establishing their convergence guarantees
remain central challenges in mean-field learning
\citep{angiuli2022,angiuli2023,angiuli2024,zeng2024,zhang2025semigradient}.
Several approaches have been developed, including contractive
fixed-point methods \citep{guo2019,anahtarci2020,anahtarci2023learning}, fictitious play
\citep{cardaliaguet2017,hadikhanloo2019,elie2020,perrin2020}, online mirror descent \citep{perolat2022},
and entropic proximal-point methods \citep{isobe2025,bayraktar2026,bayraktar2026dynamic}.
Despite this progress, understanding under which conditions
these methods converge and at what rates, whether for averaged
iterates or the last iterate itself, remains an active area
of research.
In particular, last-iterate guarantees are generally more challenging
to establish, yet especially relevant in online settings,
where agents act according to the current policy rather
than an average of past policies.

One approach to computing an MFNE is to reformulate the
equilibrium problem as a variational inequality over feasible
state-action measures \citep{yardim2025,aydin2026}.
This formulation allows us to draw on the
Mirror-Prox algorithm~\citep{nemirovski2004}, a classical method developed
for general monotone variational inequalities that extends the
extragradient method of \citet{korpelevich1976} to Bregman geometry.
Adapting it to finite-horizon MFGs, however, requires computing
proximal updates under the flow constraints linking state-action
measures across time.

To this end, we introduce a model-based algorithm that combines
Mirror-Prox with the conditional relative entropy regularization
developed by \citet{moreno2024}, allowing the proximal updates
to be computed explicitly.
Following the classical two-step prediction-correction
structure of Mirror-Prox, our algorithm first evaluates the cost
at the current state flow to form a predictor, then reevaluates
it at the predicted flow to compute the corrector.

%% file: sections/contributions.tex
\paragraph{Contributions.}\label{subsec:contributions}

Our contributions are threefold. We introduce an algorithm
for approximating MFNEs and establish two theoretical results under population-independent
transitions, Lipschitz costs, and strong monotonicity controlling
state marginals.
\begin{enumerate}[label=\arabic*.,leftmargin=2em]
\item \emph{Mirror-Prox algorithm for MFGs.}
Policy optimization is generally nonconvex since state distributions
depend nonlinearly on policies.
We instead reframe the equilibrium problem as a variational inequality over
the state-action measure space. This allows us to use a Mirror-Prox algorithm
using the expected conditional relative entropy from~\cite{moreno2024} as mirror map.
In addition, the resulting proximal steps can be solved
explicitly by Bellman recursions.
\item \emph{Equilibrium characterization.}
We identify the limit equilibrium of our Mirror-Prox algorithm. This equilibrium is the Bregman projection of the initial state-action
measure onto the equilibrium set, and corresponds to the measure of maximum conditional entropy in the case of a uniform initial policy (Proposition~\ref{thm:selection}).
\item \emph{Last-iterate convergence.}
We establish non-asymptotic $O(k^{-1})$ bounds for both conditional relative
entropy and an appropriate $L^1/L^\infty$ distance. This result holds even in the presence of multiple equilibria
and non-potential costs (Theorem~\ref{thm:main}).
If the selected equilibrium satisfies a support condition, these bounds improve to geometric
rates (Proposition~\ref{prop:full-support-geometric-rates}).
The norm estimates yield exploitability bounds
for the induced policies
(Corollary~\ref{cor:exploitability}).
\end{enumerate}

\paragraph{Outline.}
Section~\ref{subsec:setting} introduces the model and the algorithm, Section~\ref{sec:main-results} presents the assumptions and convergence
results, and Section~\ref{sec:proof} contains the proofs.
Appendices~\ref{app:sharpness} and~\ref{app:experiments} illustrate
the boundary rates and equilibrium selection, respectively.

%% file: sections/setting.tex
\section{Finite-horizon mean-field game and the Mirror-Prox algorithm}
\label{subsec:setting}

We first introduce the finite-horizon mean-field game and its equilibrium conditions. We then reformulate the equilibrium problem in terms of state-action measures and define our conditional entropy Mirror-Prox algorithm for the resulting variational inequality.

\paragraph{Notation.}
For a finite set $E$, denote by $|E|$ its cardinality, and let
$\simplex{E}\coloneqq\{p\in\R^E:p_i\geq0\text{ for all }i\in E,\ \sum_{i\in E}p_i=1\}$
be its probability simplex.
For $p,q\in\simplex{E}$, their Kullback--Leibler divergence is
$\KL(p\|q)\coloneqq\sum_{i\in E}p_i\log(p_i/q_i)$, with
the usual convention $0\log0=0$, and value $+\infty$ if
$p_i>0=q_i$ for some $i\in E$.
For $x,y\in\R^E$, we use $\ip{x}{y}\coloneqq\sum_{i\in E}x_i y_i$
for the standard inner product
and $\normone{\cdot}$, $\normtwo{\cdot}$, $\norminf{\cdot}$
for the usual $\ell^1$, Euclidean, and uniform norms, respectively.
For $\horizon \in \N$ and matrices
$\seq{x}=(x_h)_{h=0}^{\horizon-1}\in(\R^E)^\horizon$,
define the dual pair of norms
\begin{equation}\label{eq:norms}
  \normocc{\seq{x}}\coloneqq\max_{0\leq h<\horizon}\normone{x_h},
  \qquad
  \normcost{\seq{x}}\coloneqq\sum_{h=0}^{\horizon-1}\norminf{x_h}.
\end{equation}

\subsection{Finite-horizon mean-field game and variational formulation}

We consider a discrete-time finite-horizon mean-field game specified by a tuple
$(\Sset,\Aset,\cost,\trans,\initlaw,\horizon)$, where:
\begin{enumerate}[label=\arabic*.,leftmargin=4.5em]
\item $\Sset$ is a finite state space.
\item $\Aset$ is a finite action space.
\item $\cost\coloneqq(\stagecost_h)_{h=0}^{\horizon-1}$ is a family of cost functions,
with $\stagecost_h\colon\Sset\times\Aset\times\simplex{\Sset}\to\R_+$.
\item $\trans\coloneqq(\transentry_h)_{h=0}^{\horizon-2}$ is a family of transition kernels,
with $\transentry_h\colon\Sset\times\Aset\to\simplex{\Sset}$.
\item $\initlaw\in\simplex{\Sset}$ is the initial state distribution.
\item $\horizon \in \N$ is the horizon length, with decision stages
indexed by $h\in\{0,\ldots,\horizon-1\}$.
\end{enumerate}
A sequence of state distributions
$\stateflow\coloneqq(\stateentry_h)_{h=0}^{\horizon-1}\in(\simplex{\Sset})^\horizon$ is called a state flow. %
As is common in convergence analyses of discrete-time MFGs
\citep{perolat2022,isobe2025,aydin2026}, we assume that
the transition kernels $\transentry_h(\cdot\mid s,a)$
are independent of $\stateentry_h$, keeping the set of
feasible state-action measures fixed.
Extending our results to state-distribution-dependent transitions
$\transentry_h(\cdot\mid s,a,\stateentry_h)$ is left for future work.

For a Markov policy
$\policy=(\policyentry_h)_{h=0}^{\horizon-1} \in \bigl((\simplex{\Aset})^{\Sset}\bigr)^{\horizon}$ and a given state flow
$\stateflow$, the expected cumulative cost is defined by
\begin{equation}\label{eq:cumulative-cost}
  \totalcost(\policy,\stateflow)
    \coloneqq\Expect^{\policy}\!\left[
      \sum_{h=0}^{\horizon-1}
      \stagecost_h(\statevar_h,\actionvar_h,\stateentry_h)
    \right],
\end{equation}
where $\statevar_{h+1}\sim\transentry_h(\cdot\mid\statevar_h,\actionvar_h)$,
$\actionvar_h\sim\policyentry_h(\cdot\mid\statevar_h)$, and
$\statevar_0\sim\initlaw$.

For a finite horizon $\horizon\in\N$, the objective in an MFG is
to find a Markov policy
$\policy^\star=(\policyentry_h^\star)_{h=0}^{\horizon-1}$ and a
state flow
$\stateflow^\star=(\stateentry_h^\star)_{h=0}^{\horizon-1}$ such that the
expected cumulative cost
$\totalcost(\policy^\star,\stateflow^\star)$ satisfies the following
\emph{best-response condition}
\begin{equation}\label{eq:MFNE-conditions}
  \totalcost(\policy^\star,\stateflow^\star)
    \leq\totalcost(\policy,\stateflow^\star),
\end{equation}
for every Markov policy $\policy$.
The state flow
$\stateflow^\star$ starts from $\stateentry_0^\star=\initlaw$ and satisfies
the \emph{consistency condition}
\begin{equation}\label{eq:occupation-forward}
  \stateentry_{h+1}^\star(\cdot)
    =\sum_{s\in\Sset}\sum_{a\in\Aset}
      \transentry_h(\cdot\mid s,a)\policyentry_h^\star(a\mid s)
      \stateentry_h^\star(s),
  \qquad h\in\{0,\ldots,\horizon-2\}.
\end{equation}
If a pair $(\policy^\star,\stateflow^\star)$ satisfies
\eqref{eq:MFNE-conditions} and \eqref{eq:occupation-forward}, it is called
a mean-field Nash equilibrium (MFNE).
We then call a Markov policy $\policy^\star$ an \emph{equilibrium policy} if there
exists a state flow $\stateflow^\star\in(\simplex{\Sset})^\horizon$ such that
$(\policy^\star,\stateflow^\star)$ is an MFNE.
When the costs $\stagecost_h$ are also independent of the state
distribution, the problem reduces to a standard Markov decision process.

We now reformulate the equilibrium problem in the form of a variational inequality on a convex set.
For a Markov policy $\policy$, let $\stateflow^{\policy}$ denote the
state flow generated from $\initlaw$ by the recursion
\eqref{eq:occupation-forward}, with $(\policy^\star, \stateflow^\star)$ replaced by $(\policy, \marginal{\policy})$.
The corresponding state-action joint measures are defined for every $h \in \{0,\ldots,\horizon-1\}$ and $(s,a)\in\Sset\times\Aset$, by
\begin{equation}\label{eq:occupation-definition}
  \occentry_h^{\policy}(s,a)
    \coloneqq \stateentry_h^{\policy}(s)\policyentry_h(a\mid s).
\end{equation}

Consider the feasible set of state-action measures
\begin{equation}\label{eq:occupation-polytope}
  \Kinit\coloneqq
  \left\{
  \occ\in\bigl([0, 1]^{\Sset\times\Aset}\bigr)^\horizon\colon
  \begin{gathered}
    \sum_a\occentry_0(s,a)
      =\initentry(s),
      \qquad\forall s\in\Sset,
      \\
    \sum_a\occentry_{h+1}(s',a)
      =\sum_{s,a}
        \occentry_h(s,a)\transentry_h(s'\mid s,a),
      \\
      \forall s'\in\Sset,\quad\forall h\in\{0,\ldots,\horizon-2\}
  \end{gathered}
  \right\}.
\end{equation}
Every Markov policy induces an element of $\Kinit$ through~\eqref{eq:occupation-definition}, and every element of
$\Kinit$ is induced by at least one Markov policy
\citep[Proposition~A.1]{moreno2024}.
The following geometric property is established in
\citet[Appendix~A, Lemma~7]{aydin2026}, whose Remark~2 also covers
time-dependent transition kernels.
\begin{restatable}{lemma}{restateOccupationPolytope}\label{lem:occupation-polytope}
The set $\Kinit$ defined in \eqref{eq:occupation-polytope} is a
nonempty compact convex polytope.
\end{restatable}
To recover a policy from a state-action measure $\occ\in\Kinit$, define, for every
$h\in\{0,\ldots,\horizon-1\}$ and $(s,a)\in\Sset\times\Aset$, its state marginal
and associated policy by
\begin{equation}\label{eq:marginals-policy}
  \occmargentry_h(s)\coloneqq\sum_a\occentry_h(s,a),
  \qquad
  \policyentry_h^{\occ}(a\mid s)
    \coloneqq\frac{\occentry_h(s,a)}{\occmargentry_h(s)}.
\end{equation}
We write
$\occmarg\coloneqq(\occmargentry_h)_{h=0}^{\horizon-1}$ for the resulting state flow.
The ratio defining $\policyentry_h^{\occ}(a\mid s)$ is used whenever $\occmargentry_h(s)>0$, and any action distribution may be chosen at zero-mass states.
We call two Markov policies equivalent, and write $\policy\sim\policy'$, if
they induce the same state-action measures, namely
$\occ^{\policy}=\occ^{\policy'}$.
The equivalence class of $\policy$ is
$[\policy]_{\sim}\coloneqq\{\policy'\in(\simplex{\Aset}^{\Sset})^\horizon:\policy'\sim\policy\}$.
Policies in the same class may differ only at state-time pairs of zero probability.
We denote the set of these equivalence classes by
$\policyspace\coloneqq\{[\policy]_{\sim}:\policy\in(\simplex{\Aset}^{\Sset})^\horizon\}$.
Passing to these equivalence classes in the policy-measure
correspondence of \citet[Appendix~A, Lemmas~5--6]{aydin2026}
gives the bijection
\begin{equation}\label{eq:policy-measure-bijection}
\begin{aligned}
  \measuremap\colon\policyspace&\longrightarrow\Kinit\\
  [\policy]_{\sim}&\longmapsto\occ^{\policy},
\end{aligned}
\end{equation}
where, for every $\occ\in\Kinit$, the inverse is
$\measuremap^{-1}(\occ)=[\policy^{\occ}]_{\sim}$.
For notational simplicity, we henceforth identify a policy with its class
when using this correspondence.
Corresponding policies and measures have the same state flow.

For a prescribed population flow $\stateflow \in (\Delta_\Sset)^\horizon$, collect the stage costs into the vector
\begin{equation}\label{eq:operator}
  \cost(\stateflow)
    \coloneqq
    \bigl(
      \stagecost_h(s,a,\stateentry_h)
    \bigr)_{h,s,a}
    \in(\R^{\Sset\times\Aset})^\horizon.
\end{equation}
In our cost convention, the linear representation established in
\citet[Appendix~A, Lemma~8]{aydin2026} can be written using
\eqref{eq:operator} as
\begin{equation}\label{eq:occupation-cost}
  \totalcost(\policy,\stateflow)
    =\ip{\measuremap(\policy)}{\cost(\stateflow)}.
\end{equation}
Since the cost in \eqref{eq:occupation-cost} is constant
on each policy class, the bijection \eqref{eq:policy-measure-bijection}
allows best-response optimization to be written as
\begin{equation}\label{eq:best-response-occupation}
  \min_{\policy\in\policyspace}\totalcost(\policy,\stateflow)
    =\min_{\occ\in\Kinit}
      \totalcost(\measuremap^{-1}(\occ),\stateflow)
    =\min_{\occ\in\Kinit}
      \ip{\occ}{\cost(\stateflow)}.
\end{equation}
Since the state flow $\stateflow$, and hence the cost vector $\cost(\stateflow)$, remains fixed, the right-hand side is a linear program on $\Kinit$ where any minimizing state-action measure yields a best-response policy through
$\measuremap^{-1}$. By contrast, the policy objective \eqref{eq:cumulative-cost} is generally nonlinear
in $\policy$, since $\policy$ also determines the state flow
$\stateflow^{\policy}$ entering $\totalcost(\policy,\stateflow)$.

At equilibrium, the prescribed state flow must coincide with the flow
generated by the minimizing measure. The equivalence established in
\citet[Appendix~A, Lemma~9]{aydin2026} then gives the following
variational formulation for the cost map $\occ\mapsto\cost(\occmarg)$.
\begin{restatable}[Variational formulation of MFNEs]{proposition}{restateMFNEVI}
\label{prop:MFNE-VI}
A Markov policy $\policy$ is an equilibrium policy if and only if
its state-action measure $\measuremap(\policy)$ belongs to
\begin{equation}\label{eq:VI}
  \Eset
  \coloneqq
  \left\{
    \eqocc\in\Kinit:
    \ip{\cost(\eqmarg)}{\occ-\eqocc}\geq0
    \text{ for every }\occ\in\Kinit
  \right\}.
\end{equation}
Every $\occ\in\Eset$ induces an MFNE
$(\measuremap^{-1}(\occ),\occmarg)$ through \eqref{eq:policy-measure-bijection}.
\end{restatable}

\subsection{Mirror-Prox algorithm}
We now define our conditional entropy Mirror-Prox algorithm for the
variational inequality \eqref{eq:VI}, inspired by the Bregman geometry
of \citet[Section~4]{moreno2024}. The conditional relative entropy
defining its proximal steps also quantifies convergence to equilibrium.
For every $\occ,\occ'\in\Kinit$ such that
$\supp(\occ')\subseteq\supp(\occ)$, define
\begin{equation}\label{eq:Gamma}
  \conddiv(\occ',\occ)
    \coloneqq
    \occexpect{\occ'}\!\left[
      \sum_{h=0}^{\horizon-1}
      \KL\!\left(
        \policyentry_h^{\occ'}(\cdot\mid\statevar_h)
        \,\middle\|\,
        \policyentry_h^{\occ}(\cdot\mid\statevar_h)
      \right)
    \right].
\end{equation}
When the reference state-action measure $\occ$ is induced by a positive Markov policy, $\conddiv(\cdot, \occ)$ is the Bregman divergence associated with the negative conditional
entropy
\begin{equation}\label{eq:psi}
  \entgen(\occ)\coloneqq
    \sum_{h,s,a}\occentry_h(s,a)\log\occentry_h(s,a)
    -\sum_{h,s}\occmargentry_h(s)\log\occmargentry_h(s),
\end{equation}
as shown in \eqref{eq:Bregman} of Lemma~\ref{lem:entropy}.
Given such a reference, a step size $\stepsize>0$, and a cost vector $\costvector\in(\R^{\Sset\times\Aset})^\horizon$, define the associated Bregman proximal operator by
\begin{equation}\label{eq:prox}
  \proxop_{\occ}(\costvector)
    \coloneqq
    \argmin_{\occ'\in\Kinit}
    \left\{
      \stepsize\ip{\costvector}{\occ'}
      +
      \conddiv(\occ',\occ)
    \right\}.
\end{equation}

\paragraph{Mirror-Prox steps.}
Our algorithm follows the Mirror-Prox prediction-correction scheme for the cost map
$\occ\mapsto\cost(\occmarg)$ on $\Kinit$.
We choose a strictly positive initial Markov policy $\policy^1$ and set
$\mpiter{1}\coloneqq\measuremap(\policy^1)$.
The uniform policy defined for every
$h\in\{0,\ldots,\horizon-1\}$ and $(s,a)\in\Sset\times\Aset$ by $\policyentry_h^1(a\mid s)\coloneqq1/|\Aset|$ is one admissible choice.
Fix a step size $\stepsize > 0$, and write $\iterflow{k}\coloneqq\marginal{\mpiter{k}}$ and
$\iterflow{\midindex{k}}\coloneqq\marginal{\mppred{k}}$ for the state flows associated with the current and predicted state-action measures. For every $k \geq 1$, the Mirror-Prox iteration is
\begin{equation}\label{eq:MP}
\begin{aligned}
  \mppred{k}
    &\coloneqq
    \proxop_{\mpiter{k}}
    \bigl(\cost(\iterflow{k})\bigr),
    \\
  \mpiter{k+1}
    &\coloneqq
    \proxop_{\mpiter{k}}
    \bigl(\cost(\iterflow{\midindex{k}})\bigr).
\end{aligned}
\end{equation}
The Mirror-Prox iteration \eqref{eq:MP} evaluates the cost at the
current state flow for the predictor and at the predicted flow for
the corrector. Both proximal steps use the same reference measure
$\mpiter{k}$.

Each proximal point $\proxop_{\occ}(\costvector)$ can be computed exactly by a Bellman recursion, see Appendix~\ref{app:bellman}.
Lemma~\ref{lem:bellman-prox} ensures that the updated policy remains
strictly positive, so both steps in \eqref{eq:MP} are well defined
for every $k\geq1$ from the initialization above.

%% file: sections/main_theorem.tex
\section{Main results}\label{subsec:main-result}
\label{sec:main-results}

In this section, we analyze the unregularized Mirror-Prox iteration \eqref{eq:MP} under the regularity and monotonicity assumptions stated below. We first identify the
equilibrium selected by the initialization, then establish $O(k^{-1})$ last-iterate bounds in conditional relative entropy and state-action measure norm, where $k$ is the number of iterations. This norm bound also yields an
$O(k^{-1})$ exploitability guarantee. Moreover, when the selected equilibrium
has full support on the reachable coordinates, we also obtain geometric rates.

\subsection{Assumptions}

Our analysis relies on Lipschitz continuity of the costs and a strong monotonicity condition
expressed in terms of state-action measures.

\begin{assumption}[Lipschitz cost]\label{ass:lipschitz}
There exists a constant $\costlip>0$ such that, for every
$h\in\{0,\ldots,\horizon-1\}$, $s\in\Sset$, $a\in\Aset$, and
$\stateentry,\nu\in\simplex{\Sset}$,
\begin{equation}\label{eq:cost-regularity}
  |\stagecost_h(s,a,\stateentry)-\stagecost_h(s,a,\nu)|
    \leq
    \costlip\normone{\stateentry-\nu}.
\end{equation}
\end{assumption}
Assumption~\ref{ass:lipschitz} is a standard regularity condition in MFG convergence analyses,
see \citet[Assumption~2.5]{isobe2025} for the same $\ell^1$ formulation and \citet[Assumption~3.3]{bayraktar2026} for a Wasserstein formulation in stateless games.

\begin{assumption}[Strong monotonicity in state-action measure form]
\label{ass:strong-monotonicity}
There exists a constant $\monoconst>0$ such that, for all
$\occ,\occ'\in\Kinit$,
\begin{equation}\label{eq:occupation-monotonicity}
  \ip{\cost(\occmarg)-\cost(\marginal{\occ'})}{\occ-\occ'}
    \geq\monoconst\sum_{h=0}^{\horizon-1}
      \normone{\occmargentry_h-\marginalentry{\occ'}_h}^2.
\end{equation}
\end{assumption}
Assumption~\ref{ass:strong-monotonicity} is related to the strong Lasry--Lions condition used by
\citet[Assumption~4.1]{bayraktar2026} for stateless MFGs. For separable costs, strong Lasry--Lions monotonicity of the state
coupling implies \eqref{eq:occupation-monotonicity}, as shown in
Appendix~\ref{app:state-to-occupation}. Here, we impose \eqref{eq:occupation-monotonicity} directly on feasible
state-action measures, without requiring separability.

Since the state simplex is compact and the state and action spaces are finite, Assumption \ref{ass:lipschitz} implies that the costs are uniformly bounded.
Without loss of generality, we normalize them so that
\begin{equation}\label{eq:cost-normalization}
  0\leq\stagecost_h(s,a,\stateentry)\leq1,
\end{equation}
for the sake of exposition.

Assumption~\ref{ass:lipschitz} also gives a Lipschitz constant $\oplip>0$
for the cost map $\occ\mapsto\cost(\occmarg)$ on $\Kinit$:
for all $\occ,\occ'\in\Kinit$,
\begin{equation}\label{eq:operator-Lipschitz}
  \normcost{\cost(\occmarg)-\cost(\marginal{\occ'})}
    \leq
    \oplip\normocc{\occ-\occ'}.
\end{equation}
Marginalization does not increase the $\ell^1$ norm, so summing
\eqref{eq:cost-regularity} over time gives the explicit choice
$\oplip\coloneqq\costlip\horizon$.

\subsection{Equilibrium selection and convergence rates}
\label{subsec:strong-result}
We allow any initial state-action measure in the relative interior of $\Kinit$. Equivalently, the
initialization must be positive on every coordinate reachable under at least one policy. To state this condition precisely, define
\begin{equation}\label{eq:admissible-support}
  \admissible\coloneqq
  \left\{
    (h,s,a):
    \occentry_h(s,a)>0
    \text{ for some }\occ\in\Kinit
  \right\}.
\end{equation}
Writing $\ri$ for relative interior in the affine hull,
Appendix~\ref{app:relative-interior} gives the characterization
\begin{equation}\label{eq:ri-K}
  \ri\Kinit
  =
  \left\{
    \occ\in\Kinit:
    \occentry_h(s,a)>0
    \text{ for every }(h,s,a)\in \admissible
  \right\}.
\end{equation}
The following proposition associates a unique equilibrium with each such initialization and shows that
its entropic projection is preserved by the Mirror-Prox iteration. We define the equilibrium selection map
$\selectionmap\colon\ri\Kinit\to\Eset$ by
\begin{equation}\label{eq:selected-q}
  \selectionmap(\occ)\coloneqq
    \argmin_{\occ'\in\Eset}\conddiv(\occ',\occ).
\end{equation}
For sequences $\seq{p},\seq{q}\in(\simplex{E})^\horizon$ on a finite set $E$,
we denote the sum of the stagewise KL divergences by
\begin{equation}\label{eq:aggregate-KL}
  \KLH(\seq{p}\|\seq{q})\coloneqq
    \sum_{h=0}^{\horizon-1}\KL(p_h\|q_h).
\end{equation}
\begin{proposition}[Invariant equilibrium projection]
\label{thm:selection}
Suppose Assumptions~\ref{ass:lipschitz} and~\ref{ass:strong-monotonicity}
hold. For every $\occ\in\ri\Kinit$, the minimizer in
\eqref{eq:selected-q} is unique, and belongs to
$\ri\Eset$, i.e.,
$\supp(\selectionmap(\occ))=\bigcup_{\occ'\in\Eset}\supp(\occ')$.
Moreover, for any initialization $\mpiter{1}\in\ri\Kinit$, this
projection is invariant along the iterates: if
$(\mpiter{k},\mppred{k})_{k\geq1}$ is defined by \eqref{eq:MP}, then, for every $k\geq1$,
\begin{equation}\label{eq:selection-map-invariance}
  \selectionmap(\mpiter{k})=\selectionmap(\mpiter{1})
   =\argmin_{\occ\in\Eset}\KLH(\occ\|\mpiter{k}).
\end{equation}
\end{proposition}
Consequently, if the iterates converge to the equilibrium set,
they necessarily converge to the equilibrium $\selectionmap(\mpiter{1})$. The invariant projection in \eqref{eq:selection-map-invariance} characterizes the implicit bias of our Mirror-Prox
method, paralleling results on selection by Bregman projection established
outside MFGs for mirror descent
\citep{gunasekar2018} and extragradient methods
\citep{lazarsfeld2026}.
The proof of Proposition~\ref{thm:selection} is given in
Section~\ref{subsec:entropic-selection}, with the auxiliary results in Appendix~\ref{app:selection-auxiliary}.
For $\mpiter{1}=\measuremap(\policy^1)$ induced by the uniform policy
$\policy^1$ specified in Section~\ref{subsec:setting}, \eqref{eq:uniform-initialization} shows that
the selected equilibrium maximizes conditional entropy $-\entgen$,
where $\entgen$ is defined in \eqref{eq:psi}:
$\selectionmap(\mpiter{1})=\argmax_{\occ\in\Eset}\bigl[-\entgen(\occ)\bigr]$.

For any initialization $\mpiter{1}\in\ri\Kinit$, our main result
gives last-iterate convergence rates for Mirror-Prox~\eqref{eq:MP}
toward the selected equilibrium $\selectionmap(\mpiter{1})$.
\begin{theorem}[Last-iterate convergence]
\label{thm:main}
Suppose Assumptions~\ref{ass:lipschitz} and~\ref{ass:strong-monotonicity}
hold. Fix the Lipschitz constant $\oplip>0$ introduced in
\eqref{eq:operator-Lipschitz}, and let
$(\mpiter{k},\mppred{k})_{k\geq1}$ be generated by \eqref{eq:MP}
from any $\mpiter{1}\in\ri\Kinit$ with a step size
$0<\stepsize<1/\oplip$.
Recall the selected equilibrium $\selectionmap(\mpiter{1})$ from
Proposition~\ref{thm:selection}, and denote
\begin{equation}\label{eq:initial-rate-data}
  \gap_1\coloneqq\conddiv(\selectionmap(\mpiter{1}),\mpiter{1}),
  \qquad
  \massmin\coloneqq
    \min_{(h,s,a)\in\supp(\selectionmap(\mpiter{1}))}
      (\selectionmap(\mpiter{1}))_h(s,a)>0.
\end{equation}
Then, there is a constant $\rateconstant>0$, depending solely on the game,
such that, for every $k\geq1$,
\begin{equation}\label{eq:finite-time-main}
\begin{aligned}
  \conddiv(\selectionmap(\mpiter{1}),\mpiter{k})
    &\leq\frac{\rateconstant}{k}
      \left(1+\frac{\gap_1^2}{\massmin^2}\right)
      \max\left\{\frac1\stepsize,
                  \frac1{1-(\stepsize\oplip)^2}\right\},\\
  \normocc{\mpiter{k}-\selectionmap(\mpiter{1})}
    &\leq\frac{\rateconstant}{\massmin^2 k}
      \left(1+\frac{\gap_1^2}{\massmin^2}\right)
      \max\left\{\frac1\stepsize,
                  \frac1{(1-(\stepsize\oplip)^2)^2}\right\}.
\end{aligned}
\end{equation}
\end{theorem}

For step sizes satisfying $\stepsize\oplip\leq1/2$, both estimates
have a $1/(\stepsize k)$ dependence on the step size and iteration
count. For uniform policy initialization, $\gap_1$ and $\massmin$
depend only on the game, so the initialization factors can be
absorbed into a game-dependent constant.
The proof is given in Section~\ref{subsec:strong-convergence-proof},
with explicit constants for both the entropic and norm bounds
in \eqref{eq:finite-time-constant} and \eqref{eq:occupation-rate-constant}, respectively,
and their parameter dependence established by
Lemma~\ref{lem:rate-parameter-dependence} in Appendix~\ref{app:rate-constants}.
The auxiliary Hoffman and stability estimates are proved in
Appendix~\ref{app:convergence-auxiliary}.
Both results allow multiple equilibrium state-action measures and equilibria on
the boundary of $\Kinit$.

Moreover, for every fixed admissible step size, the two-state example in
Appendix~\ref{app:sharpness} has conditional relative entropy and
state-action measure errors which are asymptotically equivalent to positive multiples of $k^{-1}$.
Consequently, our result is asymptotically optimal in the number of iterations.

The following proposition shows that when the selected equilibrium has support $I$, the convergence guarantees of Theorem~\ref{thm:main} improve to geometric rates.
Its proof is a simple variant of the one of
Theorem~\ref{thm:main}.
\begin{restatable}[Geometric convergence under full support]{proposition}{restateFullSupportRates}
\label{prop:full-support-geometric-rates}
Under the assumptions and notation of Theorem~\ref{thm:main}, suppose
that $\supp(\selectionmap(\mpiter{1}))=\admissible$.
There is a constant $\georateconstant>0$, depending solely on the game,
such that, with
\begin{equation}\label{eq:full-support-global-coefficient}
  \theta\coloneqq1-
    \frac{\massmin^2}{\georateconstant(\massmin+\gap_1)}
    \min\left\{\stepsize,1-(\stepsize\oplip)^2\right\}
    \in(0,1),
\end{equation}
for every $k\geq1$,
\begin{equation}\label{eq:full-support-geometric-bounds}
  \conddiv(\selectionmap(\mpiter{1}),\mpiter{k})
    \leq\gap_1\theta^{k-1},
  \qquad
  \normocc{\mpiter{k}-\selectionmap(\mpiter{1})}
    \leq\sqrt{2\gap_1}\,\theta^{(k-1)/2}.
\end{equation}
\end{restatable}
The proof and an explicit value of $\georateconstant$ are given in
Appendix~\ref{app:full-support-geometric-rates}.

The bounds in the state-action measure norm also control exploitability, a standard measure of approximate equilibrium
in MFGs, see \citet[Section~2]{perrin2020} and
\citet[Section~5.1, Definition~15]{lauriere2024}.
Exploitability measures the largest reduction in expected cost that a single agent can achieve by deviating while
the population flow remains fixed. It is the variational gap appearing in the
following corollary. This gap is nonnegative and vanishes exactly on $\Eset$
by \eqref{eq:VI}.

\begin{corollary}[Bound on exploitability]\label{cor:exploitability}
Under the assumptions and notation of Theorem~\ref{thm:main},
for every $k\geq1$,
\begin{equation}\label{eq:exploitability-rate}
  \max_{\occ'\in\Kinit}
    \ip{\cost(\iterflow{k})}{\mpiter{k}-\occ'}
    \leq\frac{(\horizon+2\oplip)\rateconstant}{\massmin^2 k}
      \left(1+\frac{\gap_1^2}{\massmin^2}\right)
      \max\left\{\frac1\stepsize,
                  \frac1{(1-(\stepsize\oplip)^2)^2}\right\}.
\end{equation}
If $\supp(\selectionmap(\mpiter{1}))=\admissible$, then, with $\theta$
from \eqref{eq:full-support-global-coefficient}, for every
$k\geq1$,
\begin{equation}\label{eq:full-support-exploitability}
  \max_{\occ'\in\Kinit}
    \ip{\cost(\iterflow{k})}{\mpiter{k}-\occ'}
    \leq(\horizon+2\oplip)\sqrt{2\gap_1}\,\theta^{(k-1)/2}.
\end{equation}
\end{corollary}
\begin{proof}
Denote $\selected\coloneqq\selectionmap(\mpiter{1})$.
For every $k\geq1$ and $\occ'\in\Kinit$,
\begin{equation}\label{eq:exploitability-decomposition}
\begin{aligned}
  \ip{\cost(\iterflow{k})}{\mpiter{k}-\occ'}
  &=\ip{\cost(\marginal{\selected})}{\selected-\occ'}
    +\ip{\cost(\marginal{\selected})}{\mpiter{k}-\selected}
    +\ip{\cost(\iterflow{k})-\cost(\marginal{\selected})}{\mpiter{k}-\occ'}.
\end{aligned}
\end{equation}
The variational inequality~\eqref{eq:VI} at $\selected$ gives
$\ip{\cost(\marginal{\selected})}{\selected-\occ'}\leq0$.
The normalization~\eqref{eq:cost-normalization} also gives
$\normcost{\cost(\marginal{\selected})}\leq\horizon$,
since each of the $\horizon$ stage cost vectors has sup norm at most one.
Using these bounds in \eqref{eq:exploitability-decomposition},
together with \eqref{eq:operator-Lipschitz} and
$\normocc{\mpiter{k}-\occ'}\leq2$, yields
$\ip{\cost(\iterflow{k})}{\mpiter{k}-\occ'}
\leq(\horizon+2\oplip)\normocc{\mpiter{k}-\selected}$.
Applying Theorem~\ref{thm:main} proves \eqref{eq:exploitability-rate}.
Under full support, Proposition~\ref{prop:full-support-geometric-rates}
gives \eqref{eq:full-support-exploitability}.
\end{proof}

%% file: sections/related_work.tex
\section{Related work}\label{subsec:related-work}

Numerous algorithms for approximating MFG equilibria exist in the literature and differ by both the
assumptions underlying their convergence guarantees, and the
information they require. In particular, our model-based setting
assumes known cost functions and transition kernels, whereas learning
with an unknown model relies on observed costs and state
transitions.

Table~\ref{tab:literature-comparison-discrete}
summarizes the closest mirror and proximal methods, together with fictitious play,
for discrete-time, finite-horizon games.
Table~\ref{tab:literature-comparison} in Appendix~\ref{app:literature-comparison}
extends this comparison to stateless and continuous-time games.
All dynamic models listed in these tables have a finite horizon.
In both tables, an update is termed \emph{explicit} when it can be computed exactly in finite time,
as opposed to algorithms that require solving inner optimization problems that
can only be approximated in finite time at each step. The \emph{limit characterization} column indicates whether the analysis
characterizes towards which equilibrium the method converges, when multiple
equilibria exist.
With strictness understood for distinct state flows, the following implications hold for the different assumptions considered in the literature:
\begin{equation}
{\rm strong \ monotonicity} \implies {\rm strict \ monotonicity} \implies{\rm weak \ monotonicity}.
\end{equation}

\begingroup
\setlength{\intextsep}{7pt}
\newcommand{\comparisonYes}{\textcolor{green!50!black}{\ding{52}}}
\newcommand{\comparisonNo}{\textcolor{red!80!black}{\ding{56}}}
\newcommand{\comparisonCell}[1]{\makebox[\linewidth][l]{#1}}
\newcommand{\comparisonHeader}[1]{\parbox[c]{\linewidth}{\raggedright\bfseries #1}}
\begin{table}[!htb]
  \centering
  \begin{minipage}{0.97\linewidth}
  \centering
  \caption{Convergence guarantees for model-based, discrete-time, finite-horizon monotone MFGs.}
  \label{tab:literature-comparison-discrete}
  \small
  \setlength{\tabcolsep}{3pt}
  \renewcommand{\arraystretch}{1.10}
  \begin{tabular}{@{}
    >{\raggedright\arraybackslash}m{\dimexpr0.220\linewidth-2\tabcolsep\relax}
    !{\hspace{4pt}}
    >{\raggedright\arraybackslash}m{\dimexpr0.100\linewidth-2\tabcolsep\relax}
    >{\raggedright\arraybackslash}m{\dimexpr0.230\linewidth-2\tabcolsep\relax}
    >{\raggedright\arraybackslash}m{\dimexpr0.170\linewidth-2\tabcolsep\relax}
    >{\centering\arraybackslash}m{\dimexpr0.100\linewidth-2\tabcolsep\relax}
    >{\centering\arraybackslash}m{\dimexpr0.120\linewidth-2\tabcolsep\relax}@{}}
  \toprule[1.2pt]
  \comparisonHeader{Reference\\\& method}
  & \comparisonHeader{Monot.}
  & \comparisonHeader{Last-iterate\\guarantee}
  & \comparisonHeader{Averaged\\guarantee}
  & \comparisonHeader{Explicit\\update}
  & \comparisonHeader{Limit\\charact.}\\
  \midrule[1.2pt]
  \citet{perrin2020}\newline Fictitious play
  & Weak
  & \comparisonCell{\comparisonNo}
  & $O(t^{-1})$ exploitability.%
  & \comparisonCell{\comparisonYes} & \comparisonCell{\comparisonNo}\\
  \midrule[0.15pt]
  \citet{isobe2025}\newline Entropic proximal point (PP)
  & Weak
  & Asymptotic, no rate.
  & --
  & \comparisonCell{\comparisonNo}
  & \comparisonCell{\comparisonNo}\\
  \addlinespace[3pt]
  \citet{isobe2025}\newline Approximate proximal point (APP)
  & Weak
  & \comparisonCell{\comparisonNo}
  & --
  & \comparisonCell{\comparisonYes}
  & \comparisonCell{\comparisonNo}\\
  \midrule[0.15pt]
  \citet{aydin2026}\newline Anchored Euclidean projection
  & Weak
  & $O(k^{-1/2})$ exploitability.
  & -- & \comparisonCell{\comparisonNo} & \comparisonCell{\comparisonYes}\\
  \midrule[0.15pt]
  \citet{perolat2022}\newline Online mirror descent
  & Strict
  & Asymptotic, no rate.%
  & -- & \comparisonCell{\comparisonYes} & \comparisonCell{\comparisonNo}\\
  \midrule[1.2pt]
  \textbf{This work}\newline Conditional entropy Mirror-Prox
  & Strong
  & $O(k^{-1})$:\newline
    Bregman divergence, norm, exploitability.
  & --
  & \comparisonCell{\comparisonYes} & \comparisonCell{\comparisonYes}\\
  \bottomrule[1.2pt]
  \end{tabular}
  \par\vspace{5pt}
  \begin{minipage}{0.94\linewidth}
    \footnotesize
    \textbf{Monot.}: monotonicity.
    \textbf{Limit charact.}: limit characterization.\par
    \comparisonYes: property or guarantee established in the cited work.
    \comparisonNo: not established in the cited work.
  \end{minipage}
  \end{minipage}
\end{table}
\endgroup

\paragraph{Equilibrium formulations and numerical approaches.}
Computing a dynamic MFG equilibrium combines individual optimality
with consistency of the state flow.
Numerical schemes for continuous-time models solve coupled
Hamilton--Jacobi--Bellman and Fokker--Planck equations
\citep{achdou2010,achdou2013,bonnans2023theta,cacace2021}
or forward-backward stochastic systems \citep{chassagneux2019}.
In discrete-time models, these conditions are classically
expressed through coupled dynamic programming and flow equations,
or as a best-response fixed-point problem
\citep[Sections~2.3 and~3.3]{lauriere2024}.
An alternative is an equivalent variational inequality formulation on feasible state-action
measures \citep{yardim2025, aydin2026}, which we adopt to study algorithmic convergence in a fixed
discrete-time model.

\paragraph{Contractive fixed-point methods.}
A classical best-response fixed-point iteration starts from a candidate
state flow, computes an
optimal policy against it, then replaces the flow by the one induced
when all agents use this policy.
Convergence follows if the resulting update is \emph{contractive}
\citep[Sections~3.3--3.4]{lauriere2024}.
In infinite-horizon games, this
principle underlies the learning analyses of \citet{guo2019} and \citet{anahtarci2023learning}.
Related iterative methods have also been developed for
entropy-regularized MFGs
\citep{cui2021,xie2021,mao2022,anahtarci2023regularized,
zhang2023,ocello2025,dong2025}.
In this work, we instead focus on a different structural assumption,
\emph{strong monotonicity} of the cost coupling.
Neither this condition nor the contraction property described above
implies the other in general. However, monotonicity has a more natural interpretation in congestion models, where it reflects crowd
aversion~\citep[Section~3.4]{lauriere2024}.
Monotonicity places the equilibrium problem within the framework of monotone
variational inequalities, allowing us to use proximal methods such as Mirror-Prox and
their descent estimates.

\paragraph{Convex optimization for potential MFGs.}
For potential MFGs, where costs derive from a scalar potential, weak
monotonicity makes this potential convex, so equilibrium computation
reduces to its minimization.
In discounted models, \citet{geist2022} make this connection
explicit by identifying concave utility reinforcement learning (CURL)
with a subclass of weakly monotone potential MFGs.
\citet{bonnans2023} develop primal-dual algorithms,
while \citet{lavigne2023} and \citet{liu2025} study generalized Frank--Wolfe methods.
These approaches exploit the potential structure, whereas
our variational inequality analysis also accommodates
non-potential costs.

\paragraph{Monotonicity and last-iterate convergence.}
Last-iterate convergence has received sustained attention in the MFG literature \citep{perolat2022,pmlr-v202-yardim23a, dong2025, isobe2025, aydin2026}.
For online mirror descent (OMD),
\citet{perolat2022} establish asymptotic last-iterate convergence
to the equilibrium policy set with a continuous algorithmic time,
under strict monotonicity.
Their analysis neither provides a convergence rate
nor characterizes the limit equilibrium selected by the algorithm.

For discrete-time MFGs over a finite horizon,
\citet[Theorem~3.1]{isobe2025} prove that exact entropic
proximal-point (PP) iterates converge to the equilibrium policy
set under weak monotonicity, without establishing a rate.
Each update requires solving a regularized equilibrium
problem whose costs depend on the unknown updated state flow.
Their approximate proximal-point method (APP) replaces this
implicit computation by finitely many regularized mirror-descent
steps.
Last-iterate convergence of APP
remains open. %
Mirror-Prox provides a classical extragradient approximation
of implicit proximal-point updates \citep{nemirovski2004}.
Our method thus shares the proximal-point motivation of APP,
but uses two proximal computations with fixed cost vectors
at each iteration.
The choice of conditional relative entropy makes both updates
exactly computable by finite Bellman and flow recursions,
without an inner equilibrium solve.
Moreover, we establish non-asymptotic last-iterate convergence rates
for this explicitly computable algorithm under strong
monotonicity.

Based on the same VI formulation,
\citet{aydin2026} analyze anchored projected
gradient under weak monotonicity, obtaining an
$O(k^{-1/2})$ last-iterate bound on the tangential residual.
This implies the same $O(k^{-1/2})$ rate for exploitability, using the gap
bound of \citet[Lemma~2]{cai2022}.
Their anchoring algorithm adds a vanishing regularization with respect to the initialization point. While this regularization helps establish convergence guarantees under weak monotonicity, it significantly slows down the algorithm, leading to slower convergence than other methods as soon as the game exhibits additional structure. As such, our work is complementary to theirs, providing faster algorithms under strong monotonicity. Moreover, each update of their anchoring algorithm requires solving an inner optimization problem, which can only be approximated in finite time. By contrast, our updates are explicit and can be computed exactly in finite time.

\paragraph{Monotonicity and averaging.}
Fictitious play repeatedly computes best responses to an
averaged state flow and updates this average.
For finite MFGs, convergence holds under weak monotonicity
and uniqueness of best responses \citep{hadikhanloo2019}.
For discounted finite-state potential MFGs,
\citet{geist2022} establish an $O(k^{-1/2})$
exploitability bound for the averaged policy.
For Mirror-Prox, classical analysis yields an $O(k^{-1})$
Minty-gap bound for averaged predictors under weak monotonicity
and Lipschitz continuity \citep{nemirovski2004},
implying $O(k^{-1/2})$ exploitability in our setting
\citep{bigi2023}.

\paragraph{Stateless MFGs.}
\citet{bayraktar2026} study KL Mirror-Prox for stateless MFGs,
without controlled state dynamics.
Under strong monotonicity, they establish
$O(k^{-1})$ last-iterate convergence in $\KL$ divergence and
$O(k^{-1/2})$ in Wasserstein distance to the unique equilibrium on a fixed finite mesh.
Both analyses allow equilibrium measures with zero entries
and yield eventual geometric convergence if the limiting
equilibrium satisfies a support condition.
Our results establish these properties in a finite-horizon
setting with controlled dynamics and possibly multiple
equilibrium state-action measures.
Other VI methods for stateless games include the regularized
projected-ascent algorithm of \citet{yardim2025}, studied in
a finite-population setting with full payoff feedback.

\paragraph{Mirror-Prox outside MFGs.}
Mirror-Prox was introduced as a general method for solving
monotone variational inequalities, extending the extragradient
method to Bregman geometry
\citep{korpelevich1976,nemirovski2004}.
While its classical analysis provides guarantees for averaged
iterates, subsequent work establishes last-iterate residual
and gap bounds for Euclidean extragradient
\citep{gorbunov2022, cai2022}.
For more general Bregman geometries,
\citet{azizian2024} derive local
last-iterate rates under a second-order sufficiency condition
ensuring an isolated solution.
Their analysis relates these rates to the local geometry
of the divergence and requires initialization sufficiently
close to the solution.
For entropic regularization, their bounds yield $O(k^{-1})$
divergence decay at boundary solutions and geometric convergence
at interior ones.

%% file: sections/proof/overview.tex
Throughout this section,
Assumptions~\ref{ass:lipschitz} and~\ref{ass:strong-monotonicity} hold.
Fix $\mpiter{1}\in\ri\Kinit$ and recall the equilibrium selection map
$\selectionmap$ defined in \eqref{eq:selected-q}.

Section~\ref{subsec:strong-preliminaries} establishes the characterization \eqref{eq:E-polytope}
of the equilibrium set and the entropy properties in Lemma~\ref{lem:entropy}. Section~\ref{subsec:entropic-selection}
combines the orthogonality identity~\eqref{eq:equilibrium-orthogonality} with proximal stationarity to prove the
projection invariant~\eqref{eq:projection-invariant}, and hence Proposition~\ref{thm:selection}. It also identifies the equilibrium of maximum conditional
entropy selected by a uniform policy initialization.

Section~\ref{subsec:strong-convergence-proof} proves Theorem~\ref{thm:main} in two stages. First, a Hoffman error bound~\citep{hoffman1952}, Mirror-Prox descent, and a local comparison
with the selected projection yield the convergence rate in conditional relative entropy.
Section~\ref{subsec:occupation-rate} then controls mass outside the selected support and combines contraction on that support
with the Bellman stability estimate \eqref{eq:weighted-bellman-bounds} to obtain the norm convergence rate.

We identify state-action measures with their restrictions to the reachable coordinates $\admissible$ defined in \eqref{eq:admissible-support}, and extend them by zero elsewhere. For $i=(h,s,a)\in\admissible$, we write
$\occentry_i\coloneqq\occentry_h(s,a)$.

%% file: sections/proof/equilibrium_geometry.tex
\subsection{Preliminaries}
\label{subsec:strong-preliminaries}
We first describe the equilibrium set, then collect the conditional entropy identities and preliminary estimates needed in the proofs of
Proposition~\ref{thm:selection} and Theorem~\ref{thm:main}.
\subsubsection{Geometry of the equilibrium set}
\label{subsec:equilibrium-geometry}
The next lemma establishes existence of an equilibrium and uniqueness
of its state flow, then gives an affine characterization of $\Eset$.

\begin{lemma}[Unique equilibrium state flow and polyhedral equilibrium set]
\label{lem:equilibrium-geometry}
Suppose Assumptions~\ref{ass:lipschitz} and~\ref{ass:strong-monotonicity}
hold.
The set $\Eset$ is nonempty. All equilibrium state-action measures have the same
state flow, denoted by $\eqflow$, and the same cost vector $\eqcost$.
For any reference equilibrium $\eqocc\in\Eset$,
\begin{equation}\label{eq:E-polytope}
  \Eset=\{\occ\in\Kinit:\occmarg=\eqflow,\ \costgap(\occ)=0\},
\end{equation}
where, for every $\occ\in\Kinit$, the cost gap is defined by
\begin{equation}\label{eq:equilibrium-cost-gap}
  \costgap(\occ)\coloneqq\ip{\eqcost}{\occ-\eqocc},
\end{equation}
whose value is independent of $\occ^\star$.
In particular, $\Eset$ is a compact convex polytope.
\end{lemma}

For every $\occ\in\Kinit$, the equilibrium variational inequality~\eqref{eq:VI} gives
$\costgap(\occ)\geq0$. %

\begin{proof}
Lemma~\ref{lem:occupation-polytope} gives a nonempty,
compact, convex feasible set $\Kinit$ and Assumption~\ref{ass:lipschitz} ensures continuity of the map
$\occ\mapsto\cost(\occmarg)$. Application of Corollary~2.2.5 in
\citet{facchinei2003} provides existence of an equilibrium.

To prove uniqueness of the equilibrium state flow, we adapt the
Lasry--Lions monotonicity argument
\citep[Theorem~2.5, p.~245]{lasry2007}
to the variational inequality on state-action measures~\eqref{eq:VI}.
For $\occ,\occ'\in\Eset$, testing their variational inequalities against each other yields
$\ip{\cost(\occmarg)}{\occ'-\occ}\geq0$ and
$\ip{\cost(\marginal{\occ'})}{\occ-\occ'}\geq0$.
Adding these inequalities gives
$\ip{\cost(\occmarg)-\cost(\marginal{\occ'})}{\occ-\occ'}\leq0$.
Together with \eqref{eq:occupation-monotonicity}, this gives
for every $h\in\{0,\ldots,\horizon-1\}$ the equality $\occmargentry_h=\marginalentry{\occ'}_h$.
The common flow is the marginal $\eqflow$ of any equilibrium state-action measure.
Consequently, for all $\occ,\occ'\in\Eset$,
$\cost(\occmarg)=\cost(\marginal{\occ'})=\eqcost$.
Their variational inequalities also imply
$\ip{\eqcost}{\occ-\occ'}=0$. Therefore, for every $\occ\in\Kinit$, the value
$\costgap(\occ)=\ip{\eqcost}{\occ-\eqocc}$ does not depend on which equilibrium
$\eqocc$ was used in \eqref{eq:equilibrium-cost-gap}.

Every equilibrium belongs to the right-hand side of
\eqref{eq:E-polytope}. Conversely, if $\occ\in\Kinit$, $\occmarg=\eqflow$, and
$\costgap(\occ)=0$, then $\cost(\occmarg)=\eqcost$ and, for any $\occ'\in\Kinit$,
$\ip{\cost(\occmarg)}{\occ'-\occ} =\costgap(\occ')-\costgap(\occ)=\costgap(\occ')\geq0$.
Hence $\occ\in\Eset$. All the constraints in \eqref{eq:E-polytope} are
affine equalities or coordinate nonnegativity inequalities, proving the
polyhedral assertion.
\end{proof}

This common state flow also yields the orthogonality identity needed to prove \eqref{eq:selection-map-invariance}. Since equilibrium
differences have zero state marginals, Lemma~\ref{lem:occupation-orthogonality} in Appendix~\ref{app:occupation-orthogonality} gives,
for every $\occ\in\Kinit$ and all $\occ',\occ''\in\Eset$,
\begin{equation}\label{eq:equilibrium-orthogonality}
  \ip{\cost(\occmarg)}{\occ'-\occ''}
    =\ip{\eqcost}{\occ'-\occ''}=0,
\end{equation}
where the last equality follows from the independence of $\costgap$
from the reference equilibrium.

%% file: sections/proof/entropy_properties.tex
\subsubsection{Conditional entropy}
\label{subsec:entropy-properties}
The next lemma collects the Bregman identity and the decomposition of $\KLH$ used for equilibrium selection
in Proposition~\ref{thm:selection}, together with the coercivity and comparison bounds used for the convergence
rates in Theorem~\ref{thm:main}. We use the conditional entropy geometry of
\citet{moreno2024}, with state-action measures of mass one at each time. These properties require no
assumptions on the costs.
Derivatives of $\entgen$, defined in~\eqref{eq:psi}, are taken in $\R^\admissible$ and extended
by zero outside $\admissible$.

\begin{restatable}[Entropy identities and coercivity, {\citealt{moreno2024}}]{lemma}{restateEntropyProperties}\label{lem:entropy}
Let $\Kinit$ be the polytope of state-action measures associated with the fixed
initial law $\initlaw$ and population-independent transition kernels $\trans$ of
Section~\ref{subsec:setting}.
For every $\occ\in\ri\Kinit$ and $(h,s,a)\in\admissible$, the gradient of $\entgen$ satisfies
\begin{equation}\label{eq:entropy-gradient}
  [\nabla\entgen(\occ)]_h(s,a)=\log\policyentry_h^{\occ}(a\mid s),
\end{equation}
and, for every $\occ\in\ri\Kinit$ and $\occ'\in\Kinit$, its Bregman divergence satisfies
\begin{equation}\label{eq:Bregman}
  \conddiv(\occ',\occ)=\entgen(\occ')-\entgen(\occ)-\ip{\nabla\entgen(\occ)}{\occ'-\occ}.
\end{equation}
Conditional relative entropy and the divergence $\KLH$ defined in
\eqref{eq:aggregate-KL} are related by
\begin{equation}\label{eq:KL-split}
  \KLH(\occ'\|\occ)=\KLH(\marginal{\occ'}\|\occmarg)+\conddiv(\occ',\occ),
\end{equation}
where $\marginal{\occ'},\occmarg$ are the marginals defined in
\eqref{eq:marginals-policy}.
Finally, the following coercivity and comparison bounds hold:
\begin{subequations}\label{eq:entropy-bounds}
\begin{gather}
  \conddiv(\occ',\occ)\geq\frac12\normocc{\occ'-\occ}^2,
    \label{eq:entropy-coercivity}\\
  \conddiv(\occ',\occ)\leq\KLH(\occ'\|\occ)\leq\horizon\conddiv(\occ',\occ).
    \label{eq:entropy-KL-comparison}
\end{gather}
\end{subequations}
\end{restatable}

Appendix~\ref{app:entropy-identities} gives the precise correspondence
with their setting and derives the additional upper bound in
\eqref{eq:entropy-KL-comparison} to prove Lemma~\ref{lem:entropy}.

%% file: sections/proof/entropic_selection.tex
\subsection{Proof of Proposition~\ref{thm:selection}}
\label{subsec:entropic-selection}
We first identify the unique equilibrium projection of $\mpiter{1}$.
We then establish proximal stationarity and use it to show that every update
preserves this projection. For uniform policy initialization, we conclude that the selected equilibrium maximizes conditional entropy.

\begin{proof}
\textbf{Existence and uniqueness of the projection.}
All equilibria share the same state flow $\eqflow$ by Lemma~\ref{lem:equilibrium-geometry}. For a
fixed reference $\occ\in\ri\Kinit$, the decomposition~\eqref{eq:KL-split} therefore gives, for every $\occ'\in\Eset$,
\begin{equation}\label{eq:projection-equivalence}
  \conddiv(\occ',\occ)=\KLH(\occ'\|\occ)-\KLH(\eqflow\|\occmarg).
\end{equation}
The last term is constant over $\occ' \in \Eset$, so conditional relative entropy and $\KLH$ have the same minimizers.
The standard I-projection theorem, with a rescaling $1/\horizon$, gives a unique minimizer $\selectionmap(\occ)$ whose support is the union of all equilibrium supports \citep[Theorem~3.1, p.~440]{csiszar2004}.
Applying Lemma~\ref{lem:ri-affine} to the polytope
\eqref{eq:E-polytope} therefore gives $\selectionmap(\occ)\in\ri\Eset$.

\textbf{Proximal stationarity.}
For a finite cost vector $\costvector$ and a reference $\occ\in\ri\Kinit$,
let $\occ^+\coloneqq\proxop_{\occ}(\costvector)$.
Lemma~\ref{lem:bellman-prox} ensures that $\occ^+\in\ri\Kinit$,
so every iterate $\mpiter{k}$ and predictor $\mppred{k}$ remains in the relative interior.
The proximal objective
$f(\occ')\coloneqq\stepsize\ip{\costvector}{\occ'}+\conddiv(\occ',\occ)$
is convex. Since $\occ^+$ is strictly positive on $\admissible$,
its expression is differentiable in a neighborhood of $\occ^+$
in $\R^\admissible$.
By the Bregman identity \eqref{eq:Bregman}, its gradient at $\occ^+$ is
$\stepsize\costvector+\nabla\entgen(\occ^+)-\nabla\entgen(\occ)$.
Recall that $\Kinit-\Kinit=\{\occ'-\occ'':\occ',\occ''\in\Kinit\}$
and that $\spanop(\Kinit-\Kinit)$ is the vector space generated by
these differences, parallel to the affine hull of $\Kinit$.
Applying Lemma~\ref{lem:relative-stationarity} with $C=\Kinit$,
$x=\occ^+$, and $v=\occ'-\occ''\in\spanop(\Kinit-\Kinit)$ therefore gives,
for every $\occ',\occ''\in\Kinit$,
\begin{equation}\label{eq:prox-affine-stationarity}
  \ip{\stepsize\costvector+\nabla\entgen(\occ^+)-\nabla\entgen(\occ)}{\occ'-\occ''}=0.
\end{equation}

\textbf{Projection invariance.} For $k\geq1$, apply \eqref{eq:prox-affine-stationarity} to the
corrector with $\occ=\mpiter{k}$, $\occ^+=\mpiter{k+1}$ and
$\costvector=\cost(\iterflow{\midindex{k}})$. For $\occ',\occ''\in\Eset$, orthogonality
\eqref{eq:equilibrium-orthogonality} gives
$\ip{\nabla\entgen(\mpiter{k+1})-\nabla\entgen(\mpiter{k})}{\occ'-\occ''}=0$.
By the Bregman identity~\eqref{eq:Bregman},
$\conddiv(\occ',\occ)-\conddiv(\occ'',\occ) =\entgen(\occ')-\entgen(\occ'')-\ip{\nabla\entgen(\occ)}{\occ'-\occ''}$.
This difference is therefore unchanged by each corrector update:
\begin{equation}\label{eq:projection-invariant}
  \conddiv(\occ',\mpiter{k+1})-\conddiv(\occ'',\mpiter{k+1})
   =\conddiv(\occ',\mpiter{k})-\conddiv(\occ'',\mpiter{k}).
\end{equation}
Write $\selected\coloneqq\selectionmap(\mpiter{1})$,
with $\selectionmap$ defined in \eqref{eq:selected-q}.
Setting $\occ''=\selected$ in \eqref{eq:projection-invariant} and a simple induction give,
for every $\occ'\in\Eset$,
$\conddiv(\occ',\mpiter{k})-\conddiv(\selected,\mpiter{k})
=\conddiv(\occ',\mpiter{1})-\conddiv(\selected,\mpiter{1})\geq0$.
Hence, the minimizer $\occ'$ of the left side is the same as for the right side,
directly leading to $\selectionmap(\mpiter{k})=\selectionmap(\mpiter{1})$.
Together with \eqref{eq:projection-equivalence}, this proves
\eqref{eq:selection-map-invariance}.
\end{proof}

Recall that the uniform policy initialization specified after
Proposition~\ref{thm:selection} is $\mpiter{1}=\measuremap(\policy^1)$.
Since every feasible state-action measure has total mass $\horizon$, we obtain for every
$\occ'\in\Kinit$,
\begin{equation}\label{eq:uniform-initialization}
\begin{aligned}
  \conddiv(\occ',\mpiter{1})
    &=\sum_{h,s,a}\occentry'_h(s,a)\log\policyentry_h^{\occ'}(a\mid s)+\horizon\log|\Aset|\\
    &=\horizon\log|\Aset|+\entgen(\occ').
\end{aligned}
\end{equation}
Thus the unique minimizer $\selectionmap(\mpiter{1})$ of
$\conddiv(\cdot,\mpiter{1})$ over $\Eset$ is also the unique maximizer
of conditional entropy $-\entgen$ on this set, as asserted after
Proposition~\ref{thm:selection}.

%% file: sections/proof/descent.tex
\subsection{Proof of Theorem~\ref{thm:main}}
\label{subsec:strong-convergence-proof}
Throughout this subsection, $\oplip>0$ satisfies
\eqref{eq:operator-Lipschitz} and $0<\stepsize<1/\oplip$.

\subsubsection{Quadratic growth and Mirror-Prox descent}
\label{subsec:descent}
We first measure departure from equilibrium through the state marginals and the cost gap. Hoffman's lemma~\citep{hoffman1952} recalled in Lemma~\ref{lem:Hoffman} converts these quantities into
quadratic growth toward $\Eset$, which we then combine with the Mirror-Prox descent inequality.
For every $\occ\in\Kinit$, define
\begin{equation}\label{eq:residuals}
  \Rmu(\occ)\coloneqq\left(\sum_{h=0}^{\horizon-1}\normone{\occmargentry_h-\eqflowentry_h}^2\right)^{1/2},
  \qquad
  \residual(\occ)\coloneqq\monoconst\Rmu(\occ)^2+\costgap(\occ),
\end{equation}
where $\eqflow$ and $\costgap$ are defined in
Section~\ref{subsec:equilibrium-geometry}.
The residual is a lower bound on the variational inequality pairing. Indeed, by strong monotonicity~\eqref{eq:occupation-monotonicity},
for every $\occ\in\Kinit$
and $\occ'\in\Eset$,
\begin{equation}\label{eq:residual-growth}
\begin{aligned}
  \ip{\cost(\occmarg)}{\occ-\occ'}
  &=\ip{\cost(\occmarg)-\eqcost}{\occ-\occ'}
    +\costgap(\occ) \\
  &\geq\monoconst\Rmu(\occ)^2+\costgap(\occ)
   =\residual(\occ).
\end{aligned}
\end{equation}

We measure distance to $\Eset$ in the state-action measure norm, writing $\dist(\occ,\Eset)\coloneqq\inf_{\occ'\in\Eset}\normocc{\occ-\occ'}$.
Applying Lemma~\ref{lem:Hoffman} to the affine
characterization \eqref{eq:E-polytope} gives, after conversion to our
norms, a constant $\CH>0$ depending only on the game such that,
for every $\occ\in\Kinit$,
\begin{equation}\label{eq:Hoffman-main}
  \dist(\occ,\Eset)\leq\CH\bigl(\Rmu(\occ)+\costgap(\occ)\bigr).
\end{equation}
Appendix~\ref{app:hoffman-affine} gives the affine formulation and norm conversions underlying
\eqref{eq:Hoffman-main}.
An explicit choice for $\CH$ is given in
\eqref{eq:structural-Hoffman}, whose proof is detailed in
Appendix~\ref{app:hoffman-structural}.

The Hoffman bound yields quadratic growth of the residual toward
the equilibrium set.

\begin{lemma}[Quadratic growth toward the equilibrium set]
\label{lem:Hoffman-growth}
Fix a reference equilibrium $\eqocc\in\Eset$ and $\monoconst>0$,
with cost gap \eqref{eq:equilibrium-cost-gap} and residuals
\eqref{eq:residuals}.
Suppose that the cost normalization~\eqref{eq:cost-normalization}
holds and that $\CH>0$ satisfies \eqref{eq:Hoffman-main}.
There exists $\bH>0$, depending only on the game, such that,
for every $\occ\in\Kinit$,
\begin{equation}\label{eq:quadratic-growth}
  \residual(\occ)\geq\bH\dist(\occ,\Eset)^2.
\end{equation}
\end{lemma}
\begin{proof}
Fix $\occ\in\Kinit$.
Since the costs lie in $[0,1]$ and every feasible state-action measure
has total mass $\horizon$, both $\ip{\eqcost}{\occ}$ and
$\ip{\eqcost}{\eqocc}$ belong to $[0,\horizon]$.
Optimality of the reference equilibrium therefore gives
$0\leq\costgap(\occ)\leq\horizon$.
By the Cauchy--Schwarz inequality,
\begin{equation}\label{eq:weighted-residual-CS}
\begin{aligned}
  \bigl(\Rmu(\occ)+\costgap(\occ)\bigr)^2
    &\leq\bigl(\monoconst^{-1}+\costgap(\occ)\bigr)
      \bigl(\monoconst\Rmu(\occ)^2+\costgap(\occ)\bigr)\\
    &\leq(\monoconst^{-1}+\horizon)\residual(\occ).
\end{aligned}
\end{equation}
Combining \eqref{eq:weighted-residual-CS} with \eqref{eq:Hoffman-main}
yields
$\dist(\occ,\Eset)^2
 \leq\CH^2\bigl(\Rmu(\occ)+\costgap(\occ)\bigr)^2
 \leq\CH^2(\monoconst^{-1}+\horizon)\residual(\occ)$.
Rearranging proves \eqref{eq:quadratic-growth} with a positive
constant depending only on the game.
\end{proof}

Fix such a game-dependent constant $\bH>0$ for the rest of the proof.
An explicit choice for $\bH$ is given in
\eqref{eq:structural-growth}, whose proof is detailed in
Appendix~\ref{app:hoffman-structural}.
Under Assumption~\ref{ass:strong-monotonicity},
combining \eqref{eq:residual-growth} with \eqref{eq:quadratic-growth}
gives the estimate needed for the Mirror-Prox descent argument: for every $\occ\in\Kinit$ and $\occ'\in\Eset$, $\ip{\cost(\occmarg)}{\occ-\occ'} \geq\residual(\occ)\geq\bH\dist(\occ,\Eset)^2$.

Recall $\gap_1$ and $\massmin$ from \eqref{eq:initial-rate-data}.
For every $k\geq1$, denote
\begin{equation}\label{eq:selection-constants}
  \gap_k\coloneqq\conddiv(\selectionmap(\mpiter{1}),\mpiter{k}).
\end{equation}
Combining the residual quadratic growth bound with the two proximal steps yields the following positive descent coefficient:
\begin{equation}\label{eq:main-constants}
  \descentconst\coloneqq\left(\frac1{\stepsize\bH}
       +\frac{2}{1-(\stepsize\oplip)^2}\right)^{-1}.
\end{equation}
\begin{lemma}[Descent toward the equilibrium set]\label{lem:descent}
Suppose Assumptions~\ref{ass:lipschitz} and~\ref{ass:strong-monotonicity}
hold. Let $\oplip>0$ satisfy \eqref{eq:operator-Lipschitz}, and let
$(\mpiter{k},\mppred{k})_{k\geq1}$ be generated by \eqref{eq:MP}
with $\mpiter{1}\in\ri\Kinit$ and $0<\stepsize<1/\oplip$.
For every $k\geq1$,
\begin{equation}\label{eq:distance-descent}
  \gap_k-\gap_{k+1}
    \geq\descentconst\dist(\mpiter{k},\Eset)^2,
  \qquad
  \normocc{\mppred{k}-\mpiter{k}}^2
    \leq\frac{2(\gap_k-\gap_{k+1})}{1-(\stepsize\oplip)^2}.
\end{equation}
\end{lemma}
\begin{proof}
Fix $k\geq1$.
Write $\selected\coloneqq\selectionmap(\mpiter{1})$.
By \eqref{eq:Bregman} and \eqref{eq:entropy-coercivity}, the regularizer
$\entgen$ has Bregman divergence $\conddiv$ and is $1$-strongly convex on
$\Kinit$ with respect to $\normocc{\cdot}$. The inequality for two proximal steps of
\citet[Lemma~A.6]{azizian2024}, applied to \eqref{eq:MP}
with step size $\stepsize$, common reference $\mpiter{k}$, and
comparison point $\selected$, gives
\begin{equation}\label{eq:MP-two-step-descent}
  \gap_k-\gap_{k+1}
    \geq\stepsize\ip{\cost(\iterflow{\midindex{k}})}{\mppred{k}-\selected}
          +\frac12\normocc{\mppred{k}-\mpiter{k}}^2
          -\frac{\stepsize^2}{2}
          \normcost{\cost(\iterflow{\midindex{k}})-\cost(\iterflow{k})}^2.
\end{equation}
Now, let $\proxcurvature\coloneqq\bigl(1-(\stepsize\oplip)^2\bigr)/2>0$.
Applying the Lipschitz estimate \eqref{eq:operator-Lipschitz} and the residual bound
\eqref{eq:residual-growth} to \eqref{eq:MP-two-step-descent} gives the first inequality below.
The quadratic growth bound \eqref{eq:quadratic-growth} gives the second:
\begin{equation}\label{eq:predictor-descent}
\begin{aligned}
  \gap_k-\gap_{k+1}
    &\geq\stepsize\residual(\mppred{k})
          +\proxcurvature\normocc{\mppred{k}-\mpiter{k}}^2
       \\
    &\geq\stepsize\bH\dist(\mppred{k},\Eset)^2
          +\proxcurvature\normocc{\mppred{k}-\mpiter{k}}^2.
\end{aligned}
\end{equation}

Since $\residual(\mppred{k})\geq0$, the first line of
\eqref{eq:predictor-descent} proves the second bound in \eqref{eq:distance-descent}.
Finally, we transfer this estimate from the predictor to the current iterate. The triangle inequality gives
$\dist(\mpiter{k},\Eset)\leq\dist(\mppred{k},\Eset)
+\normocc{\mppred{k}-\mpiter{k}}$.
For every $\lambda,\beta>0$, the Cauchy--Schwarz inequality yields
$\bigl(\dist(\mppred{k},\Eset)
+\normocc{\mppred{k}-\mpiter{k}}\bigr)^2
\leq(\lambda^{-1}+\beta^{-1})
\bigl(\lambda\dist(\mppred{k},\Eset)^2
+\beta\normocc{\mppred{k}-\mpiter{k}}^2\bigr)$.
Taking $\lambda=\stepsize\bH$ and $\beta=\proxcurvature$,
and using \eqref{eq:main-constants},
we obtain
$\stepsize\bH\dist(\mppred{k},\Eset)^2
+\proxcurvature\normocc{\mppred{k}-\mpiter{k}}^2
\geq\descentconst\bigl(\dist(\mppred{k},\Eset)
+\normocc{\mppred{k}-\mpiter{k}}\bigr)^2
\geq\descentconst\dist(\mpiter{k},\Eset)^2$.
Combining this inequality with \eqref{eq:predictor-descent} proves
the first bound in \eqref{eq:distance-descent}.
\end{proof}

%% file: sections/proof/local_comparison.tex
\subsubsection{Local comparison of divergence and distance}
\label{subsec:local-comparison}

We now relate the descent toward $\Eset$ to the divergence from $\selectionmap(\mpiter{1})$. The classical
KL-$\chi^2$ inequality gives local upper bounds on finite-alphabet KL divergence \citep[Lemma~2.7, p.~90]{tsybakov2009}.
\citet[Lemma~E.1]{bayraktar2026} use this inequality near a fixed equilibrium without full support. Here, the invariance in \eqref{eq:selection-map-invariance} allows us to formulate the comparison in terms of distance
to the possibly non-singleton set $\Eset$.

Fix $\occ\in\ri\Kinit$ with
$\selectionmap(\occ)=\selectionmap(\mpiter{1})$.
By compactness of $\Eset$, choose any $\occ'\in\Eset$ such that
$\normocc{\occ'-\occ}=\dist(\occ,\Eset)$.
If $\occ\in\Eset$, its unique $\KLH$ projection is $\occ=\selectionmap(\mpiter{1})$ and the comparison is immediate, so we assume $\occ\notin\Eset$ below.

For each $h\in\{0,\ldots,\horizon-1\}$, let
$\admissible_h\coloneqq\{(s,a):(h,s,a)\in\admissible\}$ be the set of reachable
state-action pairs at time $h$. Since both $\occ'$ and $\occ$ have mass one in each time slice, $\sum_{(s,a)\in\admissible_h}(\occentry'_h(s,a)-\occentry_h(s,a))=0$ and it follows
\begin{equation}\label{eq:slice-cancellations}
\begin{aligned}
  &\sum_{(s,a)\in\admissible_h}\pos{\occentry'_h(s,a)-\occentry_h(s,a)}
   =\sum_{(s,a)\in\admissible_h}\pos{\occentry_h(s,a)-\occentry'_h(s,a)}
   =\frac12\normone{\occentry'_h-\occentry_h}\leq\frac{\dist(\occ,\Eset)}2.
\end{aligned}
\end{equation}
These identities imply the following bounds for every coordinate $i=(h,s,a)\in\admissible$ and time slice:
\begin{equation}\label{eq:coordinate-square-bounds}
  |\occentry'_i-\occentry_i|\leq\frac{\dist(\occ,\Eset)}2,
  \qquad
  \normtwo{\occentry'_h-\occentry_h}^2\leq\frac12\normone{\occentry'_h-\occentry_h}^2,
  \qquad
  \sum_{i\in\admissible}(\occentry'_i-\occentry_i)^2\leq\frac\horizon2\,\dist(\occ,\Eset)^2.
\end{equation}
For the middle inequality, bound the sum of squares separately on the
positive and negative coordinates by the square of their respective sums.

\begin{lemma}[Positivity on the selected support]\label{lem:support-bound}
Suppose Assumptions~\ref{ass:lipschitz} and~\ref{ass:strong-monotonicity}
hold. Let $\occ\in\ri\Kinit$ satisfy
$\selectionmap(\occ)=\selectionmap(\mpiter{1})$.
If the locality assumption $\dist(\occ,\Eset)\leq\massmin/(1+\sqrt{\horizon})$ holds, then, for every $i\in\supp(\selectionmap(\mpiter{1}))$,
\begin{equation}\label{eq:selected-support-bound}
  \occentry_i\geq (\selectionmap(\mpiter{1}))_i/2.
\end{equation}
\end{lemma}
\begin{proof}
Write $\selected\coloneqq\selectionmap(\occ)=\selectionmap(\mpiter{1})$.
Choose any $\occ'\in\Eset$ such that
$\normocc{\occ'-\occ}=\dist(\occ,\Eset)$.
For every $i\in\eqsupport$, let
$T_i\coloneqq(\occentry'_i-\selectedentry_i)\log(\selectedentry_i/\occentry_i)$.
Lemma~\ref{lem:projection-stationarity} gives
\begin{equation}\label{eq:T-sum-zero}
  \sum_{i\in \eqsupport}T_i=0.
\end{equation}
Identity \eqref{eq:T-sum-zero} holds for every $\occ'\in\Eset$.
We show that the locality assumption makes it incompatible with
$\occentry_j\leq\selectedentry_j/2$ for any $j\in\eqsupport$.

\textbf{1. Bound on the positive terms.}
Since the logarithm is strictly increasing, $T_i>0$ if and only if
$\selectedentry_i$ lies strictly between $\occentry'_i$ and $\occentry_i$.
For such an index, $|\occentry'_i-\selectedentry_i|+|\selectedentry_i-\occentry_i|=|\occentry'_i-\occentry_i|$.
By \eqref{eq:coordinate-square-bounds} and $\selectedentry_i\geq\massmin$,
we also have $\min(\selectedentry_i,\occentry_i)\geq\massmin-\dist(\occ,\Eset)/2>0$.
Using the logarithm inequality
$|\log\selectedentry_i-\log\occentry_i|\leq|\selectedentry_i-\occentry_i|/\min(\selectedentry_i,\occentry_i)$, $ab\leq(a+b)^2/4$, then summing and using
\eqref{eq:coordinate-square-bounds} gives the bound below
\begin{equation}\label{eq:positive-T-bound}
\begin{aligned}
  \sum_{\{i\in \eqsupport:T_i>0\}}T_i
       &\leq\frac{\horizon\dist(\occ,\Eset)^2}
                 {8(\massmin-\dist(\occ,\Eset)/2)}.
\end{aligned}
\end{equation}

\textbf{2. Coordinatewise bound by contradiction.}
Fix $j\in\eqsupport$. If $\occentry_j\geq\selectedentry_j$,
the conclusion is immediate. Assume now that $\occentry_j<\selectedentry_j$.
Stationarity \eqref{eq:T-sum-zero} requires
$T_j\geq-\sum_{\{i\in\eqsupport:T_i>0\}}T_i$, regardless of the sign of $T_j$.
Together with \eqref{eq:positive-T-bound}, this gives the lower bound below.
For the upper bound, use $\occentry'_j\leq\occentry_j+\dist(\occ,\Eset)/2$
from \eqref{eq:coordinate-square-bounds} and $\log(\selectedentry_j/\occentry_j)>0$:
\begin{equation}\label{eq:negative-T-bound}
  -\frac{\horizon\dist(\occ,\Eset)^2}{8(\massmin-\dist(\occ,\Eset)/2)}
     \leq T_j
     \leq\left(\frac{\dist(\occ,\Eset)}{2}-(\selectedentry_j-\occentry_j)\right)
             \log\frac{\selectedentry_j}{\occentry_j}.
\end{equation}

Suppose, for the sake of contradiction, that $\occentry_j\leq\selectedentry_j/2$.
Then $\selectedentry_j-\occentry_j\geq\massmin/2$ and
$\log(\selectedentry_j/\occentry_j)>1/2$.
Since $\sqrt{\horizon}\,\dist(\occ,\Eset)\leq\massmin-\dist(\occ,\Eset)$,
the two bounds in \eqref{eq:negative-T-bound} imply that $T_j$ is both strictly greater
and strictly smaller than $-(\massmin-\dist(\occ,\Eset))/4$, yielding our contradiction.
Thus, $\occentry_j>\selectedentry_j/2$ in the remaining case as well,
which proves \eqref{eq:selected-support-bound}.
\end{proof}

\begin{lemma}[Linear-quadratic local comparison]\label{lem:local-KL}
Suppose Assumptions~\ref{ass:lipschitz} and~\ref{ass:strong-monotonicity}
hold. Let $\occ\in\ri\Kinit$ satisfy
$\selectionmap(\occ)=\selectionmap(\mpiter{1})$.
If $\dist(\occ,\Eset)\leq\massmin/(1+\sqrt{\horizon})$, then
\begin{equation}\label{eq:local-KL-bound}
  \conddiv(\selectionmap(\mpiter{1}),\occ)
    \leq\frac\horizon2\,\dist(\occ,\Eset)
       +\frac\horizon\massmin\,\dist(\occ,\Eset)^2.
\end{equation}
\end{lemma}
\begin{proof}
Write $\selected\coloneqq\selectionmap(\occ)=\selectionmap(\mpiter{1})$.
With $\occ'$ as above,
projection optimality and \eqref{eq:entropy-KL-comparison} give
$\conddiv(\selected,\occ)\leq\conddiv(\occ',\occ)\leq\KLH(\occ'\|\occ)$.
Since $\occ\in\ri\Kinit$, the KL-$\chi^2$ bound \citep[Lemma~2.7, p.~90]{tsybakov2009}
applied to the probability vectors in each time slice and summed over time gives
$\KLH(\occ'\|\occ)\leq\sum_{i\in\admissible}(\occentry'_i-\occentry_i)^2/\occentry_i$.

On $\eqsupport$, Lemma~\ref{lem:support-bound}, $\selectedentry_i\geq\massmin$, and
\eqref{eq:coordinate-square-bounds} imply
\begin{equation}\label{eq:local-KL-on-support}
  \sum_{i\in\eqsupport}\frac{(\occentry'_i-\occentry_i)^2}{\occentry_i}
    \leq\frac2\massmin\sum_{i\in\eqsupport}(\occentry'_i-\occentry_i)^2
    \leq\frac\horizon\massmin\dist(\occ,\Eset)^2.
\end{equation}

Every equilibrium vanishes outside $\eqsupport$, so, for every
$i\in\admissible\setminus\eqsupport$, $\occentry'_i=0$.
Thus, by \eqref{eq:slice-cancellations},
\begin{equation}\label{eq:local-KL-off-support}
\begin{aligned}
  \sum_{i\in\admissible\setminus\eqsupport}\frac{(\occentry'_i-\occentry_i)^2}{\occentry_i}
    &=\sum_{i\in\admissible\setminus\eqsupport}\occentry_i
      \leq\sum_{h=0}^{\horizon-1}\sum_{(s,a)\in\admissible_h}\pos{\occentry_h(s,a)-\occentry'_h(s,a)}
      \leq\frac\horizon2\dist(\occ,\Eset).
\end{aligned}
\end{equation}
Combining \eqref{eq:local-KL-on-support} and \eqref{eq:local-KL-off-support}
proves \eqref{eq:local-KL-bound}.
\end{proof}

When $\supp(\selectionmap(\mpiter{1}))=\admissible$, the sum in \eqref{eq:local-KL-off-support} is empty.
Under the distance condition of Lemma~\ref{lem:local-KL},
\eqref{eq:local-KL-on-support} therefore yields the sharper comparison
$\conddiv(\selectionmap(\mpiter{1}),\occ)\leq(\horizon/\massmin)\,\dist(\occ,\Eset)^2$.
Combined with \eqref{eq:distance-descent}, this gives the geometric
convergence stated in Proposition~\ref{prop:full-support-geometric-rates}.
The proof and an explicit contraction factor are given in
Appendix~\ref{app:full-support-geometric-rates}.

%% file: sections/proof/recurrence.tex
\subsubsection{Global recurrence and convergence rate}\label{subsec:recurrence}
The local comparison must now be turned into an estimate valid from the first iteration. We invert
\eqref{eq:local-KL-bound} within its range of validity and use the complementary distance bound outside this range. Combining the
two cases with \eqref{eq:distance-descent} gives the following global recurrence.

\begin{lemma}[Global truncated recurrence]\label{lem:global-recurrence}
Suppose Assumptions~\ref{ass:lipschitz} and~\ref{ass:strong-monotonicity}
hold. Let $\oplip>0$ satisfy \eqref{eq:operator-Lipschitz}, and let
$(\mpiter{k},\mppred{k})_{k\geq1}$ be generated by \eqref{eq:MP}
with $\mpiter{1}\in\ri\Kinit$ and $0<\stepsize<1/\oplip$.
For every $k\geq1$,
\begin{equation}\label{eq:truncated-proof}
  \gap_k-\gap_{k+1}\geq\descentconst
     \min\left\{\frac{\massmin^2}{(1+\sqrt{\horizon})^2},\
       \frac{16\gap_k^2}
            {\horizon^2\left(1+\sqrt{1+\frac{16\gap_k}
                                              {\horizon\massmin}}\right)^2}\right\}.
\end{equation}
\end{lemma}
\begin{proof}
If $\dist(\mpiter{k},\Eset)\leq\massmin/(1+\sqrt{\horizon})$, Lemma~\ref{lem:local-KL} gives
$\gap_k\leq(\horizon/2)\dist(\mpiter{k},\Eset) +(\horizon/\massmin)\dist(\mpiter{k},\Eset)^2$.
Solving this quadratic inequality for $\dist(\mpiter{k},\Eset)$ and combining
it with the alternative $\dist(\mpiter{k},\Eset)>\massmin/(1+\sqrt{\horizon})$
gives
$\dist(\mpiter{k},\Eset)\geq
\min\{\massmin/(1+\sqrt{\horizon}),\,
4\gap_k/(\horizon(1+\sqrt{1+16\gap_k/(\horizon\massmin)}))\}$.
Combining this bound with the descent inequality~\eqref{eq:distance-descent}
proves the claim.
\end{proof}
The next lemma converts \eqref{eq:truncated-proof} into an explicit
$1/k$ bound valid from the first iteration.

\begin{lemma}[Rate for the scalar recurrence]\label{lem:scalar-rate}
Let $\horizon\geq1$, $\massmin>0$, and $\descentconst>0$.
Define
\begin{equation}\label{eq:finite-time-constant}
  \divrateconstant
    \coloneqq\max\left\{\gap_1,\,
                 \frac{\horizon^2}{16\descentconst}
                    \left(1+\sqrt{1+\frac{16\gap_1}
                                         {\horizon\massmin}}\right)^2,\,
                 \frac{(1+\sqrt{\horizon})^2\gap_1^2}
                      {\descentconst\massmin^2}\right\}.
\end{equation}
Then, for every $k\geq1$,
\begin{equation}\label{eq:global-rate-proof}
  \gap_k\leq\frac{\gap_1}{1+(k-1)\gap_1/\divrateconstant}
          \leq\frac{\divrateconstant}{k}.
\end{equation}
\end{lemma}
\begin{proof}
The recurrence~\eqref{eq:truncated-proof} implies
$0\leq\gap_k\leq\gap_1$ for every $k\geq1$.
For the Mirror-Prox sequence, the initial divergence $\gap_1$ is
finite because $\mpiter{1}$ is positive on $\admissible$.
Both terms on the right-hand side of
\eqref{eq:truncated-proof}, including the factor $\descentconst$,
are at least $\gap_k^2/\divrateconstant$. Hence, for every $k\geq1$,
$0\leq\gap_{k+1}\leq\gap_k-\gap_k^2/\divrateconstant$.
We apply the scalar recurrence bound of
\citet[Lemma~6, p.~46]{polyak1987} in the formulation for nonnegative
sequences given by \citet[Lemma~A.1]{azizian2024}, with exponent $r=1$
and constant coefficient $1/\divrateconstant$.
This gives the first inequality in \eqref{eq:global-rate-proof},
the second follows from $\gap_1\leq\divrateconstant$.
\end{proof}

Apply Lemma~\ref{lem:scalar-rate} with
$\massmin$ and $\descentconst$ defined in
\eqref{eq:initial-rate-data} and \eqref{eq:main-constants}, respectively.
Lemma~\ref{lem:global-recurrence} supplies the recurrence and hence establishes the divergence bound in
Theorem~\ref{thm:main}. Coercivity \eqref{eq:entropy-coercivity} then gives $\normocc{\mpiter{k}-\selectionmap(\mpiter{1})}^2 \leq2\gap_k \leq2\divrateconstant/k$.
This proves $\mpiter{k}\to\selectionmap(\mpiter{1})$ and provides a preliminary $O(k^{-1/2})$ bound in state-action measure norm.
Section~\ref{subsec:occupation-rate} strengthens this estimate to the $O(k^{-1})$ norm bound in \eqref{eq:finite-time-main}.

%% file: sections/proof/occupation_rate.tex
\subsubsection{Norm rate and completion of the proof}
\label{subsec:occupation-rate}
We now sharpen the preliminary norm estimate to obtain the state-action measure bound in
\eqref{eq:finite-time-main}. The argument separates mass outside $\supp(\selectionmap(\mpiter{1}))$
from motion on the face supported by $\selectionmap(\mpiter{1})$. Lemma~\ref{lem:support-retraction} bounds
the former by the divergence $\gap_k=\conddiv(\selectionmap(\mpiter{1}),\mpiter{k})$ and shows that restriction to this face preserves the selected equilibrium projection.
Lemma~\ref{lem:occupation-recurrence} then combines contraction on the face with stability of the proximal operator to control the full iteration.

By Proposition~\ref{thm:selection}, for every initialization
$\mpiter{1}\in\ri\Kinit$,
$\supp(\selectionmap(\mpiter{1}))=\bigcup_{\occ'\in\Eset}\supp(\occ')$.
This support is therefore independent of the initialization, and we define
the corresponding face by
\begin{equation}\label{eq:selected-face}
  \Kinitcirc\coloneqq
    \{\occ\in\Kinit:\supp(\occ)\subseteq\supp(\selectionmap(\mpiter{1}))\}.
\end{equation}
For $\occ\in\ri\Kinit$ and each $(h,s)$ with
$\marginalentry{\selectionmap(\mpiter{1})}_h(s)>0$, define the total mass
outside the selected support and the conditional exit probabilities by
\begin{equation}\label{eq:restriction-masses}
  \omega(\occ)\coloneqq
    \sum_{i\in\admissible\setminus\supp(\selectionmap(\mpiter{1}))}\occentry_i,
  \qquad
  \beta_h^{\occ}(s)\coloneqq
    \sum_{a:(\selectionmap(\mpiter{1}))_h(s,a)=0}
      \policyentry_h^{\occ}(a\mid s).
\end{equation}
We construct the state-action measure $\widetilde{\occ}$ by removing these actions, renormalizing the remaining probabilities, and applying the flow recursion
\eqref{eq:occupation-forward}. Thus, for each such $(h,s)$ and every $a\in\Aset$,
\begin{equation}\label{eq:support-retraction}
  \policyentry_h^{\tilde{\occ}}(a\mid s)\coloneqq
  \begin{cases}
    \policyentry_h^{\occ}(a\mid s)/(1-\beta_h^{\occ}(s)),
       &(\selectionmap(\mpiter{1}))_h(s,a)>0,\\
    0,&(\selectionmap(\mpiter{1}))_h(s,a)=0.
  \end{cases}
\end{equation}
With this construction, $\widetilde{\occ}$ is well defined in $\ri\Kinitcirc$.
For the iterates, $\widetilde{\occ}^{k}$ denotes the restriction of $\mpiter{k}$.

The next lemma bounds the change in state-action measure caused by this restriction
and shows that it preserves the conditional entropy projection of the iterates onto $\Eset$.
\begin{lemma}[Restriction to the selected support]\label{lem:support-retraction}
Suppose Assumptions~\ref{ass:lipschitz} and~\ref{ass:strong-monotonicity}
hold, with the fixed initialization $\mpiter{1}\in\ri\Kinit$.
For every $\occ\in\ri\Kinit$, with $\widetilde{\occ}$ defined in~\eqref{eq:support-retraction},
\begin{equation}\label{eq:support-mass-bounds}
  \omega(\occ)\leq\horizon\conddiv(\selectionmap(\mpiter{1}),\occ),
  \qquad
  \normocc{\occ-\widetilde{\occ}}\leq2\omega(\occ).
\end{equation}
Moreover, along the Mirror-Prox iterates defined by \eqref{eq:MP},
for every $k\geq1$,
\begin{equation}\label{eq:retracted-projection}
  \selectionmap(\mpiter{k})=\selectionmap(\mpiter{1})
    =\argmin_{\occ'\in\Eset}\conddiv(\occ',\widetilde{\occ}^{k}),
  \qquad
  \conddiv(\selectionmap(\mpiter{1}),\widetilde{\occ}^{k})
    \leq\conddiv(\selectionmap(\mpiter{1}),\mpiter{k}).
\end{equation}
\end{lemma}
\begin{proof}
Write $\selected\coloneqq\selectionmap(\mpiter{1})$.
We first bound the mass outside the selected support, then control the change in measure by a coupling argument, and finally prove \eqref{eq:retracted-projection}.

\textbf{1. Bound on the mass outside the support.}
On $\eqsupport$, the measures $\selected$ and $\occ$ have respective
masses $\horizon$ and $\horizon-\omega(\occ)>0$.
The log-sum inequality \citep[Theorem~2.7.1]{cover2006} gives
\begin{equation}\label{eq:support-mass-log-sum}
  \KLH(\selected\|\occ)
    =\sum_{i\in\eqsupport}\selectedentry_i
       \log\frac{\selectedentry_i}{\occentry_i}
    \geq-\horizon\log\left(1-\frac{\omega(\occ)}\horizon\right).
\end{equation}
Combining \eqref{eq:support-mass-log-sum} with
$-\log(1-t)\geq t$ for $0\leq t<1$ and
\eqref{eq:entropy-KL-comparison} proves the first bound in
\eqref{eq:support-mass-bounds}.

\textbf{2. Control of the change in measure.}
We construct the coupled trajectories $(\statevar_h,\actionvar_h)_h$ and
$(\widetilde\statevar_h,\widetilde\actionvar_h)_h$ with marginal laws
$\policy^{\occ}$ and $\policy^{\tilde{\occ}}$ in the following way.
Both start from the same state drawn from $\initlaw$.
As long as the trajectories are identical, draw
$\actionvar_h$ from $\policyentry_h^{\occ}(\cdot\mid\statevar_h)$.
If $\selectedentry_h(\statevar_h,\actionvar_h)>0$, share the action and transition draws.
Otherwise draw the second action $\widetilde\actionvar_h$ from \eqref{eq:support-retraction}, then
continue independently under the respective policies and transition kernels $\trans$.

The marginal law of the policy induced by the trajectory $(\statevar_h,\actionvar_h)$ is obviously $\policyentry_h^{\occ}$. For the marginal of $(\widetilde\statevar_h,\widetilde\actionvar_h)$, note that at a common state $s$ before the trajectories differ, the second action has the required law:
for $\selectedentry_h(s,a)>0$, its probability is
\begin{equation}\label{eq:coupled-action-law}
  \policyentry_h^{\occ}(a\mid s)
    +\beta_h^{\occ}(s)\frac{\policyentry_h^{\occ}(a\mid s)}{1-\beta_h^{\occ}(s)}
    =\frac{\policyentry_h^{\occ}(a\mid s)}{1-\beta_h^{\occ}(s)}
    =\policyentry_h^{\tilde{\occ}}(a\mid s).
\end{equation}
Let $\tau$ be the first time $\selectedentry_h(\statevar_h,\actionvar_h)=0$, with the convention $\tau=+\infty$ if none, and let $\Law$ denote the coupling law.
The trajectories coincide whenever $h<\tau$, thus, for every $h\in\{0,\ldots,\horizon-1\}$,
$\Law((\statevar_h,\actionvar_h)
\neq(\widetilde\statevar_h,\widetilde\actionvar_h))\leq\Law(\tau\leq h)$.
The union bound gives
$\Law(\tau\leq h)\leq\sum_{t=0}^h
\Law(\selectedentry_t(\statevar_t,\actionvar_t)=0)$.
This sum equals
$\sum_{t=0}^h\sum_{s,a:\selectedentry_t(s,a)=0}\occentry_t(s,a)\leq\omega(\occ)$.
By construction, the two state-action pairs $(\statevar_h,\actionvar_h)$ and $(\widetilde\statevar_h,\widetilde\actionvar_h)$ have respective laws $\occentry_h$ and
$\widetilde{\occentry}_h$. For every $h\in\{0,\ldots,\horizon-1\}$,
Jensen's inequality gives
\begin{equation}\label{eq:coupled-occupation-bound}
\begin{aligned}
 \normone{\occentry_h-\widetilde{\occentry}_h}
 &=\sum_{s,a}\left|
   \Expect\left[
     \mathbf1_{\{(\statevar_h,\actionvar_h)=(s,a)\}}
     -\mathbf1_{\{(\widetilde\statevar_h,\widetilde\actionvar_h)=(s,a)\}}
   \right]\right|\\
 &\leq\Expect\left[
   \sum_{s,a}\left|
     \mathbf1_{\{(\statevar_h,\actionvar_h)=(s,a)\}}
     -\mathbf1_{\{(\widetilde\statevar_h,\widetilde\actionvar_h)=(s,a)\}}
   \right|\right]\\
 &=2\Law\bigl((\statevar_h,\actionvar_h)
       \neq(\widetilde\statevar_h,\widetilde\actionvar_h)\bigr)
   \leq2\omega(\occ).
\end{aligned}
\end{equation}
Taking the maximum over $h$ in \eqref{eq:coupled-occupation-bound}
proves the second bound in \eqref{eq:support-mass-bounds}.

\textbf{3. Preservation of the equilibrium projection.}
Fix $k\geq1$. Proposition~\ref{thm:selection} gives
$\selectionmap(\mpiter{k})=\selected$.
For every $\occ'\in\Eset$, \eqref{eq:E-polytope} and
\eqref{eq:support-retraction} give
\begin{equation}\label{eq:retraction-divergence-identity}
  \conddiv(\occ',\mpiter{k})=\conddiv(\occ',\widetilde{\occ}^{k})
    -\sum_{h,s:\marginalentry{\selected}_h(s)>0}
      \marginalentry{\selected}_h(s)\log(1-\beta_h^{\mpiter{k}}(s)).
\end{equation}
The correction is nonnegative and independent of $\occ'$, so both
divergences have the same minimizer $\selected$ over $\Eset$.
Evaluating \eqref{eq:retraction-divergence-identity} at $\occ'=\selected$
also gives the divergence bound in \eqref{eq:retracted-projection}.
\end{proof}

Recall $\gap_k$ from \eqref{eq:selection-constants}.
For every $k\geq1$, define
$e_k\coloneqq\sqrt{\conddiv(\selectionmap(\mpiter{1}),\widetilde{\occ}^{k})}$.

\begin{lemma}[Contraction with an outside-support error]
\label{lem:occupation-recurrence}
Suppose that the assumptions of Theorem~\ref{thm:main} hold. With $\massmin$ from \eqref{eq:initial-rate-data} and
$\descentconst$ from \eqref{eq:main-constants}, define
\begin{equation}\label{eq:support-local-constants}
\begin{aligned}
  \overline g&\coloneqq
       \frac{\massmin^2(1-(\stepsize\oplip)^2)}{512\horizon^4},\\
  D&\coloneqq
       \horizon(20\horizon^2+\oplip(12\horizon+2))
       \sqrt{3\horizon/\massmin}.
\end{aligned}
\end{equation}
Then, for every $k\geq1$ such that $\gap_k\leq\overline g$,
\begin{equation}\label{eq:occupation-recurrence}
  e_{k+1}
      \leq\sqrt{1-\descentconst\massmin/\horizon}\,e_k
          +\stepsize D\gap_k.
\end{equation}
\end{lemma}
\begin{proof}
We use the contraction and stability estimates of
Lemmas~\ref{lem:face-stability} and~\ref{lem:weighted-bellman} in
Appendix~\ref{app:convergence-auxiliary}.
We first verify the hypotheses needed to apply them.
Write $\selected\coloneqq\selectionmap(\mpiter{1})$ and recall that
$\massmin=\min_{i\in\eqsupport}\selectedentry_i>0$ by
\eqref{eq:initial-rate-data}. Fix $k$ with $\gap_k\leq\overline g$.
For $\occ\in\ri\Kinitcirc$ and $\costvector\in\R^\admissible$,
define the restricted proximal operator by
\begin{equation}\label{eq:face-prox}
  \restrictedproxop{\selected}_{\occ}(\costvector)
    \coloneqq\argmin_{\occ'\in\Kinitcirc}
         \{\stepsize\ip{\costvector}{\occ'}+\conddiv(\occ',\occ)\}.
\end{equation}
Lemma~\ref{lem:bellman-prox}, applied to the restricted action sets,
ensures a unique minimizer in $\ri\Kinitcirc$.
For this fixed $k$, define the predictor and corrector from $\widetilde{\occ}^{k}$:
\begin{equation}\label{eq:restricted-MP}
\begin{aligned}
  \widehat{\occ}^{k+\frac12}
    &\coloneqq\restrictedproxop{\selected}_{\tilde{\occ}^{k}}
      (\cost(\marginal{\tilde{\occ}^{k}})),\\
  \widehat{\occ}^{k+1}
    &\coloneqq\restrictedproxop{\selected}_{\tilde{\occ}^{k}}
      (\cost(\marginal{\hat{\occ}^{k+\frac12}})).
\end{aligned}
\end{equation}

\textbf{1. Verification of the hypotheses.}
For $\occ\in\ri\Kinit$, define the maximal conditional exit probability
\begin{equation}\label{eq:restriction-beta}
  \beta(\occ)\coloneqq
    \max_{h,s:\marginalentry{\selected}_h(s)>0}\beta_h^{\occ}(s).
\end{equation}
By \eqref{eq:retracted-projection}, $\selected$ is the
equilibrium projection of $\widetilde{\occ}^{k}$.
We verify the following bounds:
\begin{subequations}\label{eq:restricted-local-conditions}
\begin{align}
  \max\{\normocc{\mpiter{k}-\selected},\normocc{\widetilde{\occ}^{k}-\selected}\}
    &\leq\sqrt{2\gap_k}\leq\frac{\massmin}{1+\sqrt\horizon},
      \label{eq:restricted-reference-distance}\\
  \beta(\mpiter{k})
    &\leq\frac{2\omega(\mpiter{k})}{\massmin}
     \leq\frac{2\horizon\gap_k}{\massmin}\leq\frac1{16\horizon^2},
      \label{eq:restricted-exit-bound}\\
  \normocc{\mppred{k}-\selected}
    &\leq\sqrt{2\gap_k}+\sqrt{\frac{2\gap_k}{1-(\stepsize\oplip)^2}}
     \leq2\sqrt{\frac{2\gap_k}{1-(\stepsize\oplip)^2}}.
      \label{eq:restricted-predictor-distance}
\end{align}
\end{subequations}
For \eqref{eq:restricted-reference-distance}, coercivity \eqref{eq:entropy-coercivity} and
\eqref{eq:retracted-projection} of Lemma~\ref{lem:support-retraction} bound both norms by $\sqrt{2\gap_k}$.
The assumption $\gap_k\leq\overline g$ with $\overline g$ defined in~\eqref{eq:support-local-constants}
then gives
$\sqrt{2\gap_k}\leq\massmin/(16\horizon^2)
\leq\massmin/(1+\sqrt\horizon)\leq\massmin/2$,
using $0<\stepsize\oplip<1$ and $\horizon\geq1$.

To prove \eqref{eq:restricted-exit-bound}, fix $(h,s)$ with $\marginalentry{\selected}_h(s)>0$,
so $\marginalentry{\selected}_h(s)\geq\massmin$.
Marginalization and \eqref{eq:restricted-reference-distance} give
$|\iterflowentry{k}_h(s)-\marginalentry{\selected}_h(s)|
\leq\normocc{\mpiter{k}-\selected}\leq\massmin/2$,
so $\iterflowentry{k}_h(s)\geq\massmin/2$.
By definition,
$\iterflowentry{k}_h(s)\beta_h^{\mpiter{k}}(s)
=\sum_{a:\selectedentry_h(s,a)=0}\mpentry{k}_h(s,a)
\leq\omega(\mpiter{k})$.
Hence $\beta_h^{\mpiter{k}}(s)\leq2\omega(\mpiter{k})/\massmin$.
This bound is uniform in $(h,s)$, so taking the maximum in \eqref{eq:restriction-beta}
and using \eqref{eq:support-mass-bounds} gives the first two inequalities. %
For the %
last inequality, $\gap_k\leq\overline g$ gives
$2\horizon\gap_k/\massmin\leq\massmin/(256\horizon^3)
\leq1/(16\horizon^2)$,
using $0<\stepsize\oplip<1$, $\massmin\leq1$, and $\horizon\geq1$.

For \eqref{eq:restricted-predictor-distance}, the predictor bound in Lemma~\ref{lem:descent} and
$\gap_{k+1}\geq0$ give
$\normocc{\mppred{k}-\mpiter{k}}
\leq\sqrt{2\gap_k/(1-(\stepsize\oplip)^2)}$.
The triangle inequality and \eqref{eq:restricted-reference-distance} yield the sum of square roots.

\medskip

By \eqref{eq:operator-Lipschitz}, both cost vectors in \eqref{eq:MP}
differ from $\eqcost$ in uniform norm by at most
$\epsilon\coloneqq2\oplip\sqrt{2\gap_k/(1-(\stepsize\oplip)^2)}$.
Substituting $\gap_k\leq\overline g$ from \eqref{eq:support-local-constants}
gives $\stepsize\horizon^2\epsilon\leq\massmin\stepsize\oplip/8\leq1/8$,
since $\massmin\leq1$ and $\stepsize\oplip<1$.
Thus \eqref{eq:restricted-local-conditions} and the cost normalization
\eqref{eq:cost-normalization} verify the hypotheses for contraction
\eqref{eq:face-contraction} at $\widetilde{\occ}^{k}$ and for
Lemma~\ref{lem:weighted-bellman} at both updates in \eqref{eq:MP}.

\textbf{2. Comparison of the two updates.}
At the common reference $\mpiter{k}$, the first and last bounds of
Lemma~\ref{lem:weighted-bellman}, given in \eqref{eq:weighted-bellman-bounds},
apply to the predictor and corrector with their original costs and yield
\begin{equation}\label{eq:fixed-cost-restriction-errors}
\begin{aligned}
  \normocc{\mppred{k}
    -\restrictedproxop{\selected}_{\tilde{\occ}^{k}}(\cost(\iterflow{k}))}
    &\leq12\horizon\omega(\mpiter{k}),\\
  \normocc{\widetilde{\occ}^{k+1}
    -\restrictedproxop{\selected}_{\tilde{\occ}^{k}}(\cost(\iterflow{\midindex{k}}))}
    &\leq20\horizon\min\{1,\stepsize\horizon\}\,\omega(\mpiter{k}).
\end{aligned}
\end{equation}
We then compare these restricted proximal points with the updates in
\eqref{eq:restricted-MP}. Combining \eqref{eq:fixed-cost-restriction-errors}
with the triangle inequality and cost stability \eqref{eq:face-cost-stability},
and using \eqref{eq:operator-Lipschitz}, \eqref{eq:support-mass-bounds},
and $\stepsize\oplip<1$, gives
\begin{equation}\label{eq:restricted-step-error}
\begin{aligned}
  \normocc{\mppred{k}-\widehat{\occ}^{k+\frac12}}
    &\leq12\horizon\omega(\mpiter{k})
       +\stepsize\oplip\normocc{\mpiter{k}-\widetilde{\occ}^{k}}
     \leq(12\horizon+2)\omega(\mpiter{k}),\\
  \normocc{\widetilde{\occ}^{k+1}-\widehat{\occ}^{k+1}}
    &\leq20\horizon\min\{1,\stepsize\horizon\}\,\omega(\mpiter{k})
       +\stepsize\oplip\normocc{\mppred{k}-\widehat{\occ}^{k+\frac12}}\\
    &\leq\stepsize(20\horizon^2+\oplip(12\horizon+2))\omega(\mpiter{k}).
\end{aligned}
\end{equation}

\textbf{3. Recurrence.}
By \eqref{eq:face-contraction},
$\conddiv(\selected,\widehat{\occ}^{k+1})
\leq(1-\descentconst\massmin/\horizon)\conddiv(\selected,\widetilde{\occ}^{k})
\leq\gap_k$.
Also, \eqref{eq:retracted-projection} and Lemma~\ref{lem:descent} give
$\conddiv(\selected,\widetilde{\occ}^{k+1})\leq\gap_{k+1}\leq\gap_k$.
Coercivity therefore places both outputs within distance
$\sqrt{2\gap_k}\leq\massmin$ of $\selected$.
Applying \eqref{eq:face-root-stability}, then
\eqref{eq:face-contraction} and \eqref{eq:restricted-step-error}, yields
\begin{equation}\label{eq:retracted-step-recurrence}
\begin{aligned}
 e_{k+1}
   &\leq\sqrt{\conddiv(\selected,\widehat{\occ}^{k+1})}
      +\sqrt{3\horizon/\massmin}\,
       \normocc{\widetilde{\occ}^{k+1}-\widehat{\occ}^{k+1}}\\
   &\leq\sqrt{1-\descentconst\massmin/\horizon}\,e_k
      +\stepsize D\gap_k,
\end{aligned}
\end{equation}
where the last bound uses $\omega(\mpiter{k})\leq\horizon\gap_k$ and
$D$ from \eqref{eq:support-local-constants}.
Estimate \eqref{eq:retracted-step-recurrence} proves
\eqref{eq:occupation-recurrence}.
\end{proof}

The next lemma converts \eqref{eq:occupation-recurrence} into an explicit
$1/k$ bound for $e_k$.

\begin{lemma}[Rate for the square-root divergence]\label{lem:forced-linear-rate}
Under the assumptions of Theorem~\ref{thm:main}, with
$\divrateconstant$ defined in \eqref{eq:finite-time-constant}, let
\begin{equation}\label{eq:retracted-rate-constants}
\begin{aligned}
  N&\coloneqq\left\lceil\max\left\{
       \frac{\divrateconstant}{\overline g},
       \frac{2}{1-\sqrt{1-\descentconst\massmin/\horizon}}
       \right\}\right\rceil,\\
  C_e&\coloneqq\max\left\{\sqrt{\divrateconstant N},
       \frac{2\stepsize D\divrateconstant}
            {1-\sqrt{1-\descentconst\massmin/\horizon}}\right\}.
\end{aligned}
\end{equation}
Then for every $k\geq N$,
\begin{equation}\label{eq:forced-linear-rate}
  e_k\leq\frac{C_e}{k}.
\end{equation}
\end{lemma}
\begin{proof}
Lemma~\ref{lem:scalar-rate} gives $\gap_k\leq\divrateconstant/k$.
By the choice of $N$, Lemma~\ref{lem:occupation-recurrence} applies for
$k\geq N$ and yields
$e_{k+1}\leq\sqrt{1-\descentconst\massmin/\horizon}\,e_k
+\stepsize D\divrateconstant/k$.
Also, \eqref{eq:retracted-projection} gives
$e_N\leq\sqrt{\divrateconstant/N}\leq C_e/N$.

If $e_k\leq C_e/k$ for some $k\geq N$, the definition of $C_e$ gives
$e_{k+1}\leq(\sqrt{1-\descentconst\massmin/\horizon}\,C_e
+\stepsize D\divrateconstant)/k
\leq(1+\sqrt{1-\descentconst\massmin/\horizon})C_e/(2k)
\leq C_e/(k+1)$,
since $k+1\geq2/(1-\sqrt{1-\descentconst\massmin/\horizon})$.
Induction proves \eqref{eq:forced-linear-rate}.
\end{proof}

We can now deduce the $1/k$ bound in state-action measure norm.
The triangle inequality, \eqref{eq:support-mass-bounds}, and coercivity
\eqref{eq:entropy-coercivity} give
$\normocc{\mpiter{k}-\selectionmap(\mpiter{1})}
\leq2\horizon\gap_k+\sqrt2\,e_k$ for every $k\geq1$. Set
\begin{equation}\label{eq:occupation-rate-constant}
  C_{\mathrm{occ}}\coloneqq\max\left\{2N,
                    2\horizon\divrateconstant+\sqrt2\,C_e\right\}.
\end{equation}
Using Lemmas~\ref{lem:scalar-rate} and~\ref{lem:forced-linear-rate}
in this estimate yields the norm bound below for $k\geq N$.
For $k<N$, the bound
$\normocc{\mpiter{k}-\selectionmap(\mpiter{1})}\leq2$ and
$C_{\mathrm{occ}}\geq2N$ give the same estimate. Thus, for every $k\geq1$,
\begin{equation}\label{eq:occupation-global-rate}
  \normocc{\mpiter{k}-\selectionmap(\mpiter{1})}
    \leq\frac{C_{\mathrm{occ}}}{k}.
\end{equation}
Lemma~\ref{lem:rate-parameter-dependence}
bounds $\divrateconstant$ and $C_{\mathrm{occ}}$, used respectively in the
divergence estimate \eqref{eq:global-rate-proof} and the norm estimate
\eqref{eq:occupation-global-rate}, by a common game-dependent constant
times explicit factors in the step size and initialization.
Substituting these bounds establishes \eqref{eq:finite-time-main} and completes the proof
of Theorem~\ref{thm:main}.

%% file: sections/conclusion.tex
We have introduced a model-based conditional entropy Mirror-Prox
algorithm for finite-horizon MFGs and established its last-iterate
convergence under Lipschitz costs, population-independent
transitions, and strong monotonicity controlling state marginals.
In particular, the regularization choice for the Mirror-Prox proximal updates allows them to be  computed explicitly by
Bellman and flow recursions. We characterize the limiting equilibrium by the Bregman projection of the initial state-action
measure onto the equilibrium set.
Conditional relative entropy, state-action measure error, and
exploitability satisfy non-asymptotic $O(k^{-1})$ bounds, allowing
non-unique equilibrium state-action measures and non-potential costs.
Full support on reachable coordinates improves all three bounds
to geometric rates.

The numerical experiments illustrate how the limiting equilibrium
depends on initialization and reproduce the exact asymptotics of
the two-state boundary example, which establishes the asymptotic sharpness
of our $O(k^{-1})$ bounds on conditional relative entropy and
state-action measure error.

Further directions include investigating convergence rates under
weak monotonicity and extending the analysis to
state-distribution-dependent transitions, for which the feasible
set of state-action measures depends on the population flow, and may
therefore evolve from one iteration to the next.

%% file: sections/acknowledgment.tex
Funded by the European Union (ERC, Ocean, 101071601). Views and opinions
expressed are however those of the author(s) only and do not necessarily
reflect those of the European Union or the European Research Council
Executive Agency. Neither the European Union nor the granting authority
can be held responsible for them.

This work received government funding administered by the National
Research Agency (ANR) under the France 2030 program ``Hi! PARIS'', grant
number ANR-23-IACL-0005.

Antoine Guillou acknowledges doctoral funding from Hi! PARIS and from the
Fondation Mathématique Jacques Hadamard (FMJH) through the Programme
ExcellencES STeP2, funded by ANR under grant ANR-22-EXES-0013.
He also acknowledges supplementary funding through the ``Chapeau Monge''
doctoral fellowship awarded by École polytechnique.

%% file: appendices/literature_comparison.tex
\section{Extended literature comparison}
\label{app:literature-comparison}

Table~\ref{tab:literature-comparison} compares the methods reviewed in
Section~\ref{subsec:related-work} across stateless, discrete-time, and
continuous-time models.

\begingroup
\setlength{\intextsep}{7pt}
\newcommand{\comparisonYes}{\textcolor{green!50!black}{\ding{52}}}
\newcommand{\comparisonNo}{\textcolor{red!80!black}{\ding{56}}}
\newcommand{\comparisonCell}[1]{\makebox[\linewidth][l]{#1}}
\newcommand{\comparisonHeader}[1]{\parbox[c]{\linewidth}{\raggedright\bfseries #1}}
\begin{table}[H]
  \centering
  \caption{Convergence and selection guarantees for model-based monotone MFGs.}
  \label{tab:literature-comparison}
  \small
  \setlength{\tabcolsep}{2.5pt}
  \renewcommand{\arraystretch}{1.10}
  \begin{tabular}{@{}
    >{\raggedright\arraybackslash}m{\dimexpr0.215\linewidth-5pt\relax}
    >{\raggedright\arraybackslash}m{\dimexpr0.115\linewidth-5pt\relax}
    >{\raggedright\arraybackslash}m{\dimexpr0.095\linewidth-5pt\relax}
    >{\raggedright\arraybackslash}m{\dimexpr0.225\linewidth-5pt\relax}
    >{\raggedright\arraybackslash}m{\dimexpr0.15\linewidth-5pt\relax}
    >{\raggedright\arraybackslash}m{\dimexpr0.095\linewidth-5pt\relax}
    >{\raggedright\arraybackslash}m{\dimexpr0.105\linewidth-5pt\relax}@{}}
  \toprule[1.2pt]
  \comparisonHeader{Reference\\\& method}
  & \comparisonHeader{State\\dynamics}
  & \comparisonHeader{Monot.}
  & \comparisonHeader{Last-iterate\\guarantee}
  & \comparisonHeader{Averaged\\guarantee}
  & \comparisonHeader{Explicit\\update}
  & \comparisonHeader{Limit\\charact.}\\
  \midrule[1.2pt]
  \citet{perrin2020}\newline Fictitious play
  & Discrete time & Weak
  & \comparisonCell{\comparisonNo}
  & $O(t^{-1})$ exploitability.%
  & \comparisonCell{\comparisonYes} & \comparisonCell{\comparisonNo}\\
  \midrule[0.15pt]
  \citet{isobe2025}\newline Entropic proximal point (PP)
  & Discrete time & Weak
  & Asymptotic, no rate.
  & --
  & \comparisonCell{\comparisonNo}
  & \comparisonCell{\comparisonNo}\\
  \addlinespace[3pt]
  \citet{isobe2025}\newline Approximate proximal point (APP)
  & Discrete time & Weak
  & \comparisonCell{\comparisonNo}
  & --
  & \comparisonCell{\comparisonYes}
  & \comparisonCell{\comparisonNo}\\
  \midrule[0.15pt]
  \citet{bayraktar2026}\newline KL Mirror-Prox
  & Stateless & Weak
  & \comparisonCell{\comparisonNo}
  & $O(k^{-1})$ Minty gap.\newline
    $O(k^{-1/2})$ exploitability.
  & \comparisonCell{\comparisonYes} & \comparisonCell{\comparisonNo}\\
  \addlinespace[3pt]
  \citet{bayraktar2026}\newline KL-Tikhonov
  & Stateless & Weak
  & \comparisonCell{\comparisonNo}
  & Asymptotic, no rate.
  & \comparisonCell{\comparisonNo} & \comparisonCell{\comparisonYes}\\
  \midrule[0.15pt]
  \citet{aydin2026}\newline Anchored Euclidean projection
  & Discrete time & Weak
  & $O(k^{-1/2})$ exploitability.
  & -- & \comparisonCell{\comparisonNo} & \comparisonCell{\comparisonYes}\\
  \midrule[0.15pt]
  \citet{perolat2022}\newline Online mirror descent
  & Discrete time & Strict
  & Asymptotic, no rate.%
  & -- & \comparisonCell{\comparisonYes} & \comparisonCell{\comparisonNo}\\
  \midrule[0.15pt]
  \citet{bayraktar2026}\newline KL Mirror-Prox
  & Stateless & Strong
  & $O(k^{-1})$ in $\KL$,\newline $O(k^{-1/2})$ in Wasserstein distance.
  & $O(k^{-1/2})$ in Wasserstein distance.
  & \comparisonCell{\comparisonYes} & Unique\\
  \midrule[0.15pt]
  \citet{bayraktar2026dynamic}\newline Primal-dual KL Mirror-Prox
  & Continuous time & Strong
  & Asymptotic state flow convergence, no rate.
  & $O(k^{-1/2})$ Wasserstein state flow error.
  & \comparisonCell{\comparisonYes} & \comparisonCell{\comparisonNo}\\
  \midrule[1.2pt]
  \textbf{This work}\newline Conditional entropy Mirror-Prox
  & Discrete time & Strong
  & $O(k^{-1})$:\newline
    Bregman divergence, norm, exploitability.
  & --
  & \comparisonCell{\comparisonYes} & \comparisonCell{\comparisonYes}\\
  \bottomrule[1.2pt]
  \end{tabular}
  \par\vspace{5pt}
  \begin{minipage}{\linewidth}
    \footnotesize
    \textbf{Monot.}: monotonicity.
    \textbf{Limit charact.}: limit characterization.\par
    \comparisonYes: property or guarantee established in the cited work.
    \comparisonNo: not established in the cited work.
  \end{minipage}
\end{table}
\endgroup

%% file: appendices/mirror_prox_algorithms.tex
\noindent\begin{minipage}{\textwidth}
\section{Pseudocodes for \texorpdfstring{\eqref{eq:MP} and \eqref{eq:prox}}{(\ref{eq:MP}) and (\ref{eq:prox})}}
\label{app:mirror-prox}
Algorithm~\ref{alg:entropic-mirror-prox} implements \eqref{eq:MP}.
Its proximal steps are evaluated by Algorithm~\ref{alg:bellman-prox},
whose derivation and correctness are given in Appendix~\ref{app:bellman}.

\begin{algorithm}[H]
  \caption{Entropic Mirror-Prox for finite-horizon mean-field games}
  \label{alg:entropic-mirror-prox}

  \small
  \begin{algorithmic}[1]
    \Require Game data
      $(\Sset,\Aset,\horizon,\initlaw,\trans,\cost)$,
      number of updates $\numupdates\geq1$, step size $\stepsize>0$.
    \Ensure Last state-action measure $\mpiter{\numupdates+1}$.

    \State For every $h\in\{0,\ldots,\horizon-1\}$ and $(s,a)\in\Sset\times\Aset$, set
      $\policyentry_h^1(a\mid s)\gets 1/|\Aset|$.
    \State Compute
      $\mpiter{1}\gets\measuremap(\policy^1)$
      using \eqref{eq:occupation-forward}.

    \For{$k=1,\ldots,\numupdates$}
      \State For every $h\in\{0,\ldots,\horizon-1\}$ and $s\in\Sset$, set
        $\iterflowentry{k}_h(s)\gets
        \displaystyle\sum_{a\in\Aset}
        \mpentry{k}_h(s,a)$.

      \State For every $h\in\{0,\ldots,\horizon-1\}$ and $(s,a)\in\Sset\times\Aset$, set
        $\itercostentry{k}_h(s,a)\gets
        \stagecost_h(s,a,\iterflowentry{k}_h)$.

      \State
        $\mppred{k}\gets
        \proxop_{\mpiter{k}}(\itercost{k})$.
        \Comment{Predictor}

      \State For every $h\in\{0,\ldots,\horizon-1\}$ and $s\in\Sset$, set
        $\iterflowentry{\midindex{k}}_h(s)\gets
        \displaystyle\sum_{a\in\Aset}
        \predentry{k}_h(s,a)$.

      \State For every $h\in\{0,\ldots,\horizon-1\}$ and $(s,a)\in\Sset\times\Aset$, set
        $\itercostentry{\midindex{k}}_h(s,a)\gets
        \stagecost_h(s,a,\iterflowentry{\midindex{k}}_h)$.

      \State
        $\mpiter{k+1}\gets
        \proxop_{\mpiter{k}}(\itercost{\midindex{k}})$.
        \Comment{Corrector}
    \EndFor

    \State \Return $\mpiter{\numupdates+1}$.
  \end{algorithmic}
\end{algorithm}

\begin{algorithm}[H]
  \caption{Computation of $\proxop_{\occ}(\costvector)$ by Bellman recursion}\label{alg:bellman-prox}
  \small
  \begin{algorithmic}[1]

  \Require Reference state-action measure $\occ\in\ri\Kinit$, %
           cost vector $\costvector$, step size $\stepsize>0$,
           initial law $\initlaw$ and transition kernels $\trans$.
  \Ensure State-action measure $\occ^+=\proxop_{\occ}(\costvector)$. %

  \Statex \textit{All formulas apply to all indicated state %
  and action indices.}

  \Statex \textbf{Reference policy} %
  \State $\occmargentry_h(s)\gets %
      \displaystyle\sum_{a\in\Aset}\occentry_h(s,a)$.
  \State $\policyentry_h^{\occ}(a\mid s)\gets \occentry_h(s,a)/\occmargentry_h(s)$ %
      whenever $\occmargentry_h(s)>0$.
  \State $\policyentry_h^{\occ}(a\mid s)\gets 1/|\Aset|$ %
      on the remaining rows.

  \Statex \textbf{Backward Bellman recursion} %
  \State $\actionvalue_{\horizon-1}(s,a)\gets \costentry_{\horizon-1}(s,a)$. %
  \For{$h\in\{0,\ldots,\horizon-1\}$ in decreasing order}
      \If{$h<\horizon-1$}
          \State $\actionvalue_h(s,a)\gets \costentry_h(s,a) %
              +\displaystyle\sum_{s'\in\Sset}
                  \transentry_h(s'\mid s,a)\valuefun_{h+1}(s')$.
      \EndIf %
      \State $\partition_h(s)\gets %
          \displaystyle\sum_{a\in\Aset}
              \policyentry_h^{\occ}(a\mid s)\exp\!\bigl(-\stepsize\actionvalue_h(s,a)\bigr)$.
      \State $\valuefun_h(s)\gets -\stepsize^{-1}\log \partition_h(s)$. %
      \State $\policyentry_h^{\occ^+}(a\mid s)\gets %
          \displaystyle
          \frac{\policyentry_h^{\occ}(a\mid s)\exp\!\bigl(-\stepsize\actionvalue_h(s,a)\bigr)}
               {\partition_h(s)}$.
  \EndFor %

  \Statex \textbf{Flow recursion} %
  \State $\marginalentry{\occ^+}_0(s)\gets\initentry(s)$. %
  \For{$h\in\{0,\ldots,\horizon-1\}$ in increasing order}
      \State $\occentry^+_h(s,a)\gets %
          \displaystyle\marginalentry{\occ^+}_h(s)\policyentry_h^{\occ^+}(a\mid s)$.
      \If{$h<\horizon-1$}
          \State $\marginalentry{\occ^+}_{h+1}(s')\gets %
              \displaystyle\sum_{s\in\Sset}\sum_{a\in\Aset}
              \marginalentry{\occ^+}_h(s)\policyentry_h^{\occ^+}(a\mid s)\transentry_h(s'\mid s,a)$.
      \EndIf %
  \EndFor %

  \State \Return $\occ^+$. %
  \end{algorithmic}
\end{algorithm}
\end{minipage}

\clearpage

%% file: appendices/occupation_monotonicity.tex
\section{Proof of Lemma~\ref{lem:state-to-occupation}}
\label{app:occupation-monotonicity}
\label{app:state-to-occupation}
We show that separability and strong Lasry--Lions monotonicity on
state distributions imply Assumption~\ref{ass:strong-monotonicity}.

\begin{lemma}[A sufficient state-coupling condition]
\label{lem:state-to-occupation}
For every $h\in\{0,\ldots,\horizon-1\}$, suppose that there are functions
$\popcost_h\colon\Sset\times\simplex{\Sset}\to\R$ and
$\indcost_h\colon\Sset\times\Aset\to\R$ such that, for all
$s\in\Sset$, $a\in\Aset$, and $\stateentry\in\simplex{\Sset}$,
\begin{equation}\label{eq:separable-costs}
  \stagecost_h(s,a,\stateentry)
    =\popcost_h(s,\stateentry)+\indcost_h(s,a).
\end{equation}
Suppose further that there is $\monoconst>0$ such that, for every
$h\in\{0,\ldots,\horizon-1\}$ and all $\stateentry,\nu\in\simplex{\Sset}$,
\begin{equation}\label{eq:state-monotonicity}
  \ip{\popcost_h(\cdot,\stateentry)-\popcost_h(\cdot,\nu)}
     {\stateentry-\nu}
    \geq\monoconst\normone{\stateentry-\nu}^2.
\end{equation}
Then Assumption~\ref{ass:strong-monotonicity} holds with the same
constant $\monoconst$.
\end{lemma}
\begin{proof}
For all $\occ,\occ'\in\Kinit$, the individual terms cancel in the
cost difference by \eqref{eq:separable-costs}. Summing over actions
and using the marginal identity~\eqref{eq:marginals-policy} gives
\begin{equation}\label{eq:separable-pairing}
  \ip{\cost(\occmarg)-\cost(\marginal{\occ'})}{\occ-\occ'}
    =\sum_{h=0}^{\horizon-1}
       \ip{\popcost_h(\cdot,\occmargentry_h)-\popcost_h(\cdot,\marginalentry{\occ'}_h)}
          {\occmargentry_h-\marginalentry{\occ'}_h}.
\end{equation}
Applying \eqref{eq:state-monotonicity} to each summand in
\eqref{eq:separable-pairing} proves
\eqref{eq:occupation-monotonicity}.
\end{proof}

%% file: appendices/selection_auxiliary.tex
\section{Auxiliary proofs for Proposition~\ref{thm:selection}}
\label{app:selection-auxiliary}
The proof of Proposition~\ref{thm:selection} is given in
Section~\ref{subsec:entropic-selection}. We collect its entropy,
Bellman, relative-interior, stationarity, and orthogonality results
below. The same entropy and geometric facts are also used in the
proof of Theorem~\ref{thm:main}.

\input{appendices/entropy_and_bellman}

\input{appendices/relative_interior}
\input{appendices/equilibrium_orthogonality}

%% file: appendices/entropy_and_bellman.tex
\Needspace{12\baselineskip}
\subsection{Proof of Lemma~\ref{lem:entropy}}
\label{app:entropy-identities}
\label{app:entropy}
\label{app:trajectory}
Recall that $\entgen$ and $\conddiv$ are defined in
\eqref{eq:psi} and \eqref{eq:Gamma}, respectively.
\recallstatement{\restateEntropyProperties}
\begin{proof}
We first match the conventions of \citet{moreno2024}.
Their model fixes an initial state-action law, whereas ours fixes
only the initial state law $\initlaw$.
Take $N=\horizon$ and give their first transition the law $\initlaw$,
independently of the initial state-action pair.
Their decision time $n=h+1$ then corresponds to our time $h$, with
the same state-action measures and conditional relative entropy.

For the reference $\occ\in\ri\Kinit$, the policy reconstructed in
\eqref{eq:marginals-policy} has positive action probabilities whenever
$\occmargentry_h(s)>0$.
If $\occmargentry_h(s)=0$, state $s$ cannot be reached at time $h$
under any policy, since $\occ$ is positive on every reachable coordinate.
At such a pair $(h,s)$, for every $a\in\Aset$, set
$\policyentry_h^{\occ}(a\mid s)=|\Aset|^{-1}$.
This makes the reference policy positive everywhere, as required in
their setting, without changing the induced measures or $\conddiv$.

With these identifications, \citet[Proposition~4.3 and Appendix~B.2]{moreno2024}
give \eqref{eq:entropy-gradient}--\eqref{eq:Bregman} and
\eqref{eq:entropy-coercivity}, the latter being their Eq.~(23).
Their Lemma~B.1, Eq.~(17), gives \eqref{eq:KL-split}.

It remains to obtain \eqref{eq:entropy-KL-comparison}.
The first inequality follows from \eqref{eq:KL-split} and
nonnegativity of the marginal KL terms.
For the second, let $\occlaw{\occ}$ denote the trajectory law under
$\policy^{\occ}$ of
$(\statevar_0,\actionvar_0,\ldots,\statevar_{\horizon-1},\actionvar_{\horizon-1})$.
Its state-action marginal at time $h$ is $\occentry_h$.
For every $\occ'\in\Kinit$, positivity of the reference policy ensures
$\occlaw{\occ'}\ll\occlaw{\occ}$.
The trajectory identity of
\citet[Lemma~B.1, Eq.~(17)]{moreno2024} reads
\begin{equation}\label{eq:trajectory-KL-identity}
  \KL(\occlaw{\occ'}\|\occlaw{\occ})
    =\occexpect{\occ'}\!\left[
        \sum_{h=0}^{\horizon-1}
        \log\frac{\policyentry_h^{\occ'}(\actionvar_h\mid\statevar_h)}
                  {\policyentry_h^{\occ}(\actionvar_h\mid\statevar_h)}
      \right]
    =\conddiv(\occ',\occ).
\end{equation}
Conditioning each log-ratio on $\statevar_h$ gives the conditional KL
in \eqref{eq:Gamma}, proving the last equality.

For every $h\in\{0,\ldots,\horizon-1\}$, apply the KL chain rule
\citep[Theorem~2.5.3]{cover2006} to the pair
$(\statevar_h,\actionvar_h)$ and the remaining trajectory. This gives
\begin{equation}\label{eq:trajectory-KL-chain-rule}
\begin{aligned}
  \KL(\occlaw{\occ'}\|\occlaw{\occ})
    &=\KL(\occentry'_h\|\occentry_h)\\
    &\quad+\sum_{s,a}\occentry'_h(s,a)\,
      \KL\bigl(
        \occlaw{\occ'}(\cdot\mid\statevar_h=s,\actionvar_h=a)
        \big\|\occlaw{\occ}(\cdot\mid\statevar_h=s,\actionvar_h=a)
      \bigr)\\
    &\geq\KL(\occentry'_h\|\occentry_h),
\end{aligned}
\end{equation}
where terms with $\occentry'_h(s,a)=0$ are omitted and the last
inequality uses nonnegativity of each conditional KL divergence.
Combining \eqref{eq:trajectory-KL-identity} and
\eqref{eq:trajectory-KL-chain-rule}, then summing over $h$, yields
$\KLH(\occ'\|\occ)
=\sum_{h=0}^{\horizon-1}\KL(\occentry'_h\|\occentry_h)
\leq\horizon\conddiv(\occ',\occ)$,
which proves the upper bound in \eqref{eq:entropy-KL-comparison}.
\end{proof}

\Needspace{15\baselineskip}
\subsection{Proof of Lemma~\ref{lem:bellman-prox}}
\label{app:bellman}
We identify the Bellman recursion in Algorithm~\ref{alg:bellman-prox}
with the Bregman proximal operator \eqref{eq:prox}.

\begin{lemma}[Exact Bellman computation of the proximal update]\label{lem:bellman-prox}
Let $\stepsize>0$, $\occ\in\ri\Kinit$, and
$\costvector\in\R^\admissible$, extended by arbitrary finite values
outside $\admissible$.
Algorithm~\ref{alg:bellman-prox} returns the unique minimizer
\begin{equation}\label{eq:bellman-prox-exact}
  \occ^+=\proxop_{\occ}(\costvector)
    =\argmin_{\occ'\in\Kinit}
       \{\stepsize\ip{\costvector}{\occ'}+\conddiv(\occ',\occ)\}
    \in\ri\Kinit.
\end{equation}
\end{lemma}
\begin{proof}
Algorithm~\ref{alg:bellman-prox} takes
$\policyentry_h^{\occ}(a\mid s)=|\Aset|^{-1}$ whenever
$\occmargentry_h(s)=0$, making the reference policy positive everywhere.
Costs outside $\admissible$ do not affect feasible objective values.
By \eqref{eq:policy-measure-bijection}, minimizing
\eqref{eq:prox} is equivalent to the regularized control problem
\begin{equation}\label{eq:prox-control}
  \min_{\policy}\ \Expect^{\policy}\!\left[
       \sum_{h=0}^{\horizon-1}\left(\costentry_h(\statevar_h,\actionvar_h)
        +\frac1\stepsize\log\frac{\policyentry_h(\actionvar_h\mid \statevar_h)}
                                  {\policyentry_h^{\occ}(\actionvar_h\mid \statevar_h)}\right)\right].
\end{equation}
Its objective is
$\stepsize^{-1}(\stepsize\ip{\costvector}{\measuremap(\policy)}
+\conddiv(\measuremap(\policy),\occ))$, by
\eqref{eq:occupation-definition} and the log-ratio representation
\eqref{eq:trajectory-KL-identity}.

Recall that Algorithm~\ref{alg:bellman-prox} computes
$\partition_h(s)=\sum_{a\in\Aset}\policyentry_h^{\occ}(a\mid s)
e^{-\stepsize\actionvalue_h(s,a)}$ and
$\valuefun_h(s)=-\stepsize^{-1}\log\partition_h(s)$.
We prove that, for every
$h\in\{0,\ldots,\horizon-1\}$ and $s\in\Sset$,
\begin{equation}\label{eq:bellman-value-characterization}
  \valuefun_h(s)
    =\min_{(\policyentry_t)_{t=h}^{\horizon-1}}
      \Expect_{h,s}^{\policy}\!\left[
        \sum_{t=h}^{\horizon-1}
        \left(\costentry_t(\statevar_t,\actionvar_t)
        +\frac1\stepsize\log
          \frac{\policyentry_t(\actionvar_t\mid\statevar_t)}
               {\policyentry_t^{\occ}(\actionvar_t\mid\statevar_t)}
        \right)\right],
\end{equation}
where $\Expect_{h,s}^{\policy}$ denotes expectation with initial state
$\statevar_h=s$, policy $\policy$ and kernels $\trans$.

We use the Bellman formulation of
\citet[Theorem~4.1, Eq.~(10)]{moreno2024} in our cost convention
and verify its local minimizers directly through a KL identity.
For every $h\in\{0,\ldots,\horizon-1\}$ and $s\in\Sset$, we first verify
the Bellman equation
\begin{equation}\label{eq:prox-bellman}
  \valuefun_h(s)
    =\min_{p\in\simplex{\Aset}}
       \left\{\sum_{a\in\Aset}p_a\actionvalue_h(s,a)
       +\frac1\stepsize\KL\bigl(p\|\policyentry_h^{\occ}(\cdot\mid s)\bigr)\right\}.
\end{equation}
For every $(s,a)\in\Sset\times\Aset$, recall the terminal $Q$-value
$\actionvalue_{\horizon-1}(s,a)=\costentry_{\horizon-1}(s,a)$ and,
for every $h\in\{0,\ldots,\horizon-2\}$,
$\actionvalue_h(s,a)=\costentry_h(s,a)
+\sum_{s'\in\Sset}\transentry_h(s'\mid s,a)\valuefun_{h+1}(s')$,
the immediate cost plus the expected continuation value.

Backward induction gives finite $\actionvalue_h$, $\valuefun_h$ and
$\partition_h(s)>0$. The updated policy is positive, so its induced
measure satisfies $\occ^+\in\ri\Kinit$ by \eqref{eq:ri-K}.
For every $h\in\{0,\ldots,\horizon-1\}$, $s\in\Sset$, and
$p\in\simplex{\Aset}$, substituting the policy formula of
Algorithm~\ref{alg:bellman-prox} into
$\KL\bigl(p\|\policyentry_h^{\occ^+}(\cdot\mid s)\bigr)$ and using
$\sum_a p_a=1$ and $\log\partition_h(s)=-\stepsize\valuefun_h(s)$ gives,
after rearranging,
\begin{equation}\label{eq:soft-value}
  \sum_{a\in\Aset}p_a\actionvalue_h(s,a)
  +\frac1\stepsize\KL\bigl(p\|\policyentry_h^{\occ}(\cdot\mid s)\bigr)
  =\valuefun_h(s)
   +\frac1\stepsize\KL\bigl(p\|\policyentry_h^{\occ^+}(\cdot\mid s)\bigr).
\end{equation}
Since the final KL term in \eqref{eq:soft-value} is nonnegative and
vanishes only at $p=\policyentry_h^{\occ^+}(\cdot\mid s)$,
the Bellman minimum \eqref{eq:prox-bellman} equals $\valuefun_h(s)$
and is uniquely attained by this distribution.

To pass from this local minimum to optimality over all future policies
in \eqref{eq:bellman-value-characterization}, we use backward induction.
At time $\horizon-1$, the claim follows from \eqref{eq:soft-value}
with $\actionvalue_{\horizon-1}=\costentry_{\horizon-1}$.
Let $h\in\{0,\ldots,\horizon-2\}$ and assume that
\eqref{eq:bellman-value-characterization} holds at time $h+1$, with
the computed policy attaining the minimum in every state.
For every $s\in\Sset$ and policy sequence
$(\policyentry_t)_{t=h}^{\horizon-1}$, let
$p\coloneqq\policyentry_h(\cdot\mid s)$.
Conditioning on $\actionvar_h$ and $\statevar_{h+1}$ and applying
the induction hypothesis gives
\begin{equation}\label{eq:bellman-induction-cost}
\begin{aligned}
  &\Expect_{h,s}^{\policy}\!\left[
    \sum_{t=h}^{\horizon-1}
      \left(\costentry_t(\statevar_t,\actionvar_t)
      +\frac1\stepsize\log
        \frac{\policyentry_t(\actionvar_t\mid\statevar_t)}
             {\policyentry_t^{\occ}(\actionvar_t\mid\statevar_t)}
      \right)\right]\\
  &\quad\geq\sum_{a\in\Aset}p_a
    \left(\costentry_h(s,a)
      +\sum_{s'\in\Sset}\transentry_h(s'\mid s,a)\valuefun_{h+1}(s')\right)
    +\frac1\stepsize\KL\bigl(p\|\policyentry_h^{\occ}(\cdot\mid s)\bigr)\\
  &\quad=\valuefun_h(s)
    +\frac1\stepsize\KL\bigl(p\|\policyentry_h^{\occ^+}(\cdot\mid s)\bigr)
    \geq\valuefun_h(s),
\end{aligned}
\end{equation}
where the equality uses the formula for $\actionvalue_h$ and
\eqref{eq:soft-value}.
The computed policy attains the bound in \eqref{eq:bellman-induction-cost}:
its continuation is optimal by induction and the last KL term vanishes.
This proves \eqref{eq:bellman-value-characterization} at time $h$.
Averaging at time $0$ over $\initlaw$ proves optimality in
\eqref{eq:prox-control}, hence in \eqref{eq:prox}.
By \eqref{eq:Bregman} and strong convexity of $\entgen$, the objective
in \eqref{eq:prox} is strictly convex, giving uniqueness and
\eqref{eq:bellman-prox-exact}.
\end{proof}

%% file: appendices/relative_interior.tex
\subsection{Proof of \texorpdfstring{\eqref{eq:ri-K}}{(\ref{eq:ri-K})}}
\label{app:relative-interior}
The following characterization is a direct consequence of the
relative-interior intersection rule
\citep[Corollary~6.5.1]{rockafellar1970} after restricting to the active
coordinates.

\begin{lemma}[Relative interior of a nonnegative affine set]
\label{lem:ri-affine}
Let $C\coloneqq\{x\in\R^n:x\geq0,\ Ax=b\}$ be nonempty, and define
$J_C\coloneqq\{i:x_i>0\text{ for some }x\in C\}$. Then
\begin{equation}\label{eq:ri-affine-characterization}
  \ri C=\{x\in C:x_i>0\text{ for every }i\in J_C\}.
\end{equation}
\end{lemma}
\begin{proof}
If $J_C=\varnothing$, then $C=\{0\}$ and the claim is immediate.
Otherwise, every coordinate outside $J_C$ is zero throughout $C$.
Deleting these coordinates identifies $C$ with $M\cap D$, where
$D\coloneqq[0,\infty)^{J_C}$ and
$M\coloneqq\{z\in\R^{J_C}:A_{J_C}z=b\}$.
The matrix $A_{J_C}$ consists of the columns of $A$ indexed by $J_C$.

For each $j\in J_C$, choose $x^{(j)}\in C$ with $x_j^{(j)}>0$, and
let $\bar x\coloneqq|J_C|^{-1}\sum_{j\in J_C}x^{(j)}$.
Convexity gives $\bar x\in C$, and for every $i\in J_C$,
$\bar x_i=|J_C|^{-1}\sum_{j\in J_C}x_i^{(j)}
\geq|J_C|^{-1}x_i^{(i)}>0$.
Since $\ri D=(0,\infty)^{J_C}$, this proves that
$\bar x_{J_C}\in M\cap\ri D$.

Applying \citet[Corollary~6.5.1]{rockafellar1970} to the convex set
$D$ and the affine set $M$ therefore gives
$\ri(M\cap D)=M\cap\ri D=M\cap(0,\infty)^{J_C}$.
Reinserting the zero coordinates preserves relative interiors and
yields \eqref{eq:ri-affine-characterization}.
\end{proof}

Applying Lemma~\ref{lem:ri-affine} to $\Kinit$ with active set
$\admissible$ gives \eqref{eq:ri-K}.

\subsection{Proof of Lemma~\ref{lem:projection-stationarity}}
\label{app:stationarity}
The following lemma specializes the convex optimality condition of
\citet[Theorem~27.4]{rockafellar1970} to a point in the relative interior.

\begin{lemma}[Stationarity in the relative interior]
\label{lem:relative-stationarity}
Let $C\subseteq\R^n$ be nonempty and convex, and define
$C-C\coloneqq\{u-v:u,v\in C\}$ and
$L_C\coloneqq\spanop(C-C)$, the vector space parallel to the affine hull of $C$.
Let $x\in\ri C$, and let $f:\R^n\to\R\cup\{+\infty\}$ be a proper
convex function that is finite and differentiable on an open neighborhood
of $x$.
Then $x$ minimizes $f$ over $C$ if and only if, for every $v\in L_C$,
\begin{equation}\label{eq:relative-stationarity}
  \ip{\nabla f(x)}{v}=0.
\end{equation}
\end{lemma}
\begin{proof}
Fix $x\in\ri C$. The normal cone to $C$ at $x$ is
$N_C(x)\coloneqq\{z\in\R^n:
\ip{z}{y-x}\leq0\text{ for every }y\in C\}$.
By the definition of relative interior, $C$ contains a neighborhood of
$x$ in $\aff C=x+L_C$. Thus, for every $v\in L_C$, both
$x+\varepsilon v$ and $x-\varepsilon v$ belong to $C$ for sufficiently
small $\varepsilon>0$.
For every $z\in N_C(x)$, the two normal inequalities imply
$\ip{z}{v}=0$.
Conversely, every vector in $L_C^\perp$ is normal since $y-x\in L_C$
for all $y\in C$. Thus $N_C(x)=L_C^\perp$.

We next check the domain condition for convex optimality.
Let $U$ be an open neighborhood of $x$ on which $f$ is finite and
differentiable. With
$\operatorname{dom}f\coloneqq\{y\in\R^n:f(y)<+\infty\}$, finiteness
on $U$ gives $x\in U\subseteq\operatorname{dom}f$, hence
$x\in\operatorname{int}(\operatorname{dom}f)\subseteq
\ri(\operatorname{dom}f)$.
Together with the assumption $x\in\ri C$, this shows that
$\ri(\operatorname{dom}f)\cap\ri C\neq\varnothing$.
Moreover, convexity and differentiability at $x$ give
$\partial f(x)=\{\nabla f(x)\}$.
The optimality condition in \citet[Theorem~27.4]{rockafellar1970}
therefore states that $x$ minimizes $f$ over $C$ if and only if
$-\nabla f(x)\in N_C(x)$.
Since $N_C(x)=L_C^\perp$, this is equivalent to
\eqref{eq:relative-stationarity}.
\end{proof}

\begin{lemma}[Stationarity of the equilibrium projection]
\label{lem:projection-stationarity}
Suppose Assumptions~\ref{ass:lipschitz} and~\ref{ass:strong-monotonicity}
hold. Let $\occ\in\ri\Kinit$ and recall the selection map
$\selectionmap$ defined in \eqref{eq:selected-q}.
Then, for every $\occ'\in\Eset$,
\begin{equation}\label{eq:projection-stationarity}
  \sum_{i\in\supp(\selectionmap(\occ))}
    (\occentry'_i-(\selectionmap(\occ))_i)
    \log\frac{(\selectionmap(\occ))_i}{\occentry_i}=0.
\end{equation}
\end{lemma}
\begin{proof}
Let $\selected\coloneqq\selectionmap(\occ)$.
By \eqref{eq:projection-equivalence}, $\selected$ minimizes
$\KLH(\cdot\|\occ)$ over $\Eset$.
The support identity in Proposition~\ref{thm:selection} gives
$\eqsupport=\bigcup_{\occ'\in\Eset}\supp(\occ')$.
Applying Lemma~\ref{lem:ri-affine} to \eqref{eq:E-polytope} therefore yields
$\ri\Eset=\{\occ'\in\Eset:\occentry'_i>0
\text{ for every }i\in\eqsupport\}$, in particular $\selected\in\ri\Eset$.
To derive the first-order optimality condition for this minimization problem,
we restrict to the coordinates in $\eqsupport$, since all remaining
coordinates vanish throughout $\Eset$.
The function $f(\occ')\coloneqq\sum_{i\in\eqsupport}
\occentry'_i\log(\occentry'_i/\occentry_i)$ agrees with
$\KLH(\occ'\|\occ)$ on $\Eset$ and is differentiable near $\selected$.
For every $i\in\eqsupport$,
$(\nabla f(\selected))_i=\log(\selectedentry_i/\occentry_i)+1$.
For every $\occ'\in\Eset$, applying Lemma~\ref{lem:relative-stationarity}
with $v=\occ'-\selected$ and using
$\sum_{i\in\eqsupport}(\occentry'_i-\selectedentry_i)=0$
gives \eqref{eq:projection-stationarity}.
\end{proof}

%% file: appendices/equilibrium_orthogonality.tex
\subsection{Proof of Lemma~\ref{lem:occupation-orthogonality}}
\label{app:occupation-orthogonality}
The next consequence of monotonicity uses only the dependence of the
cost vector on state marginals. It is the identity used to prove
\eqref{eq:selection-map-invariance} in Section~\ref{subsec:entropic-selection}.

\begin{lemma}[Orthogonality of cost differences]
\label{lem:occupation-orthogonality}
Suppose Assumption~\ref{ass:lipschitz} holds and the map
$\occ\mapsto\cost(\occmarg)$ is monotone on $\Kinit$.
For all $\occ,\occ'\in\Kinit$ and
$\seq{v}\in\spanop(\Kinit-\Kinit)$ with zero state marginals, meaning
$\sum_{a:(h,s,a)\in\admissible}v_h(s,a)=0$ for every
$h\in\{0,\ldots,\horizon-1\}$ and $s\in\Sset$,
\begin{equation}\label{eq:cost-difference-orthogonality}
  \ip{\cost(\occmarg)-\cost(\marginal{\occ'})}{\seq{v}}=0.
\end{equation}
\end{lemma}
\begin{proof}
First take $\occ,\occ'\in\ri\Kinit$ and, for every $t\in[0,1]$, let
$\occ^t\coloneqq(1-t)\occ+t\occ'$ parameterize their segment.
Since this segment lies in $\ri\Kinit$ and
$\seq{v}\in\spanop(\Kinit-\Kinit)$, there exists $\delta>0$ such that,
for every $t\in[0,1]$, $\occ^t\pm\delta \seq{v}\in\Kinit$.
These two measures have the same state marginals as $\occ^t$.

Fix an integer $n\geq1$ and subdivide $[0,1]$ at the points $j/n$
for $j\in\{0,\ldots,n\}$.
For every $j\in\{0,\ldots,n-1\}$, consecutive measures satisfy
$\occ^{(j+1)/n}-\occ^{j/n}=n^{-1}(\occ'-\occ)$.
Denote
$\seq{\Delta}_j\coloneqq\cost(\marginal{\occ^{(j+1)/n}})
              -\cost(\marginal{\occ^{j/n}})$.
Using this increment, monotonicity applied to $\occ^{(j+1)/n}$ and each of
$\occ^{j/n}\pm\delta \seq{v}$ gives
$\delta|\ip{\seq{\Delta}_j}{\seq{v}}|
\leq n^{-1}\ip{\seq{\Delta}_j}{\occ'-\occ}$.
Summing over $j$ and using the triangle inequality yields
\begin{equation}\label{eq:orthogonality-partition-bound}
  \delta\left|\ip{\cost(\marginal{\occ'})-\cost(\occmarg)}{\seq{v}}\right|
    \leq\frac1n
       \ip{\cost(\marginal{\occ'})-\cost(\occmarg)}{\occ'-\occ}.
\end{equation}
Letting $n\to\infty$ in
\eqref{eq:orthogonality-partition-bound} proves
\eqref{eq:cost-difference-orthogonality} for interior endpoints.
For arbitrary endpoints in $\Kinit$, approximate both by state-action measures
in $\ri\Kinit$ and use continuity from
Assumption~\ref{ass:lipschitz}.
\end{proof}

%% file: appendices/convergence_auxiliary.tex
\section{Auxiliary proofs for Theorem~\ref{thm:main}}
\label{app:convergence-auxiliary}
\label{app:hoffman}
The proof of Theorem~\ref{thm:main} is given in
Section~\ref{subsec:strong-convergence-proof}.
Appendix~\ref{app:hoffman-affine} applies the classical Hoffman bound
to establish the existence of a constant in \eqref{eq:Hoffman-main}.
Appendices~\ref{app:hoffman-gaps}--\ref{app:hoffman-structural} then
construct an explicit choice, combining the Bellman-gap characterization
with a Hoffman-type variant inspired by the relative error bounds of
\citet[Section~2.2]{pena2021}.
Its explicit coefficient is proved in Lemma~\ref{lem:column-Hoffman}
and applied to the flow constraints in
Proposition~\ref{prop:structural-Hoffman}.
Appendices~\ref{app:face-stability} and~\ref{app:weighted-bellman}
provide the proximal stability estimates needed for
Lemma~\ref{lem:occupation-recurrence}.
Lemma~\ref{lem:rate-parameter-dependence} in Appendix~\ref{app:rate-constants}
gives the dependence of the rate constants on the step size and initialization.

Throughout this appendix, the assumptions of Theorem~\ref{thm:main}
hold. Fix an initialization $\mpiter{1}\in\ri\Kinit$, whose selected
equilibrium is $\selectionmap(\mpiter{1})$, as defined in
\eqref{eq:selected-q}.

Recall from Section~\ref{subsec:local-comparison} that, for every
$h\in\{0,\ldots,\horizon-1\}$,
$\admissible_h=\{(s,a)\in\Sset\times\Aset:(h,s,a)\in\admissible\}$
is the set of reachable state-action pairs at time $h$.

\input{appendices/hoffman}

\input{appendices/support_stability}
\input{appendices/rate_constants}

%% file: appendices/hoffman.tex
\subsection{Proof of \texorpdfstring{\eqref{eq:Hoffman-main}}{(\ref{eq:Hoffman-main})}}
\label{app:hoffman-affine}
\label{app:hoffman-norms}
We establish the existence of a constant in \eqref{eq:Hoffman-main}
by applying Hoffman's lemma~\citep{hoffman1952}.
Recall that $\eqflow$ is the common equilibrium state flow,
$\costgap(\occ)=\ip{\eqcost}{\occ-\eqocc}$ for any $\eqocc\in\Eset$,
and $\Rmu(\occ)^2=\sum_{h=0}^{\horizon-1}
\normone{\occmargentry_h-\eqflowentry_h}^2$.
For a vector $v$, let $\pos{v}\coloneqq(\max\{v_i,0\})_i$.

\begin{lemma}[Hoffman error bound]\label{lem:Hoffman}
Let $D\in\R^{p\times n}$. There is a constant $C_2>0$, depending on
$D$ (and on the choice of the norms on $\R^p$ and $\R^n$), such that for every $e\in\R^p$ for which
$\mathcal P_{e}\coloneqq\{u\in\R^n:Du\leq e\}$ is nonempty and every $x\in\R^n$,
\begin{equation}\label{eq:Hoffman-Euclidean}
  \dist_2(x,\mathcal P_{e})
       \leq C_2\normtwo{\pos{Dx-e}}.
\end{equation}
\end{lemma}
We apply Lemma~\ref{lem:Hoffman} to $\Eset$, then convert the residual
and distance norms.
\begin{proof}[Proof of \eqref{eq:Hoffman-main}]
\textbf{Application of Lemma~\ref{lem:Hoffman}.}
We encode each equality by two opposite inequalities. Since
$(t_+)^2+((-t)_+)^2=t^2$, this leaves its squared Euclidean residual
unchanged.
Let $A\in\R^{(\horizon|\Sset|)\times|\admissible|}$ encode the equalities
in \eqref{eq:occupation-polytope}, restricted to the columns in
$\admissible$: its first $|\Sset|$ rows impose the initial law, and
the remaining $(\horizon-1)|\Sset|$ rows enforce flow conservation.
With $b_0\coloneqq(\initlaw^\top,0_{(\horizon-1)|\Sset|}^\top)^\top
\in\R^{\horizon|\Sset|}$, we have
$\Kinit=\{\occ\in\R_+^\admissible:A\occ=b_0\}$.
Let $M\in\R^{(\horizon|\Sset|)\times|\admissible|}$ be the state-flow map,
$(M\occ)_h(s)\coloneqq\sum_a \occentry_h(s,a)=\occmargentry_h(s)$.
With $\beta\coloneqq\ip{\eqcost}{\eqocc}$,
\eqref{eq:E-polytope} becomes
$\Eset=\{\occ\in\R_+^\admissible:A\occ=b_0,\ M\occ=\eqflow,\ \eqcost^\top \occ=\beta\}$.
Represent this set as $\{\occ:D\occ\leq e\}$ with
$D\coloneqq(-\mathrm{Id},A^\top,-A^\top,M^\top,-M^\top,\eqcost,-\eqcost)^\top$
and
$e\coloneqq(0^\top,b_0^\top,-b_0^\top,(\eqflow)^\top,-(\eqflow)^\top,\beta,-\beta)^\top$.
This polyhedron is nonempty by Lemma~\ref{lem:equilibrium-geometry}.
For every $\occ\in\Kinit$, the nonnegativity and flow residuals vanish. Also,
$\eqcost^\top \occ-\beta=\costgap(\occ)\geq0$.
Let $\seq{v}\coloneqq\occmarg-\eqflow$. Then
$\pos{D\occ-e} =\bigl(0,0,0,\pos{\seq{v}},\pos{-\seq{v}},\costgap(\occ),0\bigr)$.
Consequently,
\begin{equation}\label{eq:Hoffman-residual-conversion}
\begin{aligned}
  \normtwo{\pos{D\occ-e}}^2
    &=\sum_{h=0}^{\horizon-1}\normtwo{\occmargentry_h-\eqflowentry_h}^2+\costgap(\occ)^2\\
    &\leq\sum_{h=0}^{\horizon-1}\normone{\occmargentry_h-\eqflowentry_h}^2+\costgap(\occ)^2\\
    &=\Rmu(\occ)^2+\costgap(\occ)^2
     \leq\bigl(\Rmu(\occ)+\costgap(\occ)\bigr)^2.
\end{aligned}
\end{equation}

\textbf{Norm conversion.}
Let $n_*\coloneqq\max_h|\admissible_h|$.
Recall the norm definition~\eqref{eq:norms}. For every vector $\seq{v}$ on $\admissible$,
$\normocc{\seq{v}} =\max_h\normone{v_h} \leq\max_h\sqrt{|\admissible_h|}\normtwo{v_h} \leq\sqrt{n_*}\normtwo{\seq{v}}$.
Taking the infimum over $\Eset$ and using \eqref{eq:Hoffman-Euclidean} and
\eqref{eq:Hoffman-residual-conversion}, we conclude that, for every $\occ\in\Kinit$,
$\dist(\occ,\Eset)\leq\sqrt{n_*}\,C_2 \bigl(\Rmu(\occ)+\costgap(\occ)\bigr)$.
This proves the existence of a constant satisfying
\eqref{eq:Hoffman-main}.
\end{proof}

\subsection{Proof of Lemma~\ref{lem:Bellman-gap-characterization}}\label{app:hoffman-gaps}
To obtain explicit constants, we express the cost gap through Bellman
values at the equilibrium flow.
Fix the state flow to the common equilibrium flow $\eqflow$
and consider the resulting finite-horizon MDP for the representative
agent. Its costs are $\stagecost_h(s,a,\eqflowentry_h)$, evaluated at this same
flow throughout the calculation. For the recursion below, use these costs
for all state-action pairs, including those outside $\admissible_h$.
For every $(s,a)\in\Sset\times\Aset$, define the ordinary, unregularized
Bellman recursion below. The first line gives the terminal values,
the second line applies for every $h\in\{0,\ldots,\horizon-2\}$:
\begin{equation}\label{eq:frozen-Bellman}
\begin{alignedat}{2}
  &\eqactionvalue_{\horizon-1}(s,a)\coloneqq\stagecost_{\horizon-1}(s,a,\eqflowentry_{\horizon-1}),
  &&\qquad\eqvalue_{\horizon-1}(s)\coloneqq\min_{a\in\Aset}\eqactionvalue_{\horizon-1}(s,a),\\
  &\eqactionvalue_h(s,a)\coloneqq\stagecost_h(s,a,\eqflowentry_h)
       +\sum_{s'}\transentry_h(s'\mid s,a)\eqvalue_{h+1}(s'),
  &&\qquad\eqvalue_h(s)\coloneqq\min_{a\in\Aset}\eqactionvalue_h(s,a).
\end{alignedat}
\end{equation}
The quantity $\eqactionvalue_h(s,a)$ is the expected remaining cost of taking
action $a$ at $(h,s)$ and acting optimally thereafter, while
$\eqvalue_h(s)$ is the minimum over the first action.
These unregularized values differ from the entropy-regularized values
$\valuefun$ used to compute a proximal update in Appendix~\ref{app:bellman}.
We define the Bellman suboptimality gaps and their smallest strictly
positive value over the admissible coordinates:
\begin{equation}\label{eq:Bellman-positive-gap}
\begin{gathered}
  \bellmangapentry_h(s,a)\coloneqq\eqactionvalue_h(s,a)-\eqvalue_h(s)\geq0,\\
  \badset\coloneqq\{(h,s,a)\in\admissible:\bellmangapentry_h(s,a)>0\},\qquad
  \badsetstage{h}\coloneqq\{(s,a):(h,s,a)\in\badset\},\\
  \strictgap\coloneqq\min_{(h,s,a)\in\badset}\bellmangapentry_h(s,a).
\end{gathered}
\end{equation}
Thus $\strictgap$ measures the least excess cost among strictly
suboptimal admissible actions against the equilibrium flow, including
their effect on future costs. Actions tied for optimality have zero
gap and are excluded from the minimum.
If $\badset=\varnothing$, let $\strictgap\coloneqq+\infty$. %
Otherwise $\strictgap>0$, since $\badset$ is finite.
This positivity requires no additional assumption, no lower bound
uniform over games is imposed. Below, $\strictgap$ converts the
linear cost residual into a bound on the mass assigned to strictly
suboptimal actions.

For every $\occ\in\Kinit$ and $h\in\{0,\ldots,\horizon-1\}$, define the mass on
positive-gap actions and its maximum over time by
\begin{equation}\label{eq:bad-mass-definition}
  \badmass_h(\occ)\coloneqq
    \sum_{(s,a)\in\badsetstage{h}}\occentry_h(s,a),
  \qquad
  \badmass_\infty(\occ)\coloneqq
    \max_{0\leq h<\horizon}\badmass_h(\occ).
\end{equation}

The following lemma identifies the equilibrium set and bounds the
mass on positive-gap actions through $\costgap$.
\begin{lemma}[Bellman gaps and equilibrium measures]
\label{lem:Bellman-gap-characterization}
Suppose Assumptions~\ref{ass:lipschitz} and~\ref{ass:strong-monotonicity}
hold. For every $\occ\in\Kinit$,
\begin{equation}\label{eq:gap-face}
  \costgap(\occ)=\sum_{(h,s,a)\in\badset}\bellmangapentry_h(s,a)\occentry_h(s,a),
  \qquad
  \Eset=\{\occ\in\Kinit:\occmarg=\eqflow,\ \occ_{\badset}=0\}.
\end{equation}
Moreover,
\begin{equation}\label{eq:bad-mass-bounds}
  \badmass_\infty(\occ)\leq\frac{\costgap(\occ)}{\strictgap},
  \qquad
  \badmass_\infty(\occ)\leq1,
  \qquad
  \badmass_\infty(\occ)^2\leq\frac{\costgap(\occ)}{\strictgap}.
\end{equation}
The bounds use $1/\strictgap=0$ when $\badset=\varnothing$.
\end{lemma}
\begin{proof}
The flow constraints telescope the value terms in \eqref{eq:frozen-Bellman}:
for every $\occ\in\Kinit$,
\begin{equation}\label{eq:Bellman-telescoping}
  \ip{\eqcost}{\occ}
   =\ip{\initlaw}{\bellmanvalue_0^\star}
        +\sum_{(h,s,a)\in\admissible}\bellmangapentry_h(s,a)\occentry_h(s,a).
\end{equation}
This is the finite-horizon performance-difference identity, see
\citet{kakade2002} for its discounted formulation.
A policy choosing a minimizing action in \eqref{eq:frozen-Bellman}
attains the first term. Since $\eqocc$ minimizes
$\ip{\eqcost}{\cdot}$ over $\Kinit$, we have
$\ip{\eqcost}{\eqocc}=\ip{\initlaw}{\bellmanvalue_0^\star}$.
Subtracting this equality from \eqref{eq:Bellman-telescoping} gives
the first identity in \eqref{eq:gap-face}. The second follows from
\eqref{eq:E-polytope}.

If $\badset\ne\varnothing$, then for every
$h\in\{0,\ldots,\horizon-1\}$, \eqref{eq:gap-face} and
\eqref{eq:bad-mass-definition} give
$\costgap(\occ)\geq\strictgap\,\badmass_h(\occ)$.
Taking the maximum over time and using the unit mass of each time
slice proves \eqref{eq:bad-mass-bounds}.
When $\badset=\varnothing$, both $\badmass_\infty$ and $\costgap$
vanish identically, and the same bounds hold with the stated convention.
\end{proof}

A zero Bellman gap does not guarantee that a coordinate belongs to
$\supp(\selectionmap(\mpiter{1}))$: the prescribed flow can force additional zero coordinates.

\subsection{Proof of Lemma~\ref{lem:column-Hoffman}}
\label{app:hoffman-columns}
The following lemma gives a Hoffman-type error bound with the explicit
constant $\sqrt r/\sigma(B)$, uniform over all column subsets.
The general setting is covered by the relative Hoffman bounds of
\citet[Section~2.2, Proposition~5 and Eq.~(17)]{pena2021}.
The proof below establishes this particular coefficient, which need
not be optimal.

\begin{lemma}[Explicit Hoffman bound]\label{lem:column-Hoffman}
Let $B\in\R^{m\times n}$ and $r\coloneqq\operatorname{rank}(B)\geq1$.
For $T\subseteq\{1,\ldots,n\}$, let $B_T$ denote the submatrix of
columns indexed by $T$, and define
\begin{equation}\label{eq:column-conditioning}
  \sigma(B)\coloneqq
    \min_{\substack{T\subseteq\{1,\ldots,n\}\\
                    |T|=r,\ \operatorname{rank}(B_T)=r}}
    \ \min_{\substack{v\in\R^r\\\normtwo{v}=1}}
       \normtwo{B_Tv}>0.
\end{equation}
For every $U\subseteq\{1,\ldots,n\}$ and $b\in\R^m$ with
$\mathcal Q\coloneqq\{u\in\R_+^U:B_Uu=b\}\ne\varnothing$,
the following holds for every $z\in\R_+^U$:
\begin{equation}\label{eq:column-Hoffman}
  \dist_1(z,\mathcal Q)
       \leq\frac{\sqrt r}{\sigma(B)}\normtwo{B_Uz-b}.
\end{equation}
\end{lemma}
\begin{proof}
Choose an $\ell^1$-nearest point $u\in\mathcal Q$ and let $d\coloneqq u-z$.
Such a point exists because $\mathcal Q$ is closed and the distance
objective is coercive. If $d=0$, the assertion is immediate.
Otherwise consider the convex hull
$C\coloneqq\operatorname{conv}\{\operatorname{sign}(d_j)B_j:d_j\ne0\}$.
We claim that $0\notin C$. Indeed, a convex combination of these signed
columns equal to zero would give a nonzero vector $v$ with
$B_Uv=0$, supported on $\supp(d)$ and with the signs of $d$.
For sufficiently small $\varepsilon>0$, every coordinate of
$u-\varepsilon v$ lies between the corresponding coordinates of $u$
and $z$. Hence $u-\varepsilon v\geq0$, it remains in $\mathcal Q$, and
it is strictly closer to $z$ in $\ell^1$, a contradiction.

Let $w$ be a point of smallest Euclidean norm in $C$. Then $w\ne0$ and,
for every $v\in C$, $\ip{w}{v}\geq\normtwo{w}^2$.
By Carath\'eodory's theorem \citep[Theorem~17.1]{rockafellar1970},
$w$ is a convex combination of affinely independent signed columns
in the supporting hyperplane
$\{v:\ip{w}{v}=\normtwo{w}^2\}$.
This hyperplane does not contain the origin and cuts the
$r$-dimensional column space in dimension $r-1$.
There are therefore $t\leq r$ such columns, and they are linearly
independent. Let $\lambda\geq0$ denote their coefficients, so that
$\sum_j\lambda_j=1$.
Extend the corresponding $t$ columns of $B$ to $r$ linearly independent
columns. Padding the signed coefficient vector by zeros and using
\eqref{eq:column-conditioning} gives
$\normtwo{w}\geq\sigma(B)\normtwo{\lambda}\geq\sigma(B)/\sqrt r$.
Finally,
$B_Ud/\normone{d}\in C$, so
$\normtwo{B_Uz-b}/\normone{d} =\normtwo{B_Ud}/\normone{d} \geq\normtwo{w}\geq\sigma(B)/\sqrt r$.
This is \eqref{eq:column-Hoffman}.
\end{proof}

\subsection{Proof of Proposition~\ref{prop:structural-Hoffman}}
\label{app:hoffman-structural}
For every $h\in\{0,\ldots,\horizon-2\}$, define $\flowmatrix_h$ on all
$|\Sset||\Aset|$ coordinates, including those outside $\admissible_h$,
by requiring that $\flowmatrix_hz$ have first block
$(\sum_a z(s,a))_{s\in\Sset}$ and second block
$(\sum_{s,a}\transentry_h(s'\mid s,a)z(s,a))_{s'\in\Sset}$.
Thus its column indexed by $(s,a)$ is
$(\flowmatrix_h)_{s,a}=(e_s^\top,\transentry_h(\cdot\mid s,a)^\top)^\top$,
where $e_s$ is the $s$-th coordinate vector.
The norm of every column is at most $\sqrt2$.
The sums of the first and second blocks of rows agree, so
$1\leq\flowrank_h\coloneqq\operatorname{rank}\flowmatrix_h \leq2|\Sset|-1$.
With $\sigma$ defined in \eqref{eq:column-conditioning}, let
\begin{equation}\label{eq:transition-conditioning}
  \basissingular_h\coloneqq\sigma(\flowmatrix_h),\qquad
  \transcondition\coloneqq
       \max\left\{1,\ \max_{0\leq h<\horizon-1}
                    \frac{\sqrt{\flowrank_h}}{\basissingular_h}\right\}.
\end{equation}
For $\horizon=1$, let $\transcondition\coloneqq1$.
This constant depends only on the transition kernels and the state and
action sets. It is independent of the initial law, the equilibrium
flow, and the costs. In particular, no equilibrium support needs to be
known to define it.

\begin{proposition}[Explicit Hoffman and growth bounds]
\label{prop:structural-Hoffman}
Under Assumptions~\ref{ass:lipschitz} and~\ref{ass:strong-monotonicity},
for every $\occ\in\Kinit$,
\begin{equation}\label{eq:structural-distance}
  \dist(\occ,\Eset)
       \leq\transcondition\Rmu(\occ)
               +(1+\sqrt2\,\transcondition)\badmass_\infty(\occ).
\end{equation}
In particular, an explicit choice in \eqref{eq:Hoffman-main} is
\begin{equation}\label{eq:structural-Hoffman}
  \CHstruct\coloneqq
     \max\left\{\transcondition,
                 \frac{1+\sqrt2\,\transcondition}{\strictgap}\right\}.
\end{equation}
The separated estimate also gives
\begin{equation}\label{eq:structural-growth}
  \residual(\occ)\geq\bstruct\dist(\occ,\Eset)^2,
  \qquad
  \bstruct\coloneqq
    \frac{1}{
       \transcondition^2/\monoconst
          +(1+\sqrt2\,\transcondition)^2/\strictgap}.
\end{equation}
All formulas use $1/\strictgap=0$ when $\badset=\varnothing$.
\end{proposition}
\begin{proof}
At a fixed flow, the constraints in \eqref{eq:gap-face} separate over
time. For every $h\in\{0,\ldots,\horizon-1\}$, let $\mathcal E_h$ consist of nonnegative
vectors on $\admissible_h$, zero on $\badsetstage{h}$, with the following
marginal constraints. For every $h\in\{0,\ldots,\horizon-2\}$, impose
$\flowmatrix_h\occentry^\prime_h=((\eqflowentry_h)^\top,(\eqflowentry_{h+1})^\top)^\top$.
At the terminal time, require, for every $s\in\Sset$,
$\sum_a \occentry'_{\horizon-1}(s,a)=\eqflowentry_{\horizon-1}(s)$.
All these sets are nonempty, and
$\Eset=\prod_{h=0}^{\horizon-1}\mathcal E_h$.
Indeed, the first block prescribes the current marginal, while the
second prescribes the next marginal, so the flow constraints are
automatically satisfied when the slices are assembled.
The initial marginal is $\eqflowentry_0=\initlaw$.
Thus, for our maximum-over-time norm,
$\dist(\occ,\Eset)= \max_{0\leq h<\horizon}\dist_1(\occentry_h,\mathcal E_h)$.

Let $\varepsilon_h\coloneqq\normone{\occmargentry_h-\eqflowentry_h}$.
Remove from $\occentry_h$ its coordinates in $\badsetstage{h}$, writing
$\occentry_h=z_h+v_h$, where $z_h$ retains only zero-gap coordinates and
$\normone{v_h}=\badmass_h(\occ)$ by \eqref{eq:bad-mass-definition}.
For $h<\horizon-1$, feasibility of $\occ$ gives
$\flowmatrix_h\occentry_h=(\occmargentry_h,\occmargentry_{h+1})$.
Therefore the column norm bound yields
$\normtwo{\flowmatrix_hz_h-((\eqflowentry_h)^\top,(\eqflowentry_{h+1})^\top)^\top}
\leq\sqrt{\varepsilon_h^2+\varepsilon_{h+1}^2}+\sqrt2\,\badmass_h(\occ)$.
Apply Lemma~\ref{lem:column-Hoffman} to the subset
$U\coloneqq\admissible_h\setminus\badsetstage{h}$ of columns of
$\flowmatrix_h$. The target is nonempty because $\mathcal E_h$ is.
After reinserting the removed coordinates, we obtain
$\dist_1(\occentry_h,\mathcal E_h) \leq\transcondition \sqrt{\varepsilon_h^2+\varepsilon_{h+1}^2} +(1+\sqrt2\,\transcondition)\badmass_h(\occ)$.

At the terminal time only the state marginal must be corrected.
In each row, nonnegative mass on the allowed actions can be changed
to the prescribed mass with $\ell^1$ cost equal to the absolute
change in row mass. If the prescribed mass is positive, at least one
allowed action exists because $\mathcal E_{\horizon-1}$ is nonempty.
It follows that
$\dist_1(\occentry_{\horizon-1},\mathcal E_{\horizon-1}) \leq\varepsilon_{\horizon-1} +2\badmass_{\horizon-1}(\occ)$.
Together with $\transcondition\geq1$ and
$\sqrt{\varepsilon_h^2+\varepsilon_{h+1}^2}\leq\Rmu(\occ)$,
this proves \eqref{eq:structural-distance}, including $\horizon=1$.
The first bound in \eqref{eq:bad-mass-bounds} then gives
\eqref{eq:structural-Hoffman}.

For the growth bound, retain the two terms separately and use the
last bound in \eqref{eq:bad-mass-bounds}:
$\dist(\occ,\Eset) \leq(\transcondition/\sqrt{\monoconst})\sqrt{\monoconst\Rmu(\occ)^2} +((1+\sqrt2\,\transcondition)/\sqrt{\strictgap})\sqrt{\costgap(\occ)}$.
Cauchy--Schwarz and the definition of $\residual$ prove
\eqref{eq:structural-growth}.
\end{proof}

In \eqref{eq:structural-Hoffman}--\eqref{eq:structural-growth},
$\transcondition$ from \eqref{eq:transition-conditioning} captures the conditioning of the flow constraints,
while $\strictgap$ converts the cost gap into a bound on mass assigned
to strictly suboptimal actions.
Methods for computing or bounding Hoffman constants are developed by
\citet[Section~3]{pena2021}. These computations are not required to run
Mirror-Prox.

%% file: appendices/support_stability.tex
\subsection{Proof of Lemma~\ref{lem:face-stability}}
\label{app:face-stability}
\label{app:support-stability}
Recall the face $\Kinitcirc$ defined in \eqref{eq:selected-face}
and the mass $\omega(\occ)$ outside its support from \eqref{eq:restriction-masses}.
Also recall $\massmin=\min_{i\in\supp(\selectionmap(\mpiter{1}))}(\selectionmap(\mpiter{1}))_i>0$ from
\eqref{eq:initial-rate-data}, the game-dependent growth constant
$\bH$ in \eqref{eq:quadratic-growth}, and the descent coefficient
$\descentconst$ from \eqref{eq:main-constants}.

For a fixed $k\geq1$, recall the restricted predictor and corrector
from \eqref{eq:restricted-MP}, both based at $\widetilde{\occ}^{k}$:
\begin{equation}\label{eq:face-mirror-prox}
\begin{aligned}
  \widehat{\occ}^{k+\frac12}
    &\coloneqq\restrictedproxop{\selectionmap(\mpiter{1})}_{\tilde{\occ}^{k}}
      (\cost(\marginal{\tilde{\occ}^{k}})),\\
  \widehat{\occ}^{k+1}
    &\coloneqq\restrictedproxop{\selectionmap(\mpiter{1})}_{\tilde{\occ}^{k}}
      (\cost(\marginal{\hat{\occ}^{k+\frac12}})).
\end{aligned}
\end{equation}
These are auxiliary updates for this fixed $k$, and
$\widehat{\occ}^{k+1}$ need not coincide with $\widetilde{\occ}^{k+1}$.

The next lemma gives a local contraction for this restricted step and the two stability
bounds needed to compare restricted and unrestricted steps.

\begin{lemma}[Estimates on the selected face]\label{lem:face-stability}
Suppose Assumptions~\ref{ass:lipschitz} and~\ref{ass:strong-monotonicity}
hold, $0<\stepsize<1/\oplip$, and
$\widetilde{\occ}^{k}\in\ri\Kinitcirc$ has conditional entropy projection
$\selectionmap(\mpiter{1})$ onto $\Eset$.
If $\dist(\widetilde{\occ}^{k},\Eset)\leq\massmin/(1+\sqrt\horizon)$, then
\begin{equation}\label{eq:face-contraction}
  \conddiv(\selectionmap(\mpiter{1}),\widehat{\occ}^{k+1})
    \leq(1-\descentconst\massmin/\horizon)\conddiv(\selectionmap(\mpiter{1}),\widetilde{\occ}^{k}).
\end{equation}
For all $\occ,\occ'\in\Kinitcirc$ with
$\max\{\normocc{\occ-\selectionmap(\mpiter{1})},\normocc{\occ'-\selectionmap(\mpiter{1})}\}\leq\massmin$,
\begin{equation}\label{eq:face-root-stability}
  \left|\sqrt{\conddiv(\selectionmap(\mpiter{1}),\occ)}
             -\sqrt{\conddiv(\selectionmap(\mpiter{1}),\occ')}\right|
       \leq\sqrt{3\horizon/\massmin}\,\normocc{\occ-\occ'}.
\end{equation}
For every $\occ\in\ri\Kinitcirc$ and all
$\costvector,\costvector'\in\R^\admissible$,
\begin{equation}\label{eq:face-cost-stability}
  \normocc{\restrictedproxop{\selectionmap(\mpiter{1})}_{\occ}(\costvector)
           -\restrictedproxop{\selectionmap(\mpiter{1})}_{\occ}(\costvector')}
       \leq\stepsize\normcost{\costvector-\costvector'}.
\end{equation}
\end{lemma}
\begin{proof}
Let $\selected\coloneqq\selectionmap(\mpiter{1})$.

\textbf{1. Equilibrium set on the selected face.}
We first show that restricting the variational inequality to $\Kinitcirc$
preserves $\Eset$, so that the projection invariant~\eqref{eq:projection-invariant}
and the descent inequality of Lemma~\ref{lem:descent} remain available.
For the MDP with costs fixed at $\eqcost$, the Bellman gaps
$\bellmangapentry_h(s,a)=\eqactionvalue_h(s,a)-\eqvalue_h(s)\geq0$
are defined in \eqref{eq:Bellman-positive-gap}.
Since $\selected\in\Eset$, \eqref{eq:gap-face} gives
\begin{equation}\label{eq:face-zero-gap-sum}
 \sum_{(h,s,a)\in\admissible}
   \selectedentry_h(s,a)\bellmangapentry_h(s,a)
   =\costgap(\selected)=0.
\end{equation}
Every summand in \eqref{eq:face-zero-gap-sum} is nonnegative, so
$\bellmangapentry_h(s,a)=0$ whenever $\selectedentry_h(s,a)>0$.
Thus \eqref{eq:gap-face} gives $\costgap(\occ)=0$ for every
$\occ\in\Kinitcirc$.
Since Proposition~\ref{thm:selection} gives $\Eset\subseteq\Kinitcirc$,
\eqref{eq:E-polytope} becomes
$\Eset=\{\occ\in\Kinitcirc:\occmarg=\eqflow\}$.

Every member of $\Eset$ solves the restricted variational inequality.
Conversely, if $\occ\in\Kinitcirc$ solves it, testing its inequality
and that of $\selected$ against each other gives
$\ip{\cost(\occmarg)-\eqcost}{\occ-\selected}\leq0$.
Assumption~\ref{ass:strong-monotonicity} forces $\occmarg=\eqflow$,
hence $\occ\in\Eset$ by the preceding characterization.
The restricted equilibrium set is therefore exactly $\Eset$.
The projection invariant~\eqref{eq:projection-invariant} and
Lemma~\ref{lem:descent} apply on this face with the same constants
$\bH$ and $\descentconst$, since the growth and Lipschitz bounds
\eqref{eq:quadratic-growth} and \eqref{eq:operator-Lipschitz}
remain valid on $\Kinitcirc\subseteq\Kinit$.

\textbf{2. Contraction.}
Under the stated distance condition, the proof of
Lemma~\ref{lem:local-KL} applies on the selected support with no
outside-support term, giving
$\conddiv(\selected,\widetilde{\occ}^{k})
\leq(\horizon/\massmin)\dist(\widetilde{\occ}^{k},\Eset)^2$.
Combining this bound with the restricted descent inequality from step~1
proves \eqref{eq:face-contraction} for the iteration \eqref{eq:face-mirror-prox}.

\textbf{3. Stability of the square-root divergence.}
To prove \eqref{eq:face-root-stability}, set
$\occ^\theta\coloneqq(1-\theta)\occ+\theta\occ'$ for $\theta\in[0,1]$.
Convexity gives
$\normocc{\occ^\theta-\selected}
\leq(1-\theta)\normocc{\occ-\selected}
+\theta\normocc{\occ'-\selected}\leq\massmin$.
Equal mass in each time slice gives, as in \eqref{eq:coordinate-square-bounds},
for every $i=(h,s,a)\in\eqsupport$,
$|\occentry_i^\theta-\selectedentry_i|
\leq\normone{\occentry_h^\theta-\selectedentry_h}/2
\leq\massmin/2$.
Since $\selectedentry_i\geq\massmin$, we obtain
$\occentry_i^\theta\geq\selectedentry_i-\massmin/2
\geq\selectedentry_i/2$.

Equal mass gives the same factor $1/2$ for the state marginals.
Since marginalization does not increase the $\ell^1$ distance,
for every $\theta\in[0,1]$, $h\in\{0,\ldots,\horizon-1\}$, and $s\in\Sset$,
\begin{equation}\label{eq:face-marginal-absolute-bound}
\begin{aligned}
 \left|\marginalentry{\occ^\theta}_h(s)
              -\marginalentry{\selected}_h(s)\right|
 &\leq\frac12\normone{\marginalentry{\occ^\theta}_h
                           -\marginalentry{\selected}_h}\\
 &\leq\frac12\normone{\occentry_h^\theta-\selectedentry_h}
 \leq\frac{\massmin}{2}.
\end{aligned}
\end{equation}
If $\marginalentry{\selected}_h(s)>0$, at least one action has
$\selectedentry_h(s,a)\geq\massmin$, so
$\marginalentry{\selected}_h(s)\geq\massmin$.
Thus \eqref{eq:face-marginal-absolute-bound} yields
\begin{equation}\label{eq:face-marginal-relative-bound}
 \frac12\marginalentry{\selected}_h(s)
 \leq\marginalentry{\selected}_h(s)-\frac{\massmin}{2}
 \leq\marginalentry{\occ^\theta}_h(s)
 \leq\marginalentry{\selected}_h(s)+\frac{\massmin}{2}
 \leq\frac32\marginalentry{\selected}_h(s).
\end{equation}
At states with zero marginal under $\selected$, the whole segment has
zero marginal because it lies in $\Kinitcirc$.

For every $\theta\in[0,1]$ and $i=(h,s,a)\in\eqsupport$, denote
$t_i(\theta)\coloneqq\policyentry_h^{\selected}(a\mid s)/
\policyentry_h^{\occ^\theta}(a\mid s)$.
The coordinate lower bound and \eqref{eq:face-marginal-relative-bound}
give $0<t_i(\theta)\leq3$.
Using $t\log t-t+1\geq(t-1)^2/6$ on this interval gives
$\sum_{h,s:\marginalentry{\selected}_h(s)>0}
\marginalentry{\selected}_h(s)
\sum_{a:\selectedentry_h(s,a)>0}
\policyentry_h^{\occ^\theta}(a\mid s)(t_i(\theta)-1)^2
\leq6\conddiv(\selected,\occ^\theta)$.
Differentiating along the segment and applying Cauchy--Schwarz gives
\begin{equation}\label{eq:face-divergence-derivative}
\begin{aligned}
 \left|\frac{d}{d\theta}\conddiv(\selected,\occ^\theta)\right|
 &=\left|\sum_{i=(h,s,a)\in\eqsupport}
   \frac{\marginalentry{\selected}_h(s)}
        {\marginalentry{\occ^\theta}_h(s)}
   (1-t_i(\theta))(\occentry'_i-\occentry_i)\right|\\
 &\leq\sqrt{6\conddiv(\selected,\occ^\theta)}
   \left(\sum_{i=(h,s,a)\in\eqsupport}
     \frac{\marginalentry{\selected}_h(s)(\occentry'_i-\occentry_i)^2}
          {\marginalentry{\occ^\theta}_h(s)\occentry_i^\theta}
   \right)^{1/2}\\
 &\leq\sqrt{12\horizon/\massmin}\,
    \sqrt{\conddiv(\selected,\occ^\theta)}\,\normocc{\occ'-\occ}.
\end{aligned}
\end{equation}
The last inequality uses the coordinate lower bound,
\eqref{eq:face-marginal-relative-bound}, and the estimate
$\sum_i(\occentry'_i-\occentry_i)^2
\leq(\horizon/2)\normocc{\occ'-\occ}^2$.

To handle possible zeros of the divergence, fix $\epsilon>0$.
The chain rule and \eqref{eq:face-divergence-derivative} yield
\begin{equation}\label{eq:face-regularized-root-derivative}
\begin{aligned}
 \left|\frac{d}{d\theta}
       \sqrt{\conddiv(\selected,\occ^\theta)+\epsilon}\right|
 &=\frac{\left|\frac{d}{d\theta}
                   \conddiv(\selected,\occ^\theta)\right|}
          {2\sqrt{\conddiv(\selected,\occ^\theta)+\epsilon}}\\
 &\leq\sqrt{3\horizon/\massmin}\,
    \frac{\sqrt{\conddiv(\selected,\occ^\theta)}}
         {\sqrt{\conddiv(\selected,\occ^\theta)+\epsilon}}\,
       \normocc{\occ'-\occ}\\
 &\leq\sqrt{3\horizon/\massmin}\,\normocc{\occ'-\occ}.
\end{aligned}
\end{equation}
Integrating the uniform bound \eqref{eq:face-regularized-root-derivative}
over $\theta\in[0,1]$ gives
\begin{equation}\label{eq:face-regularized-root-bound}
\begin{aligned}
 &\left|\sqrt{\conddiv(\selected,\occ')+\epsilon}
             -\sqrt{\conddiv(\selected,\occ)+\epsilon}\right|\\
 &\quad\leq\int_0^1
       \left|\frac{d}{d\theta}
           \sqrt{\conddiv(\selected,\occ^\theta)+\epsilon}\right|\,d\theta\\
 &\quad\leq\sqrt{3\horizon/\massmin}\,\normocc{\occ'-\occ}.
\end{aligned}
\end{equation}
Letting $\epsilon\downarrow0$ in \eqref{eq:face-regularized-root-bound}
proves \eqref{eq:face-root-stability} by continuity of the square root.

\textbf{4. Stability with respect to the cost.}
Let $\occ^+,\occ^{+'}$ denote the two proximal points in
\eqref{eq:face-cost-stability}.
Adding their optimality inequalities and using \eqref{eq:entropy-coercivity} gives
$\normocc{\occ^+-\occ^{+'}}^2 \leq\conddiv(\occ^+,\occ^{+'})+\conddiv(\occ^{+'},\occ^+) \leq\stepsize\ip{\costvector-\costvector'}{\occ^{+'}-\occ^+}$.
Duality bounds the right-hand side by
$\stepsize\normcost{\costvector-\costvector'}\normocc{\occ^+-\occ^{+'}}$,
which proves \eqref{eq:face-cost-stability}.
\end{proof}

\subsection{Proof of Lemma~\ref{lem:weighted-bellman}}
\label{app:weighted-bellman}
Recall that $\widetilde{\occ}$ is the restriction defined in
\eqref{eq:support-retraction}.

\begin{lemma}[Weighted Bellman stability]\label{lem:weighted-bellman}
Suppose Assumptions~\ref{ass:lipschitz} and~\ref{ass:strong-monotonicity}
hold. Let $\occ\in\ri\Kinit$, $\stepsize>0$, and
$\costvector=\eqcost+\seq{e}\in[0,1]^\admissible$, where
$\norminf{\seq{e}}\leq\epsilon$.
Define the maximal conditional exit probability by
\begin{equation}\label{eq:weighted-exit-maximum}
  \beta(\occ)\coloneqq
    \max_{h,s:\marginalentry{\selectionmap(\mpiter{1})}_h(s)>0}
      \beta_h^{\occ}(s).
\end{equation}
If $\beta(\occ)\leq1/(16\horizon^2)$ and $\stepsize\horizon^2\epsilon\leq1/8$,
then, for
$\occ^+\coloneqq\proxop_{\occ}(\costvector)$ and
$\widehat{\occ}^+\coloneqq\restrictedproxop{\selectionmap(\mpiter{1})}_{\tilde{\occ}}(\costvector)$,
\begin{equation}\label{eq:weighted-bellman-bounds}
\begin{aligned}
  \normocc{\occ^+-\widehat{\occ}^+}&\leq12\horizon\omega(\occ),\\
  \omega(\occ^+)&\leq4\horizon\omega(\occ),\\
  \normocc{\widetilde{\occ}^{+}-\widehat{\occ}^+}
    &\leq20\horizon\min\{1,\stepsize\horizon\}\,\omega(\occ).
\end{aligned}
\end{equation}
\end{lemma}
\begin{proof}
Let $\selected\coloneqq\selectionmap(\mpiter{1})$.
We interpolate the reference policies and bound the derivatives of the
resulting proximal measures. Restricting the outputs then yields the
step-size factor in the last estimate of \eqref{eq:weighted-bellman-bounds}.

\textbf{1. Cost transformation and interpolation.}
The Bellman gaps $\bellmangap$ in \eqref{eq:Bellman-positive-gap}
correspond to the equilibrium cost $\eqcost$.
Since $\costvector=\eqcost+\seq{e}$, \eqref{eq:Bellman-telescoping}
gives, for every $\occ'\in\Kinit$,
\begin{equation}\label{eq:weighted-cost-transformation}
\begin{aligned}
 \ip{\costvector}{\occ'}
 &=\ip{\eqcost}{\occ'}+\ip{\seq{e}}{\occ'}\\
 &=\ip{\initlaw}{\bellmanvalue_0^\star}
   +\sum_{(h,s,a)\in\admissible}
      \bellmangapentry_h(s,a)\occentry'_h(s,a)
   +\ip{\seq{e}}{\occ'}\\
 &=\ip{\bellmangap+\seq{e}}{\occ'}
   +\ip{\initlaw}{\bellmanvalue_0^\star}.
\end{aligned}
\end{equation}
Thus replacing the cost $\costvector$ by $\bellmangap+\seq{e}$ changes each
proximal objective only by the constant
$\stepsize\ip{\initlaw}{\bellmanvalue_0^\star}$.
By \eqref{eq:weighted-cost-transformation}, both minimizers, on $\Kinit$
and on $\Kinitcirc$, are unchanged.

Since $\eqvalue_h(s)=\min_a\eqactionvalue_h(s,a)$,
the gaps $\bellmangapentry_h(s,a)=\eqactionvalue_h(s,a)-\eqvalue_h(s)$
are nonnegative. Moreover, \eqref{eq:face-zero-gap-sum} gives
$\sum_{i\in\admissible}\selectedentry_i\bellmangapentry_i=0$.
Its nonnegative summands imply $\bellmangapentry_i=0$ whenever
$\selectedentry_i>0$. The transformed cost therefore equals $\seq{e}$
on $\eqsupport$ and is bounded there in absolute value by $\epsilon$.

Let $\Sset_h^+\coloneqq\{s:\marginalentry{\selected}_h(s)>0\}$ and
$\Aset_h^+(s)\coloneqq\{a:\selectedentry_h(s,a)>0\}$.
For every $t\in[0,1]$, $s\in\Sset_h^+$, and $a\in\Aset$, define
\begin{equation}\label{eq:weighted-reference-interpolation}
 \policyentry_h^t(a\mid s)\coloneqq
 \begin{cases}
 (1-t\beta_h^{\occ}(s))\policyentry_h^{\tilde{\occ}}(a\mid s),
       &a\in\Aset_h^+(s),\\
 t\policyentry_h^{\occ}(a\mid s),&a\notin\Aset_h^+(s).
 \end{cases}
\end{equation}
At other states keep $\policyentry_h^t=\policyentry_h^{\occ}$.
Thus $t=0$ induces the reference state-action measure $\widetilde{\occ}$,
whereas $t=1$ recovers $\policy^{\occ}$.

Let $\seq{\sigma}^t$ and $U^t$ be the policy and value returned by the
Bellman recursion with reference $\policy^t$ and fixed cost
$\bellmangap+\seq{e}$, and set
$\occ^t\coloneqq\measuremap(\seq{\sigma}^t)$.
The endpoint outputs are
$\occ^0=\widehat{\occ}^+$ and $\occ^1=\occ^+$.
The terminal action values are
$Q_{\horizon-1}^t(s,a)=\bellmangapentry_{\horizon-1}(s,a)+e_{\horizon-1}(s,a)$.
The Bellman formulas of Appendix~\ref{app:bellman} give the following
identities. The first applies for $h\in\{0,\ldots,\horizon-2\}$,
and the last two apply for $h\in\{0,\ldots,\horizon-1\}$:
\begin{equation}\label{eq:weighted-bellman-family}
\begin{gathered}
 Q_h^t(s,a)
   =\bellmangapentry_h(s,a)+e_h(s,a)
       +\sum_{s'}\transentry_h(s'\mid s,a)U_{h+1}^t(s'),\\
 Z_h^t(s)\coloneqq\sum_a\policyentry_h^t(a\mid s)e^{-\stepsize Q_h^t(s,a)},
       \qquad U_h^t(s)=-\stepsize^{-1}\log Z_h^t(s),\\
 \sigma_h^t(a\mid s)
   =\policyentry_h^t(a\mid s)
       e^{-\stepsize(Q_h^t(s,a)-U_h^t(s))}.
\end{gathered}
\end{equation}
All comparisons below concern reachable coordinates.
Extensions at globally unreachable states do not affect these measures.

\textbf{2. Control of exits from the selected support.}
Nonnegativity of $\bellmangap$ and the bound on $\seq{e}$ give
$U_h^t\geq-(\horizon-h)\epsilon$.
At $t=0$, the policy stays within $\eqsupport$, where the
transformed costs are bounded in absolute value by $\epsilon$.
Hence $|U_h^0(s)|\leq(\horizon-h)\epsilon$ for $s\in\Sset_h^+$.
Let
$D_h^t\coloneqq\max_{s\in\Sset_h^+}|U_h^t(s)-U_h^0(s)|$
and $D_\horizon^t\coloneqq0$.

Every retained action leads to $\Sset_{h+1}^+$, so its action value
changes by at most $D_{h+1}^t$.
The retained-action contribution to $Z_h^t(s)/Z_h^0(s)$ lies between
$(1-t\beta_h^{\occ}(s))e^{-\stepsize D_{h+1}^t}$ and
$(1-t\beta_h^{\occ}(s))e^{\stepsize D_{h+1}^t}$.
The discarded actions contribute a nonnegative quantity at most
$t\beta_h^{\occ}(s)e^{2\stepsize\horizon\epsilon}$.
Thus, for every $s\in\Sset_h^+$,
\begin{equation}\label{eq:weighted-partition-ratio}
\begin{aligned}
 (1-t\beta_h^{\occ}(s))e^{-\stepsize D_{h+1}^t}
 &\leq Z_h^t(s)/Z_h^0(s)\\
 &\leq(1-t\beta_h^{\occ}(s))e^{\stepsize D_{h+1}^t}
           +t\beta_h^{\occ}(s)e^{2\stepsize\horizon\epsilon}.
\end{aligned}
\end{equation}
At the terminal time use $D_\horizon^t=0$.
For the lower bound, use $-\log(1-u)\leq2u$ when $0\leq u\leq1/16$.
For the upper bound, factor out $e^{\stepsize D_{h+1}^t}$ and use
$\log(1+u)\leq u$ together with
$e^{2\stepsize\horizon\epsilon}-1\leq e^{1/4}-1<1$.
Applying these inequalities to \eqref{eq:weighted-partition-ratio},
with $\beta(\occ)$ from \eqref{eq:weighted-exit-maximum}, yields
\begin{equation}\label{eq:weighted-value-comparison}
 D_h^t\leq D_{h+1}^t+2t\beta(\occ)/\stepsize
       \leq2(\horizon-h)t\beta(\occ)/\stepsize.
\end{equation}
Dividing the discarded-action contribution by the retained-action
lower bound in \eqref{eq:weighted-partition-ratio} now gives
\begin{equation}\label{eq:weighted-exit-probability}
  \sum_{a\notin\Aset_h^+(s)}\sigma_h^t(a\mid s)
  \leq\frac{t\beta_h^{\occ}(s)}{1-t\beta_h^{\occ}(s)}
              e^{2\stepsize\horizon\epsilon+\stepsize D_{h+1}^t}
  \leq\frac85t\beta_h^{\occ}(s).
\end{equation}
The last inequality follows from
\eqref{eq:weighted-value-comparison}, the hypotheses on $\beta(\occ)$ and
$\epsilon$, and $(16/15)e^{3/8}<8/5$.

\textbf{3. Weighting by state visitation.}
For each retained action, \eqref{eq:weighted-reference-interpolation},
\eqref{eq:weighted-bellman-family}, and
\eqref{eq:weighted-value-comparison} give
$\log(\sigma_h^t(a\mid s)/\policyentry_h^{\occ}(a\mid s))
\leq2\beta(\occ)+2\stepsize\horizon\epsilon+4\horizon\beta(\occ)$.
Along a trajectory prefix contained in $\eqsupport$, both policies
share the initial law and transition factors. Hence its log likelihood
ratio under $\seq{\sigma}^t$ relative to $\policy^{\occ}$ is at most
$2\horizon\beta(\occ)+2\stepsize\horizon^2\epsilon+4\horizon^2\beta(\occ)
\leq5/8<\log2$.
Such a prefix is therefore at most twice as probable under
$\seq{\sigma}^t$ as under $\policy^{\occ}$.

Extend $\beta_h^{\occ}$ by zero outside $\Sset_h^+$.
Weight the reference perturbation by state visitation under $\seq{\sigma}^t$:
\begin{equation}\label{eq:weighted-visitation-quantity}
 W_t\coloneqq
 \sum_{h=0}^{\horizon-1}\sum_{s\in\Sset_h^+}
       \marginalentry{\occ^t}_h(s)\beta_h^{\occ}(s)
 =\sum_{h=0}^{\horizon-1}
       \Expect^{\seq{\sigma}^t}\!\left[
          \beta_h^{\occ}(\statevar_h)\mathbf1_{\{\statevar_h\in\Sset_h^+\}}
       \right].
\end{equation}
Split \eqref{eq:weighted-visitation-quantity} at the first discarded action.
Before that action, the prefix comparison
bounds the contribution by
$2\sum_h\sum_{s\in\Sset_h^+}
\occmargentry_h(s)\beta_h^{\occ}(s)\leq2\omega(\occ)$.
After that action, there are at most $\horizon$ remaining terms,
each bounded by $\beta(\occ)$.
By the union bound and \eqref{eq:weighted-exit-probability}, the
probability of at least one exit is at most $(8/5)tW_t$.
Since $t\leq1$,
\begin{equation}\label{eq:weighted-visitation-bound}
  W_t\leq2\omega(\occ)+\tfrac85\horizon\beta(\occ) W_t
  \quad\Longrightarrow\quad W_t\leq\tfrac{20}{9}\omega(\occ).
\end{equation}
The implication uses $(8/5)\horizon\beta(\occ)\leq1/10$.
Every visit outside $\eqsupport$ requires an earlier or simultaneous
discarded action. Thus
$\omega(\occ^t)\leq(8/5)\horizon tW_t
\leq4\horizon\omega(\occ)$ by \eqref{eq:weighted-visitation-bound}.
At $t=1$, this proves the second bound of
\eqref{eq:weighted-bellman-bounds}.

\textbf{4. Change of the proximal measure.}
For $t\in(0,1]$, denote
$A_h^t(s,a)\coloneqq\frac{d}{dt}\log\policyentry_h^t(a\mid s)$,
the logarithmic derivative of the reference policy.
By \eqref{eq:weighted-reference-interpolation}, it equals
$-\beta_h^{\occ}(s)/(1-t\beta_h^{\occ}(s))$ on $\Aset_h^+(s)$,
$1/t$ on the discarded actions at $s\in\Sset_h^+$, and zero at
other states. Its absolute mean under the updated policy satisfies
\begin{equation}\label{eq:weighted-reference-score}
 \sum_h\Expect^{\seq{\sigma}^t}
       \left[|A_h^t(\statevar_h,\actionvar_h)|\right]
 \leq(16/15+8/5)W_t
 \leq(160/27)\omega(\occ).
\end{equation}
The retained actions contribute at most $(16/15)W_t$, while
\eqref{eq:weighted-exit-probability} bounds the discarded-action
contribution by $(8/5)W_t$. In particular, the factor $1/t$ is
compensated by the probability of selecting those actions.

Denote the resulting value and policy derivatives by
$B_h^t(s)\coloneqq\frac{d}{dt}U_h^t(s)$ and
$L_h^t(s,a)\coloneqq\frac{d}{dt}\log\sigma_h^t(a\mid s)$.
Differentiating \eqref{eq:weighted-bellman-family} gives
\begin{equation}\label{eq:weighted-bellman-derivatives}
\begin{aligned}
 B_h^t(s)
   &=\Expect^{\seq{\sigma}^t}\!\left[
       B_{h+1}^t(\statevar_{h+1})
       -A_h^t(\statevar_h,\actionvar_h)/\stepsize
       \,\middle|\,\statevar_h=s\right],\\
 L_h^t(s,a)
   &=A_h^t(s,a)-\stepsize\sum_{s'}\transentry_h(s'\mid s,a)B_{h+1}^t(s')
       +\stepsize B_h^t(s).
\end{aligned}
\end{equation}
At the terminal time, the continuation terms are zero.
Backward induction in the first identity, followed by the triangle
inequality in the second, gives
$\Expect^{\seq{\sigma}^t}[|L_h^t|]
\leq2\sum_{j\geq h}\Expect^{\seq{\sigma}^t}[|A_j^t|]$,
where each function is evaluated at its corresponding state-action pair.
The derivative of the state-action marginal at time $h$ involves
the sum of policy log derivatives along its trajectory prefix.
Taking absolute values and summing gives
\begin{equation}\label{eq:weighted-occupation-derivative}
 \norm*{\frac{d}{dt}\occ^t}_{\occnormindex}
 \leq\sum_h\Expect^{\seq{\sigma}^t}[|L_h^t|]
 \leq2\horizon\sum_h\Expect^{\seq{\sigma}^t}[|A_h^t|]
 \leq12\horizon\omega(\occ),
\end{equation}
where the last inequality uses \eqref{eq:weighted-reference-score}.
Integrating \eqref{eq:weighted-occupation-derivative} and using
continuity of the Bellman and flow recursions at $t=0$ proves
the first bound in \eqref{eq:weighted-bellman-bounds}.
Lemma~\ref{lem:support-retraction} then gives the preliminary bound
\begin{equation}\label{eq:retracted-prox-preliminary}
 \normocc{\widetilde{\occ}^{+}-\widehat{\occ}^+}
 \leq2\omega(\occ^+)+12\horizon\omega(\occ)
 \leq20\horizon\omega(\occ).
\end{equation}
This proves the last bound in \eqref{eq:weighted-bellman-bounds}
when $\stepsize\horizon\geq1$.

\textbf{5. The step-size factor after restriction.}
It remains to treat $\stepsize\horizon\leq1$.
The Bellman action values for the original normalized cost
$\costvector$ lie in $[0,\horizon-h]$ on reachable rows.
The cost transformation subtracts $\eqvalue_h(s)$ from every
action value in the same row, so
$\max_aQ_h^t(s,a)-\min_aQ_h^t(s,a)\leq\horizon$.
For every $t\in(0,1]$ and $s\in\Sset_h^+$,
\eqref{eq:weighted-reference-interpolation} also gives
$\sum_a\policyentry_h^t(a\mid s)A_h^t(s,a)=0$ and
$\sum_a\policyentry_h^t(a\mid s)|A_h^t(s,a)|=2\beta_h^{\occ}(s)$.

Using the zero mean, subtract the midpoint of the largest and smallest
exponential weights in \eqref{eq:weighted-bellman-family} to obtain
\begin{equation}\label{eq:weighted-tilted-mean}
\begin{aligned}
 \left|\sum_a\sigma_h^t(a\mid s)A_h^t(s,a)\right|
 &\leq
 \frac{\max_a e^{-\stepsize Q_h^t(s,a)}
               -\min_a e^{-\stepsize Q_h^t(s,a)}}
      {2Z_h^t(s)}
       \sum_a\policyentry_h^t(a\mid s)|A_h^t(s,a)|\\
 &\leq(e^{\stepsize\horizon}-1)\beta_h^{\occ}(s)
 \leq2\stepsize\horizon\beta_h^{\occ}(s).
\end{aligned}
\end{equation}
At other states the mean is zero.
This conditional-mean bound cancels the factor $1/\stepsize$ in
the recursion for $B_h^t$.
Iterating \eqref{eq:weighted-bellman-derivatives} and applying
\eqref{eq:weighted-tilted-mean} therefore gives, for every reachable
state $s$,
\begin{equation}\label{eq:weighted-value-derivative}
  |B_h^t(s)|\leq2\horizon\,
  \Expect^{\seq{\sigma}^t}\!\left[
    \sum_{j=h}^{\horizon-1}
    \beta_j^{\occ}(\statevar_j)
       \mathbf1_{\{\statevar_j\in\Sset_j^+\}}
    \,\middle|\,\statevar_h=s\right].
\end{equation}

For each $t$, $\widetilde{\occ}^{t}$ denotes the restriction of $\occ^t$.
Let $\tilde{\seq{\sigma}}^t$ be the policy inducing
$\widetilde{\occ}^{t}$. On retained rows it is $\sigma_h^t$ conditioned
on $\Aset_h^+(s)$.
By \eqref{eq:weighted-exit-probability}, a trajectory prefix under
$\tilde{\seq{\sigma}}^t$ has probability at most
$(1-8\beta(\occ)/5)^{-\horizon}\leq e^{16\horizon\beta(\occ)/5}<2$
times its probability under $\seq{\sigma}^t$.
Combining this comparison with \eqref{eq:weighted-value-derivative}
gives, for every $h\in\{0,\ldots,\horizon-2\}$,
$\Expect^{\tilde{\seq{\sigma}}^t}
[|B_{h+1}^t(\statevar_{h+1})|]\leq4\horizon W_t$.

On the retained actions, the common reference factor
$1-t\beta_h^{\occ}(s)$ cancels during renormalization.
More explicitly, for every $s\in\Sset_h^+$ and
$a\in\Aset_h^+(s)$,
\begin{equation}\label{eq:retracted-soft-policy}
 \tilde\sigma_h^t(a\mid s)
 =
 \frac{\policyentry_h^{\tilde{\occ}}(a\mid s)
                   e^{-\stepsize Q_h^t(s,a)}}
      {\sum_{b\in\Aset_h^+(s)}
          \policyentry_h^{\tilde{\occ}}(b\mid s)
                   e^{-\stepsize Q_h^t(s,b)}}.
\end{equation}
In \eqref{eq:retracted-soft-policy}, only the continuation values depend on
$t$. Hence, with
$\widetilde L_h^t(s,a)\coloneqq
\frac{d}{dt}\log\tilde\sigma_h^t(a\mid s)$,
for every $h\in\{0,\ldots,\horizon-2\}$,
$s\in\Sset_h^+$, and $a\in\Aset_h^+(s)$,
\begin{equation}\label{eq:retracted-policy-derivative}
\begin{aligned}
  \widetilde L_h^t(s,a)
    ={}&-\stepsize\sum_{s'}\transentry_h(s'\mid s,a)B_{h+1}^t(s')\\
       &+\stepsize\sum_{b\in\Aset_h^+(s)}
          \tilde\sigma_h^t(b\mid s)
          \sum_{s'}\transentry_h(s'\mid s,b)B_{h+1}^t(s').
\end{aligned}
\end{equation}
At the terminal time, the action values are fixed and
$\widetilde L_{\horizon-1}^t=0$.
The factor $\stepsize$ remains explicit in \eqref{eq:retracted-policy-derivative}.
Applying the trajectory-derivative argument of
\eqref{eq:weighted-occupation-derivative} to the restricted policy yields
\begin{equation}\label{eq:retracted-occupation-derivative}
 \norm*{\frac{d}{dt}(\widetilde{\occ}^{t})}_{\occnormindex}
 \leq\sum_h\Expect^{\tilde{\seq{\sigma}}^t}[|\widetilde L_h^t|]
 \leq8\stepsize\horizon^2W_t
 \leq(160/9)\stepsize\horizon^2\omega(\occ).
\end{equation}
The last inequality uses \eqref{eq:weighted-visitation-bound}.
For every $\tau\in(0,1)$, the fundamental theorem of calculus,
the triangle inequality for integrals, and
\eqref{eq:retracted-occupation-derivative} give
\begin{equation}\label{eq:retracted-occupation-integral}
\begin{aligned}
 \normocc{\widetilde{\occ}^{1}-\widetilde{\occ}^{\tau}}
 &=\norm*{\int_\tau^1\frac{d}{dt}(\widetilde{\occ}^{t})\,dt}_{\occnormindex}\\
 &\leq\int_\tau^1
       \norm*{\frac{d}{dt}(\widetilde{\occ}^{t})}_{\occnormindex}\,dt\\
 &\leq(1-\tau)\frac{160}{9}\stepsize\horizon^2\omega(\occ).
\end{aligned}
\end{equation}
By continuity at $t=0$, let $\tau\downarrow0$ in
\eqref{eq:retracted-occupation-integral} and use
$\widetilde{\occ}^{0}=\widehat{\occ}^+$ and
$\widetilde{\occ}^{1}=\widetilde{\occ}^{+}$.
Since $160/9<20$, this proves the last bound in
\eqref{eq:weighted-bellman-bounds} when $\stepsize\horizon\leq1$.
Together with \eqref{eq:retracted-prox-preliminary}, it completes
the proof.
\end{proof}

%% file: appendices/rate_constants.tex
\subsection{Proof of Lemma~\ref{lem:rate-parameter-dependence}}
\label{app:rate-constants}

\begin{lemma}[Dependence on the step size and initialization]
\label{lem:rate-parameter-dependence}
Suppose Assumptions~\ref{ass:lipschitz} and~\ref{ass:strong-monotonicity}
hold, and fix $\oplip>0$ satisfying \eqref{eq:operator-Lipschitz}.
There exists $\rateconstant>0$, depending only on the game, such that,
for every $0<\stepsize<1/\oplip$ and $\mpiter{1}\in\ri\Kinit$,
the constants $\divrateconstant$ and $C_{\mathrm{occ}}$ defined in
\eqref{eq:finite-time-constant} and \eqref{eq:occupation-rate-constant}
satisfy
\begin{equation}\label{eq:rate-parameter-dependence}
\begin{aligned}
  \divrateconstant
    &\leq \rateconstant\left(1+\frac{\gap_1^2}{\massmin^2}\right)
       \max\left\{\stepsize^{-1},
                            (1-(\stepsize\oplip)^2)^{-1}\right\},\\
  C_{\mathrm{occ}}
    &\leq\frac{\rateconstant}{\massmin^2}
       \left(1+\frac{\gap_1^2}{\massmin^2}\right)
       \max\left\{\stepsize^{-1},(1-(\stepsize\oplip)^2)^{-2}\right\}.
\end{aligned}
\end{equation}
\end{lemma}
\begin{proof}
Recall $\gap_1,\massmin$ from \eqref{eq:initial-rate-data},
$\descentconst$ from \eqref{eq:main-constants}, and
$\overline g,D$ from \eqref{eq:support-local-constants}.
The constants $N,C_e$ are defined in \eqref{eq:retracted-rate-constants}.
Let $c_0,c_1,c_2,c_3>0$ denote constants depending only on the game.
Since $\horizon\geq1$, $0<\massmin\leq1$, and $0<\descentconst<1/2$,
\eqref{eq:finite-time-constant} gives
$\divrateconstant\leq4\horizon^2(1+\gap_1^2/\massmin^2)/\descentconst$.
We also have
$\overline g^{-1}=512\horizon^4/(\massmin^2(1-(\stepsize\oplip)^2))$
by \eqref{eq:support-local-constants},
$(1-\sqrt{1-\descentconst\massmin/\horizon})^{-1}\leq2\horizon/(\descentconst\massmin)$,
and $D\leq c_0/\sqrt{\massmin}$.
Since $\overline g\leq1/32$, we have $N\geq32\divrateconstant$ and
$\sqrt{\divrateconstant N}\leq N$.
Substitution into \eqref{eq:retracted-rate-constants} and
\eqref{eq:occupation-rate-constant} yields
$N\leq c_1(1+\gap_1^2/\massmin^2)/(\descentconst\massmin^2(1-(\stepsize\oplip)^2))$ and
$C_{\mathrm{occ}}\leq(c_1/\massmin^2)(1+\gap_1^2/\massmin^2)
((\descentconst(1-(\stepsize\oplip)^2))^{-1}
+\stepsize\descentconst^{-2})$.

Finally, \eqref{eq:main-constants} gives
$\descentconst^{-1}=(\stepsize\bH)^{-1}+2/(1-(\stepsize\oplip)^2)$.
Using $\stepsize<1/\oplip$, the identity
$(\stepsize(1-(\stepsize\oplip)^2))^{-1}
=\stepsize^{-1}+\stepsize\oplip^2/(1-(\stepsize\oplip)^2)$,
and $0<1-(\stepsize\oplip)^2<1$, we obtain the two bounds in
\eqref{eq:rate-parameter-dependence} with $c_2$ and $c_3$, respectively,
in place of $\rateconstant$.

Taking $\rateconstant\coloneqq\max\{c_2,c_3\}$ proves
\eqref{eq:rate-parameter-dependence}.
\end{proof}

%% file: appendices/sharpness.tex
\section{Asymptotic rates at a boundary equilibrium}
\label{app:sharpness}
\subsection{Proof of the asymptotic rates}
\label{subsec:sharpness-proof}
The following finite-horizon example establishes the $k^{-1}$ asymptotics
discussed after Theorem~\ref{thm:main}, using the scalar boundary mechanism
of \citet[Section~3]{azizian2024}.

Consider $\horizon=2$, $\Sset=\Aset=\{1,2\}$, and
$\initlaw=(1,0)$. Each action selects the next state: for every
$s,s'\in\Sset$ and $a\in\Aset$, let
$\transentry_0(s'\mid s,a)\coloneqq\mathbf1_{\{s'=a\}}$.
For every $h\in\{0,1\}$, $s\in\Sset$, $a\in\Aset$, and
$\stateentry\in\simplex{\Sset}$, define
\begin{equation}\label{eq:sharpness-cost}
  \stagecost_h(s,a,\stateentry)
    \coloneqq\frac12+\frac12\bigl(\stateentry(s)-\mathbf1_{\{s=1\}}\bigr).
\end{equation}
With $\mpiter{1}=\measuremap(\policy^1)$ for the uniform policy $\policy^1$
and any fixed step size
$\stepsize\in(0,1)$, the iterates of \eqref{eq:MP} satisfy,
as $k\to\infty$,
\begin{equation}\label{eq:sharpness-equivalents}
\begin{aligned}
  \conddiv(\selectionmap(\mpiter{1}),\mpiter{k})&\sim\frac{1}{\stepsize k},\\
  \normocc{\mpiter{k}-\selectionmap(\mpiter{1})}&\sim\frac{2}{\stepsize k},\\
  \exploitability(\mpiter{k})&\sim\frac{1}{\stepsize^2 k^2}.
\end{aligned}
\end{equation}
\begin{proof}
Let $\selected\coloneqq\selectionmap(\mpiter{1})$.

\textbf{1. Assumptions and equilibrium.}
The costs \eqref{eq:sharpness-cost} lie in $[0,1]$ and are Lipschitz
with $\costlip=1/2$. For all $\occ,\occ'\in\Kinit$, the zero sum of
two-state probability differences gives
\begin{equation}\label{eq:sharpness-monotonicity}
  \ip{\cost(\occmarg)-\cost(\marginal{\occ'})}{\occ-\occ'}
    =\frac14\sum_{h=0}^1\normone{\occmargentry_h-\marginalentry{\occ'}_h}^2.
\end{equation}
Thus \eqref{eq:sharpness-monotonicity} gives $\monoconst=1/4$, while
$\oplip=\horizon\costlip=1$ satisfies \eqref{eq:operator-Lipschitz}.

For a feasible state-action measure $\occ$, denote
$p\coloneqq\occmargentry_1(2)=\occentry_0(1,2)$.
The terminal costs are $(1-p)/2$ and $(1+p)/2$.
If $p>0$, every best response chooses state $1$, contradicting
consistency. At $p=0$, both costs coincide. Thus equilibria are exactly
the measures with $p=0$, with arbitrary terminal action laws.
By Proposition~\ref{thm:selection}, uniform initialization selects the
maximum conditional entropy equilibrium $\selected$, whose terminal policy is uniform.

\textbf{2. Scalar recurrence.}
Action-independent terminal costs preserve the uniform terminal policy
in both proximal steps. Set $p_k\coloneqq\mpentry{k}_0(1,2)$ and
$p_{k+1/2}\coloneqq\predentry{k}_0(1,2)$.
The terminal cost gap is $p_k$ for the predictor and $p_{k+1/2}$ for
the corrector, so Algorithm~\ref{alg:bellman-prox} gives
\begin{equation}\label{eq:sharpness-recurrence}
\begin{aligned}
  p_{k+1/2}
    &=\frac{p_k e^{-\stepsize p_k}}
            {1-p_k+p_k e^{-\stepsize p_k}},\\
  p_{k+1}
    &=\frac{p_k e^{-\stepsize p_{k+1/2}}}
            {1-p_k+p_k e^{-\stepsize p_{k+1/2}}}.
\end{aligned}
\end{equation}
Both updates use reference $p_k$, and $p_1=1/2$.
Recurrence \eqref{eq:sharpness-recurrence} gives $0<p_{k+1}<p_k\leq1/2$.
By continuity, the limit is its only fixed point in $[0,1/2]$, namely zero.
Its expansion $p_{k+1}=p_k-\stepsize p_k^2+O(p_k^3)$ then implies
$p_k\sim1/(\stepsize k)$ by \citet[Section~3, Lemma~1]{azizian2024}.

\textbf{3. Asymptotic errors.}
Only time $0$ contributes to the conditional divergence, and each
time slice has measure error $2p_k$.
A best response redirects the mass $p_k$ from state $2$ to state $1$,
whose cost is lower by $p_k$. Hence
\begin{equation}\label{eq:sharpness-diagnostics}
  \conddiv(\selected,\mpiter{k})=-\log(1-p_k),
  \qquad \normocc{\mpiter{k}-\selected}=2p_k,
  \qquad \exploitability(\mpiter{k})=p_k^2.
\end{equation}
Since $-\log(1-p_k)\sim p_k$, \eqref{eq:sharpness-diagnostics} proves
\eqref{eq:sharpness-equivalents}.
\end{proof}

\input{appendices/rate_illustration}

%% file: appendices/rate_illustration.tex
\subsection{Numerical illustration}
\label{subsec:strong-experiments}
\begin{figure}[htbp]
  \centering
  \includegraphics[width=0.6\linewidth]{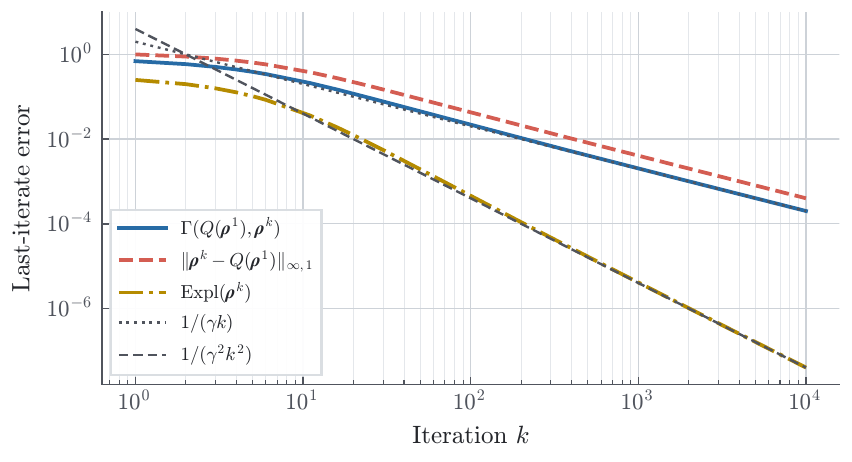}
  \caption{The two-state boundary example, with $\stepsize=1/2$.
  Last-iterate divergence, state-action measure error, and exploitability.
  Grey reference curves $1/(\stepsize k)$ and $1/(\stepsize^2k^2)$
  show the predicted $k^{-1}$ and $k^{-2}$ asymptotic orders.}
  \label{fig:sharp-rates}
\end{figure}

The two-state game above uses $\horizon=2$,
uniform action policy initialization, and $10\,000$ updates at $\stepsize=1/2$.
We write $\exploitability(\occ)$ for the variational gap in
Corollary~\ref{cor:exploitability}.
Figure~\ref{fig:sharp-rates} compares the three errors with the exact asymptotic
equivalents in \eqref{eq:sharpness-equivalents}, without fitting exponents
or constants. At $k=10\,001$, the ratios are $1.00192$, $1.00181$, and
$1.00363$ for divergence, measure error, and exploitability, respectively.
The observed $k^{-1}$ orders match our divergence and norm bounds,
while $k^{-2}$ exploitability decay is specific to this example.
\FloatBarrier

%% file: appendices/full_support_geometric.tex
\section{Proof of Proposition~\ref{prop:full-support-geometric-rates}}
\label{app:full-support-geometric-rates}
We recall the result to be proved.
\recallstatement{\restateFullSupportRates}

\begin{proof}
Let $\selected\coloneqq\selectionmap(\mpiter{1})$. Recall
$\gap_k=\conddiv(\selected,\mpiter{k})$ from \eqref{eq:selection-constants}, and
$\massmin=\min_{i\in\admissible}\selectedentry_i>0$
from \eqref{eq:initial-rate-data}, together with the descent
coefficient $\descentconst$ from \eqref{eq:main-constants}.
Full support removes the contribution from outside $\eqsupport$
in the proof of Lemma~\ref{lem:local-KL}. The resulting quadratic
comparison turns the descent estimate into a contraction.
By the descent estimate \eqref{eq:distance-descent},
$0\leq\gap_{k+1}\leq\gap_k\leq\gap_1$ for every $k\geq1$.
If $\gap_1=0$, coercivity \eqref{eq:entropy-coercivity} implies
$\mpiter{k}=\selected$ for all $k$, and the claimed bounds are immediate.
Assume henceforth that $\gap_1>0$.

\textbf{1. Local quadratic comparison.}
Fix $k\geq1$ such that
$\dist(\mpiter{k},\Eset)\leq\massmin/(1+\sqrt{\horizon})$,
and choose $\occ'\in\Eset$ attaining this distance, by compactness of $\Eset$.
Projection invariance from Proposition~\ref{thm:selection} and
\eqref{eq:entropy-KL-comparison} give
$\gap_k\leq\conddiv(\occ',\mpiter{k})
\leq\KLH(\occ'\|\mpiter{k})$.
By Lemma~\ref{lem:support-bound}, the positivity estimate
\eqref{eq:selected-support-bound} holds on all of $\admissible$:
for every $i\in\admissible$,
$\mpentry{k}_i\geq\selectedentry_i/2\geq\massmin/2$.
The KL-$\chi^2$ inequality used in Lemma~\ref{lem:local-KL}
and the coordinate bound \eqref{eq:coordinate-square-bounds}
therefore yield
\begin{equation}\label{eq:full-support-quadratic-comparison}
\begin{aligned}
  \gap_k
    &\leq\sum_{i\in\admissible}
          \frac{(\occentry'_i-\mpentry{k}_i)^2}{\mpentry{k}_i}\\
    &\leq\frac2\massmin\sum_{i\in\admissible}
          (\occentry'_i-\mpentry{k}_i)^2
     \leq\frac\horizon\massmin\dist(\mpiter{k},\Eset)^2.
\end{aligned}
\end{equation}
Combining \eqref{eq:full-support-quadratic-comparison} with
\eqref{eq:distance-descent} gives
$\gap_k-\gap_{k+1}
\geq(\descentconst\massmin/\horizon)\gap_k$.

\textbf{2. Global contraction.}
If instead
$\dist(\mpiter{k},\Eset)>\massmin/(1+\sqrt{\horizon})$,
the descent estimate gives
$\gap_k-\gap_{k+1}>
\descentconst\massmin^2/(1+\sqrt{\horizon})^2$.
Using $\gap_k\leq\gap_1$, both cases therefore give, for every $k\geq1$,
\begin{equation}\label{eq:full-support-global-contraction}
\begin{aligned}
  \gap_k-\gap_{k+1}
    &\geq\descentconst\min\left\{\frac{\massmin}{\horizon},
        \frac{\massmin^2}{(1+\sqrt{\horizon})^2\gap_1}\right\}\gap_k\\
    &\geq\frac{\descentconst\massmin^2}
        {(1+\sqrt{\horizon})^2(\massmin+\gap_1)}\gap_k.
\end{aligned}
\end{equation}
The second inequality uses $(1+\sqrt{\horizon})^2\geq\horizon$.

\textbf{3. Choice of $\georateconstant$ and conclusion.}
We choose $\georateconstant$ so that the last coefficient in
\eqref{eq:full-support-global-contraction} is at least $1-\theta$,
with $\theta$ from \eqref{eq:full-support-global-coefficient}.
The formula for $\descentconst$ in \eqref{eq:main-constants} gives
the required comparison with the following choice:
\begin{equation}\label{eq:full-support-game-constant}
\begin{gathered}
  \georateconstant\coloneqq
    (1+\sqrt{\horizon})^2\left(\bH^{-1}+2\right),\\
  \frac{\descentconst}{(1+\sqrt{\horizon})^2}
    \geq\frac{\min\{\stepsize,1-(\stepsize\oplip)^2\}}
                  {\georateconstant}.
\end{gathered}
\end{equation}
This constant depends only on the game because $\bH$ does, by
Lemma~\ref{lem:Hoffman-growth}.
The bounds $\georateconstant>2$, $0<\massmin\leq1$, and
$0<1-(\stepsize\oplip)^2<1$ ensure $\theta\in(0,1)$ for every $\gap_1\geq0$.
Combining \eqref{eq:full-support-global-contraction} and
\eqref{eq:full-support-game-constant} yields $\gap_{k+1}\leq\theta\gap_k$.
Iteration gives the divergence bound in \eqref{eq:full-support-geometric-bounds},
and coercivity \eqref{eq:entropy-coercivity} gives
$\normocc{\mpiter{k}-\selected}\leq\sqrt{2\gap_k}$,
hence the norm bound.
\end{proof}

%% file: appendices/experimental_details.tex
\section{Equilibrium selection: illustration and analytical details}
\label{app:experiments}
\input{appendices/selection_illustration}

\subsection{Analytical details}
\label{subsec:selection-analytical-details}
We justify the equilibrium set and selections in
Section~\ref{subsec:selection-experiments}.
Recall that $\horizon=4$, $\Sset=\{1,2,3\}$, and either action
$d_a$ or $d_b$ sends the agent to state $d$ with probability one.
The prescribed flow starts from $\initlaw=(1/3,1/3,1/3)$ and has
$\eqflowentry_h=(0.6,0.3,0.1)$ for every $h\in\{1,2,3\}$.
The costs are
$\stagecost_h(s,a,\stateentry)
=([(I+R)(\stateentry-\eqflowentry_h)]_s-b)/w$,
where $R^\top=-R$ and the common shift $b$ and scale $w>0$
normalize them into $[0,1]$.

\subsubsection{Proof of~\eqref{eq:experiment-equilibrium-set}: equilibrium set}
The equilibrium state-action measures are exactly those inducing the prescribed flow:
\begin{equation}\label{eq:experiment-equilibrium-set}
 \Eset=\{\occ\in\Kinit:\occmarg=\eqflow\}.
\end{equation}
The prescribed flow $\eqflow$ is feasible: before the terminal
time, choose destination $d$ with probability $\eqflowentry_{h+1}(d)$.
At this flow all costs are constant, so every state-action measure inducing
it is an equilibrium. Conversely, let $\occ\in\Eset$ and choose
a feasible $\occ'$ with state flow $\eqflow$.
Since $R^\top=-R$, the equilibrium variational inequality gives
$0\leq\ip{\cost(\occmarg)}{\occ'-\occ}
=-w^{-1}\sum_h\normtwo{\occmargentry_h-\eqflowentry_h}^2$.
This proves \eqref{eq:experiment-equilibrium-set}.
The state flow is therefore unique, while state-action measures may differ in
their state-to-destination couplings, action-copy proportions,
and terminal action laws.

\subsubsection{Proof of~\eqref{eq:experiment-selected-policy}: selected measures}
In this subsection, let $\selected_r$ denote the measure induced by the
candidate policy in \eqref{eq:experiment-selected-policy} below. We
will verify that $\selected_r=\selectionmap(\mpiter{1,r})$.
Recall that, for $r\in\{0.5,0.8\}$,
$\mpiter{1,r}=\measuremap(\policy^{1,r})$, where the initial policy
$\policy^{1,r}$ assigns probabilities $r/3$ to $d_a$ and $(1-r)/3$ to
$d_b$. Denote $r_a\coloneqq r$ and $r_b\coloneqq1-r$.
For every state $s$ and action $d_j$, consider the policy
\begin{equation}\label{eq:experiment-selected-policy}
 \policyentry_h^{\selected_r}(d_j\mid s)=
 \begin{cases}
   \eqflowentry_{h+1}(d)\,r_j,
       &h\in\{0,\ldots,\horizon-2\},\\
   r_j/3,&h=\horizon-1.
 \end{cases}
\end{equation}
Its induced measure satisfies
$(\selectedentry_r)_h(s,d_j)
=\eqflowentry_h(s)\policyentry_h^{\selected_r}(d_j\mid s)$
and belongs to $\Eset$ by \eqref{eq:experiment-equilibrium-set}.

To verify the selection, take any $\occ\in\Eset$.
The ratio of the policy in \eqref{eq:experiment-selected-policy}
to the initial policy is $3\eqflowentry_{h+1}(d)$ before the
terminal time and one at the terminal time.
Every equilibrium sends total mass $\eqflowentry_{h+1}(d)$ to
destination $d$. Subtracting the two conditional divergences
therefore gives
\begin{equation}\label{eq:experiment-selection-projection}
\begin{aligned}
 \conddiv(\occ,\mpiter{1,r})-\conddiv(\occ,\selected_r)
 &=\sum_{h=0}^{\horizon-2}\sum_{d=1}^3
     \eqflowentry_{h+1}(d)\log\bigl(3\eqflowentry_{h+1}(d)\bigr)\\
 &=\conddiv(\selected_r,\mpiter{1,r}).
\end{aligned}
\end{equation}
By \eqref{eq:entropy-coercivity}, identity
\eqref{eq:experiment-selection-projection} proves that $\selected_r$
is the unique entropic projection of $\mpiter{1,r}$ onto $\Eset$,
so $\selected_r=\selectionmap(\mpiter{1,r})$ as stated in
Section~\ref{subsec:selection-experiments}.

In the action order $(1_a,1_b,2_a,2_b,3_a,3_b)$,
\eqref{eq:experiment-selected-policy} gives
$(0.30,0.30,0.15,0.15,0.05,0.05)$ for $r=0.5$ and
$(0.48,0.12,0.24,0.06,0.08,0.02)$ for $r=0.8$ at every
nonterminal time. These are the reference probabilities in
Figure~\ref{fig:equilibrium-selection}(b).
Direct summation also gives
$\normocc{\selected_{0.5}-\selected_{0.8}}=0.6$ and
$\conddiv(\selected_{0.5},\selected_{0.8})=4\log(5/4)$.
Together with \eqref{eq:projection-invariant} and
\eqref{eq:experiment-selection-projection}, this explains the
constant separation between the divergence curves in panel~(a).

%% file: appendices/selection_illustration.tex
\subsection{Equilibrium selection in a non-potential game}
\label{subsec:selection-experiments}
We prescribe an equilibrium state flow to obtain analytical selections.
Take $\horizon=4$, three states, six actions $d_a,d_b$ indexed by
destinations $d\in\{1,2,3\}$, and $\initlaw=(1/3,1/3,1/3)$.
Both copies send the agent deterministically to state $d$, independently
of its current state, as illustrated in Figure~\ref{fig:selection-transitions}.
Any state flow starting from $\initlaw$ is therefore feasible.

\begingroup
\setlength{\intextsep}{4pt}
\begin{figure}[H]
  \centering
  \includegraphics[width=0.8\linewidth]{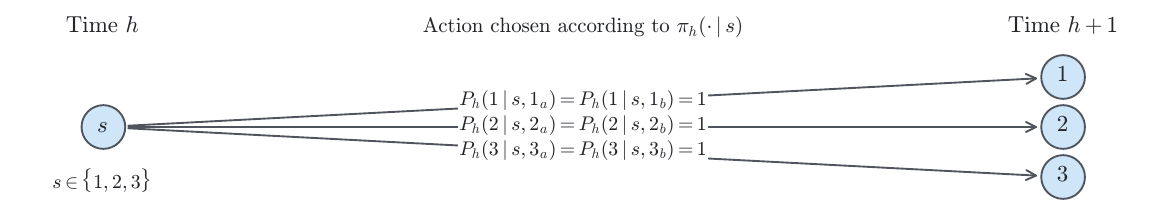}
  \captionsetup{skip=3pt}
  \caption{Controlled transitions in the three-state game with duplicated actions.}
  \label{fig:selection-transitions}
\end{figure}
\endgroup

Choose $\eqflowentry_0=\initlaw$ and $\eqflowentry_h=(0.6,0.3,0.1)$
for every $h\in\{1,\ldots,\horizon-1\}$.
The costs are a common affine normalization into $[0,1]$ of
$[(I+R)(\stateentry_h-\eqflowentry_h)]_s$, where
$R_{12}=R_{23}=R_{31}\coloneqq-1$,
$R_{21}=R_{32}=R_{13}\coloneqq1$, and $R_{ss}\coloneqq0$.
Writing $w$ for the normalization range gives
$\monoconst=1/(3w)$ and $\costlip=\max_{s,j}|(I+R)_{sj}|/w$.
The skew-symmetric part makes the game non-potential.
The prescribed flow makes all costs constant and is the unique
equilibrium state flow by strong monotonicity, despite multiple
equilibrium state-action measures.

For $r\in\{0.5,0.8\}$, initialize
$\mpiter{1,r}\coloneqq\measuremap(\policy^{1,r})$ by assigning
probability $1/3$ to each destination, split between copies in
proportions $(r,1-r)$.
For $\selectionmap(\mpiter{1,r})$, the induced policy
assigns probability $\eqflowentry_{h+1}(d)$ to destination $d$
before the terminal time, preserves the copy proportions, and retains
the initial terminal action law.
Section~\ref{subsec:selection-analytical-details} derives these selections.
Thus $r=0.5$ gives a uniform initial action policy, but its selected
policy is not uniform.
Both runs use $1\,500$ updates and $\stepsize=1/(2\horizon\costlip)$,
which satisfies Theorem~\ref{thm:main}.

\begin{figure}[!htbp]
  \centering
  \includegraphics[width=0.8\linewidth]{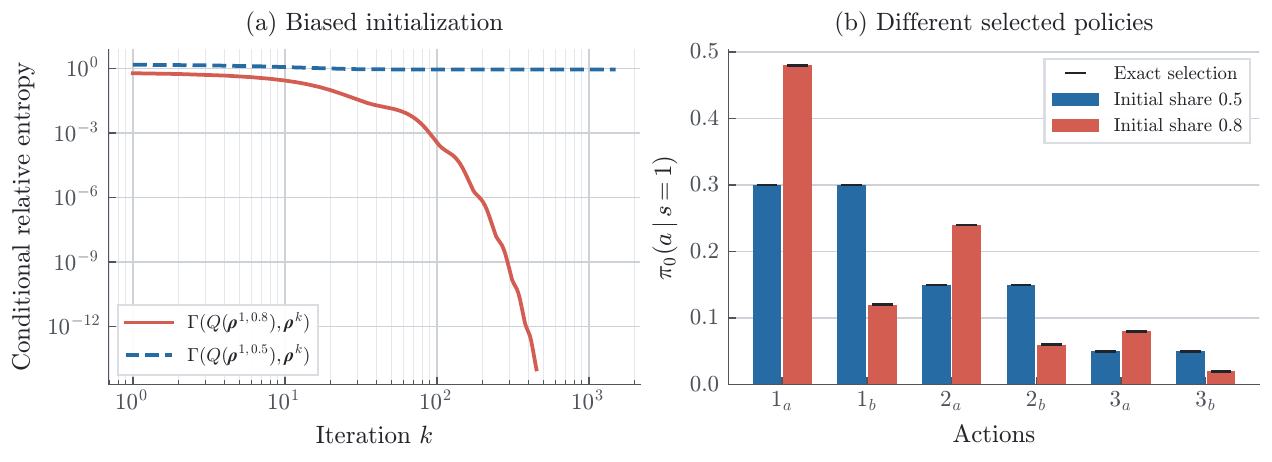}
  \caption{Selection in a strongly monotone non-potential game.
  (a) Divergences $\conddiv(\selectionmap(\mpiter{1,0.8}),\mpiter{k})$ and
  $\conddiv(\selectionmap(\mpiter{1,0.5}),\mpiter{k})$ for the run initialized with $r=0.8$.
  (b) Final action probabilities at time zero and state one for
  $r=0.5$ and $r=0.8$, with analytical selections marked in black.}
  \label{fig:equilibrium-selection}
\end{figure}
\FloatBarrier

Figure~\ref{fig:equilibrium-selection}(b) compares policies recovered
from the final MP measures (colored bars) with their analytical selections
(black marks). Both selections induce $\eqflow$, but
$\normocc{\selectionmap(\mpiter{1,0.5})-\selectionmap(\mpiter{1,0.8})}=0.6$.
For the biased run in panel~(a),
$\conddiv(\selectionmap(\mpiter{1,0.5}),\mpiter{k})
-\conddiv(\selectionmap(\mpiter{1,0.8}),\mpiter{k})
=\conddiv(\selectionmap(\mpiter{1,0.5}),\selectionmap(\mpiter{1,0.8}))$
holds within $2\times10^{-15}$.
These diagnostics distinguish selections invisible in state-flow plots.